\documentclass{amsart}
\usepackage{amsthm,amsfonts,amsmath,amssymb,enumerate}
\usepackage{mathrsfs,mathtools}
\usepackage{xcolor}
\usepackage[colorlinks=true,linkcolor=red,citecolor=green,urlcolor=magenta]{hyperref}


\theoremstyle{plain}
\newtheorem{theorem}{Theorem}[section]
\newtheorem{proposition}[theorem]{Proposition}
\newtheorem{lemma}[theorem]{Lemma}
\newtheorem{corollary}[theorem]{Corollary}
\theoremstyle{definition}
\newtheorem{defn}[theorem]{Definition}
\newtheorem{assump}[theorem]{Assumption}
\theoremstyle{remark}
\newtheorem{remark}[theorem]{Remark}
\numberwithin{equation}{subsection}

\DeclareMathOperator{\GL}{GL} 

\DeclareMathOperator{\Hom}{Hom}
\DeclareMathOperator{\Spec}{Spec}
\DeclareMathOperator{\Lie}{Lie}
\DeclareMathOperator{\End}{End}
\DeclareMathOperator{\Tr}{Tr}
\DeclareMathOperator{\Res}{Res}
\DeclareMathOperator{\Fil}{Fil}
\DeclareMathOperator{\dR}{dR}
\DeclareMathOperator{\Gr}{Gr}
\DeclareMathOperator{\Aut}{Aut}

\DeclareMathOperator{\Gal}{Gal}

\DeclareMathOperator{\disc}{disc}

\DeclareMathOperator{\Sh}{Sh}

\newcommand{\Z}{\mathbb Z}
\newcommand{\Q}{\mathbb Q}
\newcommand{\R}{\mathbb R}
\newcommand{\C}{\mathbb C}

\let\clos\overline

\let\phib\phi
\let\phi\varphi

\newcommand*{\mb}[1]{\ensuremath{\mathbb{#1}}}
\newcommand*{\mc}[1]{\ensuremath{\mathcal{#1}}}
\newcommand*{\mf}[1]{\ensuremath{\mathfrak{#1}}}

\newcommand*{\bs}{\backslash}

\DeclarePairedDelimiter{\norm}{\lVert}{\rVert}
\DeclarePairedDelimiter{\abs}{\lvert}{\rvert}
\DeclarePairedDelimiter{\inner}{\langle}{\rangle}
\DeclarePairedDelimiter{\set}{\{}{\}}
\DeclarePairedDelimiter{\paren}{(}{)}

\begin{document}
\title{Adelic Line Bundles and Heights of CM Tori}

\author[Ziqi Guo]{Ziqi Guo}
\address{School of Mathematical Sciences, Peking University, Beijing, China.}
\email{ziqiguo0603@pku.edu.cn}

\author[Roy Zhao]{Roy Zhao}
\address{Department of Mathematics, California Institute of Technology, Pasadena, CA, USA.}
\email{rhzhao@caltech.edu}

\keywords {Shimura Varieties, Faltings height, Andr\'e--Oort Conjecture}

\subjclass[2020] {11G15, 11G18, 14G40}

\begin{abstract}
Motivated by the work of Pila, Shankar, and Tsimerman, we use Zhang's theory of adelic line bundles to define a canonical height for a triple $(T, r, \chi)$ of a torus Shimura datum and a character $\chi$ of $T$ whose highest Hodge component is one dimensional.
From the data $(T, r, \chi)$, we also construct a function $a_{r, \chi}$ on the absolute Galois group of $\Q$ and show that our canonical height $h(T, r, \chi)$ is equal to Colmez's height function $ht(a_{r, \chi}^0)$ minus an explicit term involving the discriminant of the field of definition of $\chi$.

Moreover, on a Shimura variety, we equip an automorphic Hodge line bundle with an adelic metric, giving a height function on the Shimura variety.
We show the height of a special point with respect to this bundle agrees with the canonical height attached to its CM torus and Hodge character, up to a logarithmic error in the splitting field discriminant and the level index.
For a Shimura variety associated with an adjoint group, we express the canonical height of its canonical bundle exactly in terms of Faltings heights of CM abelian varieties and explicit correction terms, so the height of any special point is given by Faltings heights up to this logarithmic error.
As a consequence, together with the averaged Colmez conjecture, we recover the subpolynomial height bound of special points of Pila, Shankar, and Tsimerman and give another proof of the Andr\'e--Oort conjecture.
\end{abstract}

\maketitle
\tableofcontents

\section{Introduction}

The approach to the Andr\'e--Oort conjecture by Pila--Shankar--Tsimerman \cite{PST} compares heights of special points on general Shimura varieties with heights attached to pairs of CM tori and characters.
For their height bound, these comparisons are needed only up to logarithmic errors in the discriminant and the level.
Hence, their heights of CM tori in \cite[$\S11$]{PST} are only well defined up to these errors.
Motivated by their work, we construct a canonical height $h(T, r, \chi)$ attached to a CM torus $(T, r)$ and character $\chi \in X^*(T_{\clos{\Q}})$ whose highest Hodge component is a line.
This height is a real number and also functorial for morphisms of CM tori.
We also give an explicit formula for $h(T,r,\chi)$ using Colmez's height function. 

Our construction uses adelic line bundles of Zhang \cite{Zha95}.
These adelic line bundles are defined from the datum of a lattice in the representation of $\chi$ and a polarization.
The Breuil--Kisin--Fargues module of this lattice gives the local metrics, which we call the $A_{\inf}$-norm, and the polarization gives the archimedean metrics.
This is defined in Sections \ref{sec ainf norm} and \ref{sec torus data}.
We then normalize the arithmetic degree of this adelic line bundle to remove the dependence on the lattice and polarization, and define the resulting value as the height $h(T, r, \chi)$.
Our key insight is that using Breuil--Kisin--Fargues modules gives us a canonical metric at all places, not just those of good reduction.
We contrast this with the approach taken in \cite[Def. 11.1]{PST}, which uses crystalline norms outside a finite set of small primes containing all places of bad reduction, and Hodge--Tate norms at those other places.
This is the reason why their height can only be defined up to a logarithm error term.

We also construct an adelic height on a fixed Shimura variety using the general theory of adelic line bundles on quasi-projective varieties developed by Yuan and Zhang \cite{YZ2}, and show that at special points it agrees with $h(T, r, \chi)$ up to a logarithmic error.
We follow the idea of \cite{PST} by using the crystalline norms for all large enough $p$ and Hodge--Tate norms for small primes $p$.
Comparing the crystalline and Hodge--Tate norms with our $A_{\inf}$-norm, as done in Section \ref{sec ainf norm}, gives the comparison between $h(T, r, \chi)$ and the height on the Shimura variety.
To construct the crystalline realizations, we use prismatic $F$-crystals \cite{IKY1, DLMS}, rather than Tsuji's relative Fontaine--Laffaille theory as in \cite[$\S2$]{PST}, and compare them with the geometric lattices using \cite{BMS}.
With this approach, we can then compare the crystalline and Hodge--Tate norms with the $A_{\inf}$-norm at CM points, even over ramified places.
Moreover, our comparison holds under a weaker assumption on the weights than the one in \cite[Thm. 4.14]{PST}.
Combined with an exact formula for $h(T, r, \chi)$ in terms of Faltings heights of CM abelian varieties and the averaged Colmez Conjecture proven  by \cite{AGHMP, YZ1}, we recover the height bound of \cite{PST}, which by \cite{BSY} gives a proof of the Andr\'e--Oort conjecture.

We point out that the argument in \cite{PST} has several gaps which affect their proof of their height bound \cite[Thm.~1.2]{PST}.
We list the three main ones and explain how we address them.
First, the proof of \cite[Lem.~11.2]{PST} uses the weak approximation equality $T(\Q)K_p = T(\Q_p)$, which can fail even when $K_p$ is maximal; see for example Oki \cite[Thm.~1.5]{Oki}.
The statement of the lemma is still true, and in Proposition~\ref{prop torus constancy} we show by a different argument that the height on the Shimura variety of the torus does not depend on the choice of geometric point.
Second, in the proof of \cite[Prop.~9.2]{PST}, the authors apply \cite[Prop.~A.10]{PST} to the integral model of the de Rham bundle coming from the crystalline realization.
That proposition only identifies integral models whose reductions are stable, and the stability of the reduction of the crystalline model is not shown.
We instead compare the two integral models at one CM point on each connected component in Proposition~\ref{prop hodge integral comparison}.
Third, the crystallinity of the canonical local systems in \cite[\S7]{PST} relies on \cite[Thm.~A.22]{PST}.
In the nonproper case, the argument of counting in the proof of \cite[Thm.~A.22]{PST} requires the local systems constructed there to have unipotent monodromy along the boundary. 
The proof there shows that the restrictions of these representations to the geometric fundamental group are irreducible and pairwise non-isomorphic, but they do not verify this boundary condition.
In Section~\ref{sec crystallinity}, we use de Rham connections to identify the restrictions of the auxiliary and canonical representations to this group.

\subsection{The canonical height and its exact formula}

Let $(T,r)$ be a torus Shimura datum, and let $T^c$ be the quotient of Section \ref{sec torus data}.
Fix a character $\chi\in X^*(T^c_{\clos{\Q}})$.
Its Galois conjugates define an irreducible rational representation $V_\chi$, and we assume that the highest Hodge component of $V_\chi$ consists only of the $\chi$-eigenspace, which is a line.
The field $E_\chi = \End_T(V_\chi)$ acts on $V_\chi$, which has dimension one over $E_\chi$.
Choose an identification $V_\chi = E_\chi$, a fractional ideal $\Lambda\subset E_\chi$ as a lattice, and a polarization $q$.

Write $K_T\subset T(\mb{A}_f)$ for the maximal compact subgroup.
The highest Hodge component defines an automorphic $\Q$-line bundle on $S_{K_T}(T,r)$ after descent from neat level.
We equip it with the Hodge metrics determined by $q$ at infinity and the $A_{\inf}$-norms determined by $\Lambda$ at all finite places.
Section \ref{sec torus data} proves that these metrics define an adelic $\Q$-line bundle.
We prove that the normalized arithmetic degree is constant on geometric points in Proposition \ref{prop torus constancy} and denote this value by $h_{K_T,\Lambda,q}$.
We define our height function as
\[h(T,r,\chi) \coloneqq h_{K_T,\Lambda,q} + \frac{1}{2[E_\chi:\Q]}\log\abs{\disc(q|\Lambda)},\]
which is independent of the choice of $q$ and $\Lambda$ and level $K_T$ by Propositions \ref{prop: torus lattice level change} and \ref{prop: fractional ideal degree}.
By Proposition \ref{prop torus operations}, it is also invariant under maps of Shimura data.

We then give an exact formula for $h(T, r, \chi)$ in terms of Colmez's height function.
Let $\iota_\chi \colon E_\chi \hookrightarrow \clos{\Q}$ be the embedding through which $E_\chi$ acts on the $\chi$-line.
For $g \in \Gal(\clos{\Q}/\Q)$, let $a_{r,\chi}(g)$ be the Hodge index $p$ of the line of $V_{\chi, \C}$ on which $E_\chi$ acts through $g \circ \iota_\chi$.
Then $a_{r,\chi}(g) + a_{r,\chi}(cg)$ is the weight of $V_\chi$, where $c$ is complex conjugation, so $a_{r,\chi}$ is a CM function in the sense of Colmez.
Write $ht$ for the negative of Colmez's linear height function on CM class functions given in \cite[Thm. II.2.10]{Col}, so that $ht(1) = -\log 2\pi$.
We prove the following theorem.

\begin{theorem}\label{thm introduction colmez}
For every $(T, r, \chi)$ as above,
\[h(T, r, \chi) = ht(a_{r,\chi}^0) - \frac{1}{2[E_\chi : \Q]}\log\abs{\disc E_\chi},\]
where $a_{r, \chi}^0$ is the class function given by averaging over conjugation.
\end{theorem}

This is later stated as Theorem~\ref{thm cm general comparison}.
We give an example of our theorem.
For a modular curve, let $P$ be a CM point corresponding to an elliptic curve with endomorphism ring $\mc{O}_K$, where $K$ is an imaginary quadratic field.
Let $(T,r)$ be the torus datum of $P$, and let $\chi$ be the character of $T$ on the cotangent space at $P$.
Put $D_K=\abs{\disc K}$ and let $\chi_K$ be the associated quadratic Dirichlet character.
Let $h(P)$ be the Faltings height of the elliptic curve, normalized as in \cite[Def. 3.1]{Zha}.

Then, our formula gives
\[h(T, r, \chi) = 2h(P) + \frac{1}{4}\log D_K + \log 2\pi.\]
Combined with the Chowla--Selberg formula \cite[\S~III.3]{Col}, we get
\[h(T, r, \chi) = 2h(P) + \frac{1}{4}\log D_K + \log 2\pi = -\frac{L'(0, \chi_K)}{L(0, \chi_K)} - \frac{1}{4}\log D_K.\]
When $E_\chi/\Q$ is abelian, Colmez and Obus \cite{Col, Obu} express $ht(a_{r,\chi}^0)$ in terms of logarithmic derivatives of Dirichlet $L$-functions.

Zhao \cite[Prop.~2.3]{Zha} writes the height of a partial CM type as a linear combination of the Faltings heights of complete CM types of the same field.
When $\chi$ comes from the canonical line bundle of an adjoint Shimura variety, we use this identity to express $h(T, r, \chi)$ in terms of these Faltings heights and explicit correctional terms.
This is the content of Theorem~\ref{thm introduction adjoint faltings}.

Moreover, for CM points on quaternionic Shimura curves, Yuan and Zhang \cite[Thm.~1.6]{YZ1} give an explicit formula involving an average of Faltings heights.
In higher dimension, Zhao \cite[Thm.~1.1]{Zha1} expresses the height of a CM point on a quaternionic Shimura variety in terms of the Faltings heights of complete CM types and discriminants.

\subsection{Comparison with heights on Shimura varieties}

We now compare the adelic height of a special point on a fixed Shimura variety with $h(T,r,\chi)$ introduced above for a CM torus defining the point. 

Let $(G,X)$ be a Shimura datum and let $K\subset G(\mb{A}_f)$ be a neat compact open subgroup. For convenience, suppose $S=S_K(G,X)$ and we only work over a number field containing the reflex field. Fix a rational representation $V$ of the quotient $G^c$ of Section~\ref{sec models}, a $K$-stable lattice $\Lambda\subset V$, and a polarization $q:V\otimes V\to\Q_\nu$ with similitude character $\nu$. Assume that the highest Hodge piece $L=\Fil^bV_{\dR}$ has rank one.

Choose a smooth projective toroidal compactification of $S$ and a projective arithmetic model $(\overline{\mc{S}},\mc{L})$ of the compactification together with the canonical automorphic extension of $L$. The model metrics at finite places and the Hodge metrics at infinity define an adelic line bundle $\overline L$ on $S$; see Section~\ref{sec models}. For $P\in S(F)$, where $F$ is a number field, write
\begin{equation*}
    h_{\overline L}(P)=\frac{\widehat{\deg}(P^*\overline L)}{[F:\Q]}.
\end{equation*}

Let $T\subset G$ be a $\Q$-torus and let $r\in X$ factor through $T_{\R}$. Suppose this torus $T$ acts on the highest Hodge component of $V$ by a character $\chi$. Write $E_T$ for the splitting field of $T$ and $d_T=\abs{\disc(E_T)}$ for its absolute discriminant. In order to state the following main theorem, for any point $P$ in the image of $S_{K\cap T(\mb{A}_f)}(T,r)$, we define the auxiliary constant
\begin{equation}\label{eq cm complexity}
    \Delta(P)=\max\{2,d_T[K_T:K\cap T(\mb{A}_f)]\}.
\end{equation}

\begin{theorem}\label{thm introduction comparison}
Fix $(S,V,\Lambda,q,\mc{L})$ as above. Then there exists a constant $C$ such that for every pair $(T,r)$ and every point $P$ in its image,
\begin{equation*}
    \abs{h_{\overline L}(P)-h(T,r,\chi)}\le C\log\Delta(P).
\end{equation*}
\end{theorem}

This theorem is later restated as Theorem \ref{thm degree comparison on S}.
In particular, when the same torus datum and highest Hodge character occur on two fixed Shimura varieties, the theorem compares both adelic heights with the same number $h(T,r,\chi)$, with errors bounded by constant multiples of the logarithms of their respective complexities.

With the CM datum fixed, one may ask how the height changes as the embedding varies. For small CM cycles on unitary Shimura varieties, this change can be computed explicitly. Let $E/F$ be the CM extension in \cite[Theorem~1.1]{Guo4} and $W$ the one-dimensional Hermitian subspace defining the cycle. Choose $\tau:E\hookrightarrow\C$ above the real place where $W$ is negative. Let $L_f(s,\eta)$ be the finite $L$-function of the quadratic Hecke character $\eta$ of $E/F$, and put $D_E=\abs{\disc(E)}$. Put $R_E = \Res_{E/\Q}\mb{G}_m/\Res_{F/\Q}\mb{G}_m$, let $r_\tau$ be the Hodge morphism given by the image of the cocharacter $e_\tau$ of $\Res_{E/\Q}\mb{G}_m$ attached to $\tau$, let $e_\tau^*$ be its dual character, and let $\chi_\tau = e_\tau^* - e_{\clos{\tau}}^*$, and write $h_\tau = h(R_E, r_\tau, \chi_\tau)$.
By the averaged Colmez theorem \cite[Theorem~A]{AGHMP} and Theorem~\ref{thm introduction colmez}, we have $d\,h_\tau = -L_f'(0, \eta)/L_f(0, \eta) - \frac{1}{4}\log D_E$, where $d = [F : \Q]$. The formula of \cite[Theorem~1.1]{Guo4} then becomes
\begin{equation*}
    \overline{\mc L}\cdot\mc P=2d\,h_\tau+\frac12\log D_E+\sum_{v\nmid\infty}a_v(c_v)\log N_v,
\end{equation*}
where $\overline{\mc L}$ is the metrized Hodge line bundle and $\mc P$ is the normalized arithmetic cycle of that paper. Note that the finite sum of $a_v(c_v)\log N_v$ implies the dependence on the position of $W$ relative to the fixed lattice. For instance, at a split place $v$ where the local integer $c_v$ equals $1$, the contribution is exactly $\log N_v$, with $N_v$ the residue cardinality at $v$.

We now consider the upper bounds for the heights of special points. In the proof of the Andr\'e--Oort conjecture for $\mc{A}_g$, Tsimerman \cite{Tsi} used bounds for the Faltings heights of CM abelian varieties. Note that Theorem~\ref{thm introduction comparison} bounds $h_{\overline L}(P)$ by $h(T,r,\chi)+C\log\Delta(P)$, so it remains to estimate the height of the torus. 

For adjoint $G$, the torus height is an explicit combination of Faltings heights.
Let $P = [r, g]$ be a special point with Mumford--Tate torus $T$, let $\mu$ be the Hodge cocharacter of $r$, and let $\chi$ be the character of $T$ on the fiber at $P$ of the canonical bundle $\det\Omega^1_S$.
View $E = E_T \subset \C$, so that $\Hom(E, \C) = \Gal(E/\Q)$, and put $[E : \Q] = 2d$.
For each character $\theta$ of $T$ occurring in $\Lie G$, with multiplicity $m_\theta$, the set $\phib_\theta = \{g : \langle\mu, g\theta\rangle = 1\}$ is a partial CM type of $E$.
For a CM type $\Phi$ of $E$, let $h(E, \Phi)$ be the Faltings height of an abelian variety with CM by $\mc{O}_E$ of type $\Phi$, normalized as in \cite[Def.~3.1]{Zha}.
Let $\clos{h}(E) = 2^{-d}\sum_\Phi h(E, \Phi)$, let $\mu_{\mathrm{Art}}$ be the linear functional taking an Artin character to the logarithm of its conductor, and let $A_{E, \phib}$ be the function of \cite[\S2]{Zha} attached to a partial CM type $\phib$.

\begin{theorem}\label{thm introduction adjoint faltings}
Assume that $G$ is adjoint and $\dim S>0$.
Then
\begin{align*}
    h(T, r, \chi) = {} & \sum_\theta \frac{m_\theta}{d}\Big(\frac{1}{2^{d - \abs{\phib_\theta}}}\sum_{\Phi \supset \phib_\theta}h(E, \Phi) - \frac{d - \abs{\phib_\theta}}{d}\clos{h}(E)\Big) \\
    & + \sum_\theta \frac{m_\theta}{2d}\mu_{\mathrm{Art}}(A_{E, \phib_\theta}^0) + \dim S\log 2\pi - \frac{\log\abs{\disc E_\chi}}{2[E_\chi : \Q]}.
\end{align*}
\end{theorem}

This is restated as Theorem~\ref{thm cm adjoint faltings}. Note that the left hand side is independent of $G$ once $(T,r,\chi)$ is fixed, which implies the right hand side is also independent of $G$.
By \cite[Thm~2.1]{Bos}, the heights $h(E,\Phi)$ have a lower bound depending only on $[E:\Q]$. Together with the averaged Colmez conjecture \cite{AGHMP, YZ1}, this gives $\abs{h(E,\Phi)}\le C_\epsilon\abs{\disc E}^\epsilon$ for every CM type $\Phi$ of $E$, as in the proof of \cite[Corollary~3.3]{Tsi}. The formula above then gives the same bound for $\abs{h(T,r,\chi)}$ with a different constant.
Moreover, by comparing this with Theorem \ref{thm introduction comparison}, we actually obtain a formula for $h_{\overline L}(P)$ up to $O(\log\Delta(P))$.

For adjoint $G$, we apply the comparison to the canonical line bundle of $S$, whose automorphic extension is a pullback of an ample line bundle on the Baily--Borel compactification after taking a positive tensor power. This gives the following bound for Weil heights.

\begin{theorem}\label{thm introduction height}
Assume that $G$ is adjoint. Let $A$ be an ample line bundle on a projective compactification of $S$, with Weil height $h_A\ge1$. For every $\epsilon>0$, there is a constant $C_{S,A,\epsilon}$ such that every special point $P\in S(\clos{\Q})$ satisfies
\begin{equation*}
    h_A(P)\le C_{S,A,\epsilon}\Delta(P)^\epsilon.
\end{equation*}
Here $T$ is the Mumford--Tate torus of $P$, and the level in \eqref{eq cm complexity} is conjugated by the fixed representative of its connected component, as explained in Section~\ref{sec cm height bound}.
\end{theorem}

This recovers the height bound of \cite[Thm.~1.2]{PST}.
The point-counting theorem of Binyamini, Schmidt, and Yafaev \cite[Thm.~1]{BSY} turns this height bound into a lower bound for the sizes of Galois orbits of special points.
The Andr\'e--Oort conjecture then follows from \cite[Thm. 2]{BSY} and we refer to that article for more details.

\subsection{Idea of the proof and organization}

After recalling adelic line bundles in Section~\ref{sec adelic framework}, we construct the height on $S$ in Section~\ref{sec global geometry}.
We equip the Hodge line bundle with model metrics at the finite places and the Hodge metric at infinity.
Mumford's estimate \cite{Mum} shows that these metrics actually define an adelic line bundle $\overline L$.
We also use this estimate to compare $h_{\overline L}$ with a Weil height.
In the same section, we define the Hodge--Tate, crystalline, and $A_{\inf}$-norms at the finite places and compare them.
For the crystalline norms, we use the prismatic realizations of \cite{DLMS} in place of Tsuji's constructions in \cite[Sections~2.3--2.5]{PST}; see Proposition~\ref{prop integral realization open}.

To compare $h_{\overline L}(P)$ with $h(T,r,\chi)$, we need to relate the model norm at $P$ to the $A_{\inf}$-norm defined by Breuil--Kisin--Fargues modules \cite{BMS}.
This is done in Section~\ref{sec crystallinity}.
We first show that the canonical $p$-adic local systems are crystalline at almost all places.
For this, we use rigidity and periodic Higgs--de Rham flows as in \cite{PST,EG}.
After identifying the resulting local systems with the canonical ones over the geometric generic fiber using \cite{LYZ,DLLZ2}, it is sufficient to check crystallinity at one CM point on each component.
Then, outside a fixed finite set of places, all CM points are integral and the crystalline norm agrees with the $A_{\inf}$-norm for the same lattice.
We identify the model norm with the crystalline norm by checking equality at one CM point on each connected component, using the cohomology of a CM abelian variety.
At each remaining finite place, the model and Hodge--Tate norms differ by a factor bounded independently of $P$.

In Section~\ref{sec torus}, we give a precise definition of $h(T,r,\chi)$.
For a fixed fractional ideal and polarization, we show that the adelic degree is the same at every geometric point.
We then compute how the degree changes when we vary the ideal or the polarization.
In fact, the discriminant term changes by the opposite amount when these vary, so $h(T,r,\chi)$ is independent of both choices.
Moreover, the metric comparisons above and the order estimate in \cite{DO} prove Theorem~\ref{thm introduction comparison}. 

Finally, in Section~\ref{sec cm}, we prove the formula for $h(T,r,\chi)$ in Theorem~\ref{thm introduction colmez}.
When $E_\chi$ is a CM field, we realize $V_\chi$ as a Hodge structure by taking a tensor product over $E_\chi$ of the groups $H^1(A_i,\Q)$ of CM abelian varieties and applying a Tate twist.
Then the periods of $V_\chi$ are actually products of the periods of the $A_i$ and the corresponding Tate period.
At the finite places, we compare the lattices defining our norms with those used by Colmez.
The different of $E_\chi$ together with the normalization of the height then gives the discriminant term.
We then express $h(T, r, \chi)$ in terms of Faltings heights when $G$ is adjoint, and combine this with Theorem \ref{thm introduction comparison} and Proposition \ref{prop height boundary comparison} to prove Theorem \ref{thm introduction height}.

\subsection*{Acknowledgements}

The authors are grateful to Xinyi Yuan for his guidance and support. We would also like to thank Pierre Colmez, Heng Du, Chao Li, Yifeng Liu, and Wei Zhang for their suggestions.

\section{Adelic line bundles and heights of points}\label{sec adelic framework}

In this paper, a height is the normalized arithmetic degree of the pullback of an adelic line bundle to a point. In this section, we recall some notations and the local degree formula. When the finite metrics come from a model, we also show how to check that the line bundle is adelic by bounding the growth of its metrics at infinity along the boundary.

Let $E$ be a number field and let $S/E$ be a quasi-projective variety. Following Yuan--Zhang \cite[Sections~2.4--2.5]{YZ2}, we write $\widehat{\mathcal{P}ic}(S/\mathbf Z)$ for the category of adelic line bundles and $\widehat{\operatorname{Pic}}(S/\mathbf Z)$ for its group of isomorphism classes. An adelic line bundle $\overline L$ has an underlying line bundle $L$ on $S$; we call $\overline L$ an adelic extension of $L$. For convenience, we also make the following convention of notations:
\begin{equation*}
    \overline L_1+\overline L_2=\overline L_1\otimes\overline L_2,
    \qquad m\overline L=\overline L^{\otimes m}.
\end{equation*}
While for representations and vector bundles, tensor products are written with $\otimes$.

We now recall how Yuan--Zhang define adelic line bundles by completing model line bundles. Choose a quasi-projective arithmetic model $\mathcal S$ of $S$, a projective compactification $\overline{\mathcal S}$, and a strictly effective arithmetic divisor $\overline D$ whose finite part has support $\overline{\mathcal S}\setminus\mathcal S$. A model adelic line bundle is induced by a Hermitian $\mathbf Q$-line bundle on a projective model. Given a sequence $\overline{\mathcal L}_i$ of such line bundles and identifications of their restrictions to $\mathcal S$, their differences are arithmetic divisors on common models. The Cauchy condition is
\begin{equation*}
    -\epsilon_j\overline D\leq
    \overline{\mathcal L}_i-\overline{\mathcal L}_j
    \leq\epsilon_j\overline D
    \qquad(i\geq j),
    \qquad \epsilon_j\longrightarrow0.
\end{equation*}
Completing the model line bundles with respect to this boundary topology and then passing to the direct limit over arithmetic models of $S$ gives the adelic line bundles on $S/\mathbf Z$. The topology is independent of the choice of boundary divisor.

An adelic line bundle induces continuous metrics on the local Berkovich spaces $S_v^{\mathrm{an}}$, where $S_v=S\otimes_E E_v$. The analytification functor is fully faithful \cite[Propositions~3.4.1 and~3.5.1]{YZ2}. Thus an algebraic isomorphism preserving the local metrics determines an isomorphism of adelic line bundles. For a morphism $f:S'\to S$, pullback gives
\begin{equation*}
    f^*:\widehat{\mathcal{P}ic}(S/\mathbf Z)
    \longrightarrow\widehat{\mathcal{P}ic}(S'/\mathbf Z)
\end{equation*}
and commutes with tensor products and analytification \cite[Section~2.5.5]{YZ2}. We also allow rational coefficients and work separately on the components when $S$ is disconnected.

We now give the local degree formula for an adelic line bundle pulled back to a point. Let $P:\operatorname{Spec}F\to S$, where $F/E$ is finite. For convenience, at a finite place $w\mid p$, we write $|p|_w=p^{-1}$; while at an infinite place, we use the usual modulus. Also for a place $v_0$ of $\mathbf Q$ below $w$, we write
\begin{equation*}
    n_w=\frac{[F_w:\mathbf Q_{v_0}]}{[F:\mathbf Q]}.
\end{equation*}
For $v$ a place of $E$, define $n_v$ by the same formula with $E$ in place of $F$. Recall that the arithmetic degree \cite[Section~2.6.1]{YZ2} gives
\begin{equation}\label{eq height degree}
    h_{\overline L}(P)
    =\frac{\widehat{\deg}(P^*\overline L)}{[F:\mathbf Q]}
    =-\sum_w n_w\log\|s\|_w,
\end{equation}
where $s$ is any nonzero element of $P^*L$. Note that the product formula gives independence of $s$, and the degree formula for finite extensions gives independence of $F$.

Later, we use the following identity in Theorem \ref{thm degree comparison on S} to express the difference between the height on the fixed Shimura variety and the CM torus degree as a sum of local norm differences.

\begin{lemma}\label{lem metric degree comparison}
Let $\overline L_1$ and $\overline L_2$ be adelic line bundles on $S$, and fix an isomorphism $\phi:L_1\to L_2$. Then for any $P\in S(F)$ and $0\ne s\in P^*L_1$, we have
\begin{equation*}
    \begin{aligned}
    h_{\overline L_2}(P)-h_{\overline L_1}(P)&=\frac{\widehat{\deg}\bigl(P^*(\overline L_2-\overline L_1)\bigr)}{[F:\mathbf Q]}\\
    &=-\sum_w n_w\log\frac{\|\phi(s)\|_{2,w}}{\|s\|_{1,w}}.
    \end{aligned}
\end{equation*}
Moreover, suppose on a set of algebraic points, the metrics agree outside a fixed finite set $B$ of places of $E$ and
\begin{equation*}
    \left|\log\frac{\|\phi(s)\|_{2,w}}{\|s\|_{1,w}}\right|\leq C_v\qquad(w\mid v,\ v\in B).
\end{equation*}
Then the absolute difference of heights on this set is at most $\sum_{v\in B}n_vC_v$.
\end{lemma}

\begin{proof}
The degree formula applied to $\phi(s)\otimes s^{-1}$ gives the identity. Summing the local inequalities and using $\sum_{w\mid v}n_w=n_v$ gives the bound.
\end{proof}

We now give a criterion for an adelic extension, following \cite[Theorem~3.6.6]{YZ2}. Later in Section~\ref{sec models}, we apply it to the Hodge metric at infinity, which need not extend continuously across the boundary.

Let $S\hookrightarrow\overline S$ be a projective compactification. After blowing up the boundary if necessary, choose an effective Cartier divisor $D$ with support $\overline S\setminus S$. At each infinite place, let $g_D\geq1$ be a Green function tending to infinity along $D$.

\begin{lemma}\label{lem boundary correction}
Let $L^{\mathrm{can}}$ be a line bundle on $\overline S$ extending $L$, and choose a projective arithmetic model of $L^{\mathrm{can}}$. Give it continuous metrics $\|\cdot\|_0$ at infinity and its model metrics at finite places. Suppose $\|\cdot\|$ is a continuous metric on $L$ at infinity and at every infinite place
\begin{equation*}
    f=\log\frac{\|\cdot\|}{\|\cdot\|_0},
    \qquad \frac{f}{g_D}\longrightarrow0
\end{equation*}
along the boundary. Then the finite model metrics and $\|\cdot\|$ define an adelic extension of $L$ on $S/\mathbf Z$.
\end{lemma}

\begin{proof}
At each infinite place, assume $f_m=f\cdot\min\{1,m/g_D\}$ for $m\geq1$. Then $f_m=f$ on $\{g_D\leq m\}$, and for each fixed $m$, the bound $|f_m|\leq m|f/g_D|$ on $S$ shows that $f_m$ extends continuously by zero across $D$. Keep the model metrics at the finite places and use $e^{f_m}\|\cdot\|_0$ at infinity. Since $g_D$ is bounded outside every neighborhood of $D$ and $f/g_D$ tends to zero along $D$, we have
\begin{equation*}
    \sup_S\frac{|f-f_m|}{g_D}
    \leq \sup_{\{g_D>m\}}\frac{|f|}{g_D}\longrightarrow0.
\end{equation*}
Since $f_m-f$ is the logarithm of the ratio of $e^{f_m}\|\cdot\|_0$ to $\|\cdot\|$ at infinity, this estimate implies convergence in the boundary topology. Thus $L$ with metric $\|\cdot\|$ at infinity and the model metrics at the finite places is adelic.
\end{proof}

\section{Automorphic line bundles and their adelic metrics}\label{sec global geometry}

In this section, we construct an adelic Hodge line bundle $\overline L$ on a fixed Shimura variety $S$ and define the norms at finite places with which its model norms will be compared in Section~\ref{sec crystallinity}. Here we define the model norm by requiring every local generator of the line bundle on the integral model to have norm one. The main results of this section are Proposition~\ref{prop height boundary comparison} and Theorem~\ref{thm local norm comparison}. The former compares $h_{\overline L}$ with a Weil height up to an error of $O(1+\log h_A)$, and is used in Section~\ref{sec cm height bound} to obtain the bound of Weil height in Theorem~\ref{thm introduction height}. The latter compares the crystalline and Hodge--Tate norms, uniformly in the point. We also introduce the $A_{\inf}$-norm, which we use to define $h(T,r,\chi)$ in Section~\ref{sec torus}.

The arrangement of this section is as follows. We first construct $\overline L$ in Section~\ref{sec models}. Mumford's growth estimate \eqref{eq hodge boundary growth} and Lemma~\ref{lem boundary correction} show that the Hodge metric and the chosen finite model metrics define an adelic line bundle. The same growth estimate together with standard height inequalities gives Proposition~\ref{prop height boundary comparison} in Section~\ref{sec weil comparison}. At finite places, we define the Hodge--Tate norms using lattices stable under the Galois action. Proposition~\ref{prop ht compatibility} implies their basic properties, while Proposition~\ref{prop local uniform boundedness} proves their uniform boundedness on the fixed Shimura variety. Proposition~\ref{prop integral realization open} uses prismatic $F$-crystals to construct lattices in the graded pieces of the de Rham filtration. These lattices define the crystalline norms, which Theorem~\ref{thm local norm comparison} compares with the Hodge--Tate norms, and Lemma~\ref{lem abelian integral comparison} identifies these lattices for abelian schemes. Finally, Section~\ref{sec ainf norm} defines the $A_{\inf}$-norm and compares it with the other two.

\subsection{The automorphic bundle and its adelic extension}\label{sec models}

We first define the Hodge line bundle on $S$ and choose an integral model to define its metrics at finite places. Let $(G,X)$ be a Shimura datum, let $K = \prod_p K_p \subset G(\mathbf A_f)$ be neat, and write $S=S_K(G,X)$. Following \cite[Section~5.1]{DLLZ2}, let $Z(G)^s$ be the minimal central $\mathbf Q$-subtorus such that $Z(G)^\circ/Z(G)^s$ has the same split rank over $\mathbf Q$ and $\mathbf R$, and put $G^c=G/Z(G)^s$. Fix a rational representation $V$ of $G^c$, a $K$-stable lattice $\Lambda\subset V$, and a $G^c$-equivariant polarization
\begin{equation*}
    q:V\otimes V\longrightarrow\mathbf Q_\nu
\end{equation*}
of the pure variation of Hodge structures defined by $V$. Here $\nu$ is the similitude character and $\mathbf Q_\nu$ is its one-dimensional representation. Our Hodge cocharacter acts by $z^i$ on $V^{i,j}$; its pairing with a character is therefore the Hodge index used below.

Choose a number field $E$ containing the reflex field and the fields of definition of the algebraic data. The representation determines an integral Betti local system, integral $p$-adic local systems $\Lambda_p$ associated with $\Lambda\otimes\mathbf Z_p$, and a filtered algebraic bundle with connection
\begin{equation*}
    (V_{\mathrm{dR}},\nabla,\operatorname{Fil}^{\bullet})
\end{equation*}
on $S$. The comparison with the $p$-adic Riemann--Hilbert realization is the one in \cite[Theorem~5.3.1]{DLLZ2}, including its tensor and Shimura functoriality. Assume that the highest nonzero Hodge piece has rank one and put
\begin{equation*}
    L=\operatorname{Fil}^b V_{\mathrm{dR}}.
\end{equation*}
For a highest Hodge piece of higher rank, we take the corresponding exterior power of the representation, lattice, and polarization, as in Section~\ref{sec cm height bound}.

Choose a smooth projective toroidal compactification $\overline S$ with strict normal crossings boundary $D=\overline S\setminus S$. The Deligne extension of the connection and its Hodge filtration agree with the canonical automorphic extensions; see \cite[Section~5.2, before Proposition~5.2.10]{DLLZ2}. In particular, the filtration has locally free graded pieces. We continue to write $L$ for its extension to $\overline S$. After inverting an integer $N$, the pair and its filtered logarithmic bundle extend to a smooth projective pair $(\overline{\mathcal S},\mathcal D)$ over $\mathcal O_E[1/N]$ and a filtered locally free bundle $\mathcal V$ with logarithmic connection. We also put $\mathcal S=\overline{\mathcal S}\setminus\mathcal D$.

To define metrics at all finite places, we extend the projective model and the line bundle $\operatorname{Fil}^b\mathcal V$ from $\mathcal O_E[1/N]$ to a projective pair $(\overline{\mathcal S},\mathcal L)$ over $\mathcal O_E$. Such an extension can be chosen after replacing $N$ by a suitable positive multiple if necessary. At every finite place $v$, the line bundle $\mathcal L$ defines a continuous model metric $\|\cdot\|_{\mathcal L,v}$ on $L$ over $\overline S_v^{\mathrm{an}}$. For $v\nmid N$, let $\widehat{\mathcal S}_v$ be the formal completion of $\mathcal S$ along its special fiber, and let $\widehat{\mathcal S}_{v,\eta}$ be its rigid generic fiber. Note that we will use this formal model and its generic fiber to construct the integral crystalline realization in Theorem~\ref{thm canonical crystallinity} and compare its highest Hodge line bundle with $\widehat{\mathcal L}_v$ in Proposition~\ref{prop hodge integral comparison}.

At each embedding $\sigma:E\hookrightarrow\mathbf C$, the polarization defines the Hodge metric on $S_\sigma(\mathbf C)$. Its normalization includes the automorphic coefficient line bundle attached to $\mathbf Q_\nu$. For the automorphic line bundle associated with $\Q_\nu$, we represent a vector by $[a,g]$, where $a\in\C$ and $g\in G(\mathbf A_f)$. We define its norm by
\begin{equation*}
    \|[a,g]\|_\infty=|a|_\infty\,|\nu(g)|_f,
    \qquad |\nu(g)|_f=\prod_p|\nu(g_p)|_p.
\end{equation*}
Here $(a,g)$ and $(\nu(\gamma)a,\gamma g)$ represent the same element for $\gamma\in G(\mathbf Q)$. The product formula and $|\nu(K)|_f=1$ make this norm well defined. Thus on the component represented by $g$, the squared Hodge norm is $|\nu(g)|_f$ times the positive Hermitian form associated with $q$.

Mumford's estimate shows that these metrics define an adelic extension. Choose continuous metrics $\|\cdot\|_{0,v}$ on $L$ over $\overline S_v(\mathbf C)$ and nonnegative Weil functions $\lambda_{D,v}$ for the boundary. For $x\in S_v(\mathbf C)$ and a local section $s$ with $s(x)\ne0$, the Hodge metric satisfies
\begin{equation}\label{eq hodge boundary growth}
    \left|\log\frac{\|s(x)\|_{\mathrm H,v}}{\|s(x)\|_{0,v}}\right|
    \le C\log\bigl(1+\lambda_{D,v}(x)\bigr)+C.
\end{equation}
Here $C>0$ depends on the chosen compactification, metrics, and Weil functions, but is independent of the infinite place $v$, the point $x$, and the local section $s$. In fact, on each connected component, the Hodge metric on $L$ comes from an invariant metric on the symmetric domain. Therefore, Mumford's theorem \cite[Main Theorem~3.1]{Mum} bounds $\|s\|_{\mathrm H,v}$ and its inverse by a polynomial in $1+\lambda_{D,v}$ for a local generator $s$ of the canonical extension of $L$. Since $\|s\|_{0,v}$ is locally bounded above and away from zero, taking logarithms gives \eqref{eq hodge boundary growth}. Also since the right hand side is $o(1+\lambda_{D,v})$ along $D$, Lemma~\ref{lem boundary correction} shows that the Hodge metrics at infinity and the model metrics at the finite places actually define the adelic line bundle
\begin{equation*}
    \overline L\in\widehat{\mathcal{P}ic}(S/\mathbf Z).
\end{equation*}

\subsection{Comparison with Weil heights}\label{sec weil comparison}

We now compare $h_{\overline L}$ with a Weil height, as needed in Section~\ref{sec cm height bound}. Fix an ample line bundle $A$ on $\overline S$ and a Weil height $h_A\ge1$. Let $h_L$ be the height obtained from the finite model metrics of $\mathcal L$ and continuous metrics on $L$ at infinity. The boundary estimate \eqref{eq hodge boundary growth} gives the following bound.

\begin{proposition}\label{prop height boundary comparison}
There is a constant $C$ depending only on the fixed data such that every $P\in S(\overline{\mathbf Q})$ satisfies
\begin{equation*}
    |h_{\overline L}(P)-h_L(P)|\le C\log h_A(P)+C.
\end{equation*}
\end{proposition}

\begin{proof}
Let $E'$ contain $P$, and put $n_w=[E'_w:\mathbb R]/[E':\mathbf Q]$ for the infinite places of $E'$. Choose an adelic metric on $\mathcal O(D)$, let $h_D$ be its height, and write $\lambda_{D,w}^{+}=\max\{\lambda_{D,w},0\}$ for the positive parts of its local Weil functions. At each place these Weil functions are bounded below, with bound zero at almost all finite places. Since $A$ is ample, the height inequality $h_D\le C_1h_A+C_1$ gives
\begin{equation*}
    \sum_{w\mid\infty}n_w\lambda_{D,w}^{+}(P)\le C_2h_A(P)+C_2.
\end{equation*}
Since $\sum_{w\mid\infty}n_w=1$, inequality~\eqref{eq hodge boundary growth} and concavity of the logarithm give
\begin{equation*}
    \begin{aligned}
    |h_{\overline L}(P)-h_L(P)|&\le C_3\sum_{w\mid\infty}n_w\log\bigl(1+\lambda_{D,w}^{+}(P)\bigr)+C_3\\
    &\le C_3\log\left(1+\sum_{w\mid\infty}n_w\lambda_{D,w}^{+}(P)\right)+C_3\\
    &\le C\log h_A(P)+C.
    \end{aligned}
\end{equation*}
\end{proof}

\subsection{Hodge--Tate norms}\label{sec ht points}

We now construct norms on the graded pieces of the de Rham filtration using an integral Galois lattice. Let $K$ be a finite extension of $\mathbf Q_p$. Write $G_K=\operatorname{Gal}(\overline K/K)$ and let $\mathbf C_p$ be the completion of $\overline K$, with $|p|=p^{-1}$. Let $V_{\mathbf Z_p}$ be a free $\mathbf Z_p$-module of rank $r$ with a continuous $G_K$-action, and put $V=V_{\mathbf Z_p}\otimes_{\mathbf Z_p}\mathbf Q_p$. The lattice $V_{\mathbf Z_p}\otimes_{\mathbf Z_p}\mathcal O_{\mathbf C_p}$ defines a norm on $V\otimes_{\mathbf Q_p}\mathbf C_p$: a $\mathbf Z_p$-basis of $V_{\mathbf Z_p}$ is orthonormal for this norm.

Give $\mathbf C_p(n)=\mathbf C_p\otimes_{\mathbf Z_p}\mathbf Z_p(n)$ the norm for which any generator of $\mathbf Z_p(n)$ has norm $1$. Let $B_{\mathrm{dR}}$ be Fontaine's de Rham period ring with its filtration. Choose a generator $\epsilon$ of $\mathbf Z_p(1)$, and let $t=\log([\epsilon])\in\operatorname{Fil}^1B_{\mathrm{dR}}$ be Fontaine's period. Under the standard identification
\begin{equation*}
    \operatorname{gr}^n B_{\mathrm{dR}}\simeq\mathbf C_p(n),
\end{equation*}
the class of $t^n$ corresponds to the generator $\epsilon^{\otimes n}$ of $\mathbf Z_p(n)$.

Assume that $V$ is Hodge--Tate. Set
\begin{equation*}
    D_{\mathrm{HT}}^n(V)=\bigl(V\otimes_{\mathbf Q_p}\mathbf C_p(n)\bigr)^{G_K}.
\end{equation*}
The Hodge--Tate decomposition identifies $D_{\mathrm{HT}}^n(V)\otimes_K\mathbf C_p(-n)$ with a subspace of $V\otimes\mathbf C_p$. Define the increasing filtration
\begin{equation*}
    F_{\le n}^{\mathrm{HT}}(V\otimes\mathbf C_p)=\bigoplus_{i\le n}D_{\mathrm{HT}}^i(V)\otimes_K\mathbf C_p(-i).
\end{equation*}
We restrict the norm on $V\otimes_{\mathbf Q_p}\mathbf C_p$ to $F_{\le n}^{\mathrm{HT}}$ and equip $F_{\le n}^{\mathrm{HT}}/F_{\le n-1}^{\mathrm{HT}}$ with the quotient norm. Explicitly, for $v\in F_{\le n}^{\mathrm{HT}}$, this norm is
\begin{equation*}
    \|v\bmod F_{\le n-1}^{\mathrm{HT}}\|=\inf_{w\in F_{\le n-1}^{\mathrm{HT}}}\|v+w\|.
\end{equation*}
Transport the norm through
\begin{equation*}
    D_{\mathrm{HT}}^n(V)\otimes_K\mathbf C_p\simeq\bigl(F_{\le n}^{\mathrm{HT}}/F_{\le n-1}^{\mathrm{HT}}\bigr)\otimes_{\mathbf C_p}\mathbf C_p(n)
\end{equation*}
and restrict it to $D_{\mathrm{HT}}^n(V)$. We denote it by $\|\cdot\|_{\mathrm{HT}}$.

If $V$ is de Rham, the filtered comparison isomorphism gives
\begin{equation*}
    \operatorname{gr}^n D_{\mathrm{dR}}(V)\simeq D_{\mathrm{HT}}^n(V),\qquad D_{\mathrm{dR}}(V)=\bigl(V\otimes_{\mathbf Q_p}B_{\mathrm{dR}}\bigr)^{G_K}.
\end{equation*}
We use this identification to metrize every graded piece of $D_{\mathrm{dR}}(V)$. In particular, if the weights lie in $[a,b]$ and $\operatorname{gr}^bD_{\mathrm{dR}}(V)$ has dimension one, it gives a norm on the one-dimensional space
\begin{equation*}
    L=\operatorname{gr}^bD_{\mathrm{dR}}(V)=\operatorname{Fil}^bD_{\mathrm{dR}}(V).
\end{equation*}
Note that with our convention, the cyclotomic character has Hodge--Tate weight $-1$. We will use this sign convention when applying \cite{DLMS} in the proof of Proposition~\ref{prop integral realization open}.

The tensor, exterior-power, and dual properties of the Hodge--Tate norms in Proposition~\ref{prop ht compatibility} follow from the following linear algebra lemma.

\begin{lemma}\label{lem ht linear algebra}
Let $V$ be a finite-dimensional $\mathbf C_p$-vector space equipped with a norm defined by a free $\mathcal O_{\mathbf C_p}$-lattice and a finite increasing filtration $F_{\le n}V$ by subspaces. Give each graded piece $\operatorname{gr}_n V=F_{\le n}V/F_{\le n-1}V$ the subquotient norm. Then $V$ admits an orthonormal basis adapted to the filtration.

Moreover, if $W$ is another such filtered normed vector space, then the natural isomorphisms
\begin{equation*}
    \begin{aligned}
        \operatorname{gr}(V\otimes W)&\simeq \operatorname{gr}V\otimes\operatorname{gr}W,\\
        \operatorname{gr}(\bigwedge^m V)&\simeq \bigwedge^m\operatorname{gr}V,\\
        \operatorname{gr}(V^\vee)&\simeq (\operatorname{gr}V)^\vee
    \end{aligned}
\end{equation*}
are isometries for the induced filtrations and subquotient norms, where the grading on the dual is reversed.
\end{lemma}

\begin{proof}
Choose a vector of norm one in the first nonzero step of the filtration. In a basis of the lattice, one of its coordinates is a unit, so it can replace the corresponding basis vector. The images of the other basis vectors are orthonormal in the quotient by the span of the chosen vector. By induction on dimension, we can choose an orthonormal basis adapted to the quotient filtration and lift it to the lattice. Note that the lifts and the first vector give the desired basis, since every nonzero step contains the first vector.

Since this basis is orthonormal and adapted to the filtration, it induces an orthonormal basis on each graded piece for the quotient norm. The induced bases on tensor products, exterior powers, and duals are also orthonormal and adapted to the filtrations. On each graded piece, the map identifies the two orthonormal bases and hence is an isometry.
\end{proof}

Later for comparisons in Theorem \ref{thm degree comparison on S}, we need the following properties.

\begin{proposition}\label{prop ht compatibility}
The Hodge--Tate norms have the following properties.
\begin{enumerate}
    \item The norms on the Hodge--Tate and de Rham graded pieces are unchanged if we replace $K$ by a finite extension.
    \item For tensor products and exterior powers, the maps on the graded pieces preserve the induced norms. The same holds for duals and for direct sums with the maximum norm.
    \item The map $s\mapsto t^{-m}(s\otimes\epsilon^{\otimes m})$ gives an isometry from each graded piece to the corresponding piece after twisting by $\mathbf Z_p(m)$.
    \item Suppose that $W_{\mathbf Z_p}\subset V_{\mathbf Z_p}$ is a $G_K$-stable sublattice of index $p^e$. Then for every integer $n$ and every $s\in\operatorname{gr}^{n}D_{\mathrm{dR}}(V)$, we have
    \begin{equation*}
        \|s\|_{\mathrm{HT},V_{\mathbf Z_p}}\le\|s\|_{\mathrm{HT},W_{\mathbf Z_p}}\le p^e\|s\|_{\mathrm{HT},V_{\mathbf Z_p}}.
    \end{equation*}
\end{enumerate}
\end{proposition}

\begin{proof}
Note that a finite extension of $K$ does not change the Hodge--Tate decomposition over $\mathbf C_p$ or the lattice norm on $V\otimes_{\mathbf Q_p}\mathbf C_p$. Thus the norms on the graded pieces are unchanged, which proves (1).

For (2), a key observation is that the subspace $F_{\le n}^{\mathrm{HT}}$ is spanned by tensors or wedges of vectors such that the sum of the Hodge--Tate weights of these factors is at most $n$. Note that on the dual the weights change sign. These are the filtrations in Lemma~\ref{lem ht linear algebra}, so the maps on the graded pieces preserve the norms. While on each graded piece of the direct sum, the norm of an element is the maximum of the norms of its components.

For (3), the class of $t^{-m}\epsilon^{\otimes m}$ in $\operatorname{gr}^{-m}D_{\mathrm{dR}}(\mathbf Q_p(m))$ corresponds to $\epsilon^{\otimes m}\otimes\epsilon^{\otimes(-m)}$. Both factors have norm one, so tensoring with this class preserves the norm by (2).

For (4), since the quotient $V_{\mathbf Z_p}/W_{\mathbf Z_p}$ is killed by $p^e$, we have
\begin{equation*}
    p^eV_{\mathbf Z_p}\subset W_{\mathbf Z_p}\subset V_{\mathbf Z_p}.
\end{equation*}
To compare the norms using these inclusions, recall that a larger lattice gives a smaller norm and that the norm defined by $p^eV_{\mathbf Z_p}$ is $p^e$ times that defined by $V_{\mathbf Z_p}$. This gives the two inequalities on $V\otimes_{\mathbf Q_p}\mathbf C_p$. Since the Hodge--Tate filtration depends only on $V$, restricting to each step in this filtration and taking quotient norms gives the inequalities in (4).
\end{proof}

We next compare the Hodge--Tate norm at classical points with a continuous metric on the compactification. In fact, the bounds are independent of the point. Later we will apply this estimate to the model metrics at the exceptional places in Proposition~\ref{prop local comparison on S}. For this purpose, we need to construct the Hodge--Tate filtration on a proper compactification. Let $X$ be smooth over $K$, and let $\overline X$ be a smooth proper compactification with normal crossings complement. Let $V_{\mathbf Z_p}$ be an integral local system on $X^{\mathrm{an}}$ whose rationalization $V$ is de Rham and whose geometric monodromy along the complement is unipotent. Also equip $\overline X$ with the corresponding log structure. By \cite[Corollary~6.3.4]{DLLZ1}, $V_{\mathbf Z_p}$ extends to the Kummer-\'etale site of $\overline X^{\mathrm{an}}$. On this pro-Kummer-\'etale site, write $\widehat V_{\mathbf Z_p}$ for the completed pullback of this extension, $\widehat{\mathcal O}_{\overline X}$ for the completed structure sheaf, and $\widehat{\mathcal O}_{\overline X}^{+}$ for its integral subsheaf. Let $\nu$ be the projection to the \'etale site of $\overline X^{\mathrm{an}}$. Put
\begin{equation*}
    \mathcal H=\widehat V_{\mathbf Z_p}\otimes_{\widehat{\mathbf Z}_p}\widehat{\mathcal O}_{\overline X},
    \qquad E_n=\operatorname{gr}^{n}D_{\mathrm{dR},\log}(V),
\end{equation*}
where $D_{\mathrm{dR},\log}(V)$ is the logarithmic de Rham realization of the extension after inverting $p$.

Since $V$ is de Rham on $X^{\mathrm{an}}$, we may apply \cite[Corollary~3.4.21]{DLLZ2} to identify its logarithmic de Rham and Riemann--Hilbert realizations after extension of scalars. Note that this isomorphism respects the filtrations. Taking the graded piece of degree zero then identifies the logarithmic Higgs bundle with the direct sum of the $E_n$ after extension to $\mathbf C_p$ and a twist by $-n$ on each summand. Hence the $E_n$ are vector bundles, as shown in \cite[Corollary~3.4.22]{DLLZ2}.

Next, we compare the logarithmic Higgs bundle with $\mathcal H$ on the pro-Kummer-\'etale site after extending scalars to $\mathcal O\mathbb C_{\log}$, i.e., the logarithmic period sheaf of degree zero. Since the boundary monodromy is unipotent, the proof of \cite[Theorem~3.2.12]{DLLZ2} shows that this comparison is an isomorphism on the whole compactification. Therefore, composing it with the preceding identification gives an isomorphism compatible with the Higgs fields:
\begin{equation*}
    \bigoplus_n\nu^*E_n\otimes\mathcal O\mathbb C_{\log}(-n)
    \xrightarrow{\sim}
    \mathcal H\otimes_{\widehat{\mathcal O}_{\overline X}}\mathcal O\mathbb C_{\log}.
\end{equation*}

Locally, this period sheaf is a polynomial algebra over the completed structure sheaf. The next algebraic lemma recovers a filtration of $\mathcal H$ by taking constant coefficients.

\begin{lemma}\label{lem polynomial filtration}
Let $A$ be a $\mathbf Q$-algebra, put $B=A[z_1,\ldots,z_d]$, and let $H$ and $E_0,\ldots,E_b$ be finite projective $A$-modules. Suppose that maps $E_i\to H\otimes_A B$ induce an isomorphism
\begin{equation*}
    \bigoplus_{i=0}^{b}E_i\otimes_A B\xrightarrow{\sim}H\otimes_A B.
\end{equation*}
Also suppose that $\partial E_i/\partial z_j\subset E_{i-1}$ for every $i,j$, where $E_{-1}=0$. Taking constant terms in $H\otimes_A B$ gives maps $E_i\to H$. Let $F_{\le n}H$ be the sum of the images of these maps for $i\le n$. Then the submodules $F_{\le n}H$ form a locally split filtration of $H$, and taking the constant term induces
\begin{equation*}
    E_n\xrightarrow{\sim}F_{\le n}H/F_{\le n-1}H.
\end{equation*}
Moreover,
\begin{equation*}
    (F_{\le n}H)\otimes_A B=\bigoplus_{i\le n}E_i\otimes_A B
\end{equation*}
inside $H\otimes_A B$.
\end{lemma}

\begin{proof}
By induction on $i$, we prove that the image of $E_i$ has polynomial degree at most $i$, and that every coefficient of positive degree belongs to $F_{\le i-1}H$. For $i=0$, every partial derivative vanishes, so the image is constant. Suppose the assertion is known for $i-1$. Note that every partial derivative of an element of $E_i$ lies in $E_{i-1}$, so it has degree at most $i-1$, and all its coefficients lie in $F_{\le i-1}H$. Now, for each nonconstant monomial, differentiate the polynomial with respect to a variable that occurs in it. The corresponding coefficient in the derivative is the original coefficient times the exponent of that variable, which is a positive integer and hence invertible in $A$. Hence the coefficient of each nonconstant monomial lies in $F_{\le i-1}H$, and the polynomial has degree at most $i$. As a consequence, $\bigoplus_{i\le n}E_i\otimes_A B$ is contained in $(F_{\le n}H)\otimes_A B$. 

For the reverse inclusion, we also argue by induction on $i$, starting with $F_{\le -1}H=0$. The nonconstant terms of an element in the image of $E_i$ lie in $(F_{\le i-1}H)\otimes_A B$, hence in $\bigoplus_{j<i}E_j\otimes_A B$ by induction. Therefore, subtracting these terms shows that the constant term lies in $\bigoplus_{j\le i}E_j\otimes_A B$. Since these constant terms together with $F_{\le i-1}H$ generate $F_{\le i}H$, this proves the reverse inclusion. We now use this equality to identify the graded pieces and show that the filtration is locally split. After extension to $B$, the quotient $F_{\le n}H/F_{\le n-1}H$ is identified with $E_n\otimes_A B$ by the constant-coefficient map. Since $A\to B$ is faithfully flat, this map is an isomorphism over $A$, while the decomposition of $H\otimes_A B$ also makes $(H/F_{\le n}H)\otimes_A B$ finite projective. This property descends to $A$, so the filtration is locally split.
\end{proof}

We apply this lemma on a toric chart, i.e., a local chart with $d$ coordinates adapted to the normal crossings boundary. On the pro-Kummer-\'etale cover mentioned in \cite[Corollary~2.3.17]{DLLZ2}, we have
\begin{equation*}
    \mathcal O\mathbb C_{\log}=\widehat{\mathcal O}_{\overline X}[y_1/t,\ldots,y_d/t].
\end{equation*}
The variables $y_j/t$ are the relative period coordinates of degree 0, while the Higgs field differentiates them and sends the $n$th Hodge piece to the $(n-1)$st piece; see \cite[Corollary 2.4.2 and equation (2.4.4)]{DLLZ2}. After a Tate twist, we can apply Lemma~\ref{lem polynomial filtration}, which gives a locally split filtration $F_{\le n}^{\mathrm{HT}}\mathcal H$ with
\begin{equation*}
    \operatorname{gr}^{\mathrm{HT}}_n\mathcal H\simeq\nu^*E_n\otimes\widehat{\mathcal O}_{\overline X}(-n).
\end{equation*}
Note that this filtration is independent of the toric chart. Indeed, after extension to $\mathcal O\mathbb C_{\log}$, its $n$th member is the sum of the Hodge pieces of degree at most $n$. This description is independent of the chart, and the extension is faithfully flat. The same description and the pullback compatibility of the filtered comparison show that the filtration commutes with pullback on the open variety; see \cite[Theorems 3.2.3(4) and 3.2.7(4)]{DLLZ2}. Thus the pullback of this filtration to a classical point $x$ of $X$ is the filtration used to define the Hodge--Tate norm at $x$. We now use the filtration on $\overline X$ to compare this norm with a continuous metric on $E_b$ uniformly in $x$.

\begin{proposition}\label{prop local uniform boundedness}
Suppose that $L=E_b$ has rank one, and let $\|\cdot\|_0$ be a continuous metric on $L$ over $\overline X^{\mathrm{an}}$. Then there exists a constant $C$ which depends only on the fixed local system, compactification, and metric, such that for every classical point $x\in X(\overline K)$ and every $0\ne s\in L_x$,
\begin{equation*}
    \left|\log\frac{\|s\|_{\mathrm{HT}}}{\|s\|_0}\right|\le C.
\end{equation*}
\end{proposition}

\begin{proof}
To prove this proposition, we compare the lattice norm with the norm given by a basis adapted to the Hodge--Tate filtration. Choose affinoid charts on which the $E_n$ are free and fix bases there. To obtain a basis of $\widehat V_{\mathbf Z_p}$ over each chart, take the finite Kummer-\'etale covers parametrizing bases of $V_{\mathbf Z_p}/p^m$, with transition maps given by reduction. Their inverse limit gives a covering in the pro-Kummer-\'etale site, and the bases modulo $p^m$ then give a basis of $\widehat V_{\mathbf Z_p}$ on this covering. We also adjoin all $p$-power roots of unity to trivialize the Tate twists.

Now we refine the covering by log affinoid perfectoid objects so that the filtration on $\mathcal H$ splits on each of them. On each such object, the bases of the $E_n$ and the generators of the Tate twists give bases of the graded pieces. Then we can lift these bases through a splitting to obtain a basis of $\mathcal H$ adapted to the filtration.

The two bases now give two norms on each fiber of $\mathcal H$: the lattice norm from $\widehat V_{\mathbf Z_p}$ and the maximum norm in the basis adapted to the filtration. The matrix relating the bases and its inverse have entries in the affinoid perfectoid algebra, so their entries are bounded on the object. Hence these two norms bound each other by constants independent of the point. Thus, by taking quotient norms on the top graded piece, we obtain the same bounds for the Hodge--Tate norm and the norm defined by the local basis of $E_b$.

It remains to obtain a bound independent of the chart. Since $\overline X^{\mathrm{an}}$ is quasi-compact, it is sufficient to consider only finitely many affinoid charts. Over each chart, we take a finite refinement by log affinoid perfectoid objects using \cite[Propositions~5.1.5 and~5.3.12]{DLLZ1}. Then we can take the maximum of the bounds for the matrices and their inverses on these finitely many objects. Finally, the ratio of $\|\cdot\|_0$ to a fixed local basis norm is bounded above and below on each affinoid. Taking the maximum then finishes the proof.
\end{proof}

\subsection{Prismatic integral realizations}\label{sec prismatic realization}

The crystalline norms in Section~\ref{sec crystalline norms} are defined by integral Hodge lattices. For this purpose, in this subsection Proposition~\ref{prop integral realization open} constructs these lattices from the specified \'etale local system and proves that they commute with pullback to integral points.

Let $k$ be a finite field of characteristic $p>2$, and let $\mathfrak X$ be a smooth formal scheme locally of finite type over $W(k)$. For a finite locally free prismatic $F$-crystal $\mathcal E$, we use the integral de Rham realization $D_{\mathrm{int}}(\mathcal E)$ of \cite[Definition~1.12 and Proposition~1.15]{IKY1}. On a formal affine $\operatorname{Spf}R_0$ with a formally \'etale map to a formal torus, the torus coordinates determine a Frobenius lift on $R_0$. The associated Breuil--Kisin prism is
\begin{equation*}
    \mathfrak S=R_0[[u]],\qquad E(u)=u-p,\qquad \varphi(u)=u^p.
\end{equation*}
Write $M=\mathcal E(\mathfrak S,(E(u)))$, $U=\varphi^*M$, and let $j:U\to M[1/E(u)]$ be the linearized Frobenius. The integral de Rham realization and its filtration are given by
\begin{equation}\label{eq prismatic de rham filtration}
    \begin{aligned}
    D_{\mathrm{int}}(\mathcal E)&=U/E(u)U,\\
    \operatorname{Fil}^iD_{\mathrm{int}}(\mathcal E)
        &=\operatorname{im}\bigl(j^{-1}(E(u)^iM)\longrightarrow U/E(u)U\bigr).
    \end{aligned}
\end{equation}
The inverse image is taken inside $U$; this is the local description of \cite[Proposition~1.15]{IKY1}. We say that $\mathcal E$ is locally filtered free if, locally on a prism $(A,(\xi))$, there are bases $e_j$ of $\varphi^*\mathcal E(A)$ and $m_j$ of $\mathcal E(A)$ such that $j(e_j)=\xi^{h_j}m_j$ for integers $h_j$. In the following, we use the covariant \'etale realization and the Tate normalization of Section~\ref{sec ht points}.

\begin{proposition}\label{prop integral realization open}
Let $V_{\mathbf Z_p}$ be a local system of free $\mathbf Z_p$-modules of rank $r$ on $\mathfrak X_\eta$. Suppose that $V=V_{\mathbf Z_p}[1/p]$ is crystalline with Hodge indices in $[0,d]$, where $d\le p-2$. Then there is a unique finite locally free prismatic $F$-crystal $\mathcal E$ with \'etale realization $V_{\mathbf Z_p}$, and $\mathcal E$ has height at most $d$. Locally on each prism $(A,(\xi))$, one can choose bases in which $j$ is diagonal with entries that are powers of $\xi$. The graded pieces of $D_{\mathrm{int}}(\mathcal E)$ are locally free, and the canonical isomorphism $D_{\mathrm{int}}(\mathcal E)[1/p]\simeq D_{\mathrm{dR}}(V)$ identifies the two filtrations. $D_{\mathrm{int}}(\mathcal E)$ and its filtration also commute with taking pullback to integral points over finite extensions of $\operatorname{Frac}W(k)$. 

Moreover, tensor products, duals, and direct summands of these crystals are locally filtered free, and these operations commute with the construction of $D_{\mathrm{int}}$ and its filtration. If the Hodge indices of $V$ lie in $[a,b]$ with $b-a\le p-2$, then there is a finite locally free prismatic $F$-crystal with \'etale realization $V_{\mathbf Z_p}$.
\end{proposition}

\begin{proof}
The proof is divided into three steps. We first construct the crystal and identify its rational filtration. By comparing Frobenius at an unramified section and at the generic point, we prove that the integral Hodge graded modules are locally free. These bases then allow us to verify compatibility with pullback to integral points and with tensor operations.

\noindent\textbf{Step~1.} We apply \cite[Theorem~3.29, Remark~3.38, and \S3.6]{DLMS} to $V_{\mathbf Z_p}^{\vee}$. Their realization is contravariant and assigns weight $1$ to the cyclotomic character, so the crystal has our covariant realization $V_{\mathbf Z_p}$ and height at most $d$. Since the base is unramified and $d<p-1$, it is finite locally free, and full faithfulness gives uniqueness. On the prism above,
\begin{equation*}
    E(u)^dM\subseteq j(U)\subseteq M.
\end{equation*}

Choose a faithfully flat perfectoid cover as in \cite[Lemma~1.15]{IKY2}. After passing to a refined perfectoid cover, we may further assume that the local system is constant. Write $\widehat{\mathcal O}$ for its completed structure sheaf, $B^+=B_{\mathrm{dR}}^+$ for its period ring, and $N_B=V_{\mathbf Z_p}\otimes B^+$. By \cite[(3.2.2)]{IKY2}, we identify $M\otimes B^+$ with $N_B$. Thus $j(U\otimes B^+)$ is a lattice in $V\otimes B_{\mathrm{dR}}$.  The proof of \cite[Theorem~3.21]{IKY2} then gives
\begin{equation*}
    \Xi=j(U\otimes B^+)=\bigl(D_{\mathrm{dR}}(V)\otimes\mathcal O B_{\mathrm{dR}}^+\bigr)^{\nabla=0}\subset V\otimes B_{\mathrm{dR}}.
\end{equation*}
Here we use the de Rham comparison to view the horizontal sections as a submodule of $V\otimes B_{\mathrm{dR}}$. The lift of the coordinates on the perfectoid cover identifies $\Xi$ with $D_{\mathrm{dR}}(V)\otimes B^+$. Now we restrict the product filtration to $D_{\mathrm{dR}}(V)\otimes B^+$. By \cite[Construction~2.28 and Proposition~2.36]{GR}, the $i$th step of this filtration corresponds to $\Xi\cap t^iN_B$. Taking the image in $\Xi/t\Xi$, we then have
\begin{equation*}
    \frac{(\Xi\cap t^iN_B)+t\Xi}{t\Xi}\simeq\operatorname{Fil}^iD_{\mathrm{dR}}(V)\otimes\widehat{\mathcal O}.
\end{equation*}
Here $t$ is the Tate period, and $B^+\to\widehat{\mathcal O}$ is the quotient map modulo $t$. By Griffiths transversality, a derivative of order $m$ sends $\operatorname{Fil}^iD_{\mathrm{dR}}(V)$ into $\operatorname{Fil}^{i-m}D_{\mathrm{dR}}(V)$. The corresponding monomial lies in $\operatorname{Fil}^m$ of the period ring, so each term of the Taylor expansion lies in $\operatorname{Fil}^i$ of the tensor product.

Now, we compare the Hodge filtration with the filtration in \eqref{eq prismatic de rham filtration}. First note that $E(u)B^+=tB^+$. Since the map modulo $E(u)$ is faithfully flat and $E(u)$ is a nonzero divisor on both sides, the maps
\begin{equation*}
    \mathfrak S[1/p]/E(u)^m\longrightarrow B^+/E(u)^m
\end{equation*}
are faithfully flat for every $m\ge1$. For $i\ge0$, put $F^iU=j^{-1}(E(u)^iM)$. The identity
\begin{equation*}
    F^iU/E(u)^iU
    =\ker\bigl(U/E(u)^iU\longrightarrow M/E(u)^iM\bigr)
\end{equation*}
then identifies the rationalization of \eqref{eq prismatic de rham filtration} with the Hodge filtration on $D_{\mathrm{dR}}(V)$. 

\noindent\textbf{Step~2.} Let $x$ be a closed point of the special fiber of $\operatorname{Spf}R_0$ with residue field $k'$. Write $R$ for the completed local ring at $x$ and put $W'=W(k')$. Let $T_1,\ldots,T_n\in R_0^\times$ be the pullbacks of the coordinates of the formal torus. Put $t_i=T_i/[T_i(x)]-1$, where $[T_i(x)]\in W'$ is the Teichm\"uller lift of $T_i(x)$. Since the map to the formal torus is formally \'etale, $R=W'[[t_1,\ldots,t_n]]$. Note that on $W'$, $\varphi$ is the Witt vector Frobenius, and $\varphi(T_i)=T_i^p$. Hence
\begin{equation*}
    \varphi(t_i)=(1+t_i)^p-1.
\end{equation*}
Thus the map $R\to W'$ given by $t_i\mapsto0$ defines a section $\operatorname{Spf}W'\to\operatorname{Spf}R$ that commutes with Frobenius.

We keep the notation $M,U,j,F^iU$ after extending scalars to $R[[u]]$. Since $\mathfrak S\to R[[u]]$ is flat, we still have $F^iU=j^{-1}(E(u)^iM)$. For convenience, let $M_0,U_0,j_0$ be the base changes of $M,U,j$ along $R[[u]]\to W'[[u]]$, and put $F^iU_0=j_0^{-1}(E(u)^iM_0)$. The comparison in Step~1 and \cite[Theorem~3.9(ii)--(iii)]{LZ} give the same Hodge indices $h_1,\ldots,h_r\in[0,d]$ at this section and at the generic point of $R$. Also by \cite[Theorem~7.9 and Remark~7.11]{BS}, $M_0$ is the classical Kisin module associated with the pullback of $V_{\mathbf Z_p}$ to the chosen section. Since the realization in \cite[Theorem~4.20]{GLS} is contravariant, we apply the theorem to the dual of the representation at the section. Thus, we obtain bases of $U_0$ and $M_0$ such that the matrix of $j_0$ is $\operatorname{diag}(E(u)^{h_1},\ldots,E(u)^{h_r})$.

Now for $i\ge1$, set
\begin{equation*}
    C_i=\operatorname{coker}\bigl(U\xrightarrow{j}M/E(u)^iM\bigr),
    \qquad m_i=\sum_{j=1}^r\min(i,h_j).
\end{equation*}
The module $C_i$ is finite over $R$, and its specialization to $W'$ is free of rank $m_i$. Therefore, Nakayama's lemma implies $R^{m_i}\twoheadrightarrow C_i$. To compute the rank of $C_i$, we first localize $R[[u]]$ by $R\setminus\{0\}$ and then complete with respect to $(E(u))$, which gives the discrete valuation ring $\operatorname{Frac}(R)[[E(u)]]$. The rational filtration established in Step~1 shows that the elementary divisors of $j$ over this ring are $E(u)^{h_1},\ldots,E(u)^{h_r}$. Thus, by Smith normal form we have
\begin{equation*}
    \dim_{\operatorname{Frac}(R)}\bigl(C_i\otimes_R\operatorname{Frac}(R)\bigr)=\sum_{j=1}^r\min(i,h_j)=m_i.
\end{equation*}
Since $R$ is a domain, the kernel of the surjection $R^{m_i}\twoheadrightarrow C_i$ constructed above is a torsion-free module of rank zero and hence vanishes. Thus $C_i$ is free.

It follows that the exact sequence
\begin{equation*}
    0\longrightarrow U/F^iU\longrightarrow M/E(u)^iM\longrightarrow C_i\longrightarrow0
\end{equation*}
splits over $R$, so $U/F^iU$ is free and specialization identifies $F^iU\otimes_R W'$ with $F^iU_0$. If $\overline U=U/E(u)U$ and $\overline F^i=\operatorname{im}(F^iU\to\overline U)$, cancellation of $E(u)$ gives
\begin{equation*}
    F^iU\cap E(u)U=E(u)F^{i-1}U,
    \qquad \overline F^i=F^iU/E(u)F^{i-1}U.
\end{equation*}
Thus tensoring $\overline F^\bullet$ with $W'$ over $R$ gives the filtration on $U_0/E(u)U_0$, and the same holds for the graded pieces. We choose a basis of each $\operatorname{gr}^i\overline F_0$. By the identification above, we can lift the basis elements to $\overline F^i$, and the lifts of degree $i$ map to a basis of $(\operatorname{gr}^i\overline F)\otimes_R W'$. Hence their images generate $\operatorname{gr}^i\overline F$ by Nakayama's lemma. It follows by descending induction on $i$ that the lifts of degrees at least $i$ generate $\overline F^i$. Since $\overline F^0=\overline U$ and $\overline F^{d+1}=0$, these $r$ elements in fact form a basis of $\overline U$ over $R$. Moreover, each $\overline F^i$ is spanned by a subset of this basis. Therefore, its graded modules are free over $R$, and their local freeness on $\mathfrak X$ follows from faithful flatness of completion at the closed points of the special fiber.

\noindent\textbf{Step~3.} By Step~2, we may work locally on $\operatorname{Spf}R_0$ and choose a basis of $U/E(u)U$ adapted to the filtration. Order this basis so that its $j$th element has degree $h_j$, and lift this element to $e_j\in F^{h_j}U$. Then the $e_j$ form a basis of $U$ by Nakayama's lemma. We also write $j(e_j)=E(u)^{h_j}m_j$ with $m_j\in M$.

For $i\ge 1$, the images of the $e_j$ with $h_j\ge i$ generate $\overline F^i$. Since the kernel of $F^iU\to\overline F^i$ is $E(u)F^{i-1}U$, we have
\begin{equation*}
    F^iU=\sum_{h_j\ge i}\mathfrak S e_j+E(u)F^{i-1}U.
\end{equation*}
Thus induction from $F^0U=U$ gives
\begin{equation}\label{eq prismatic filtered basis}
    j(e_j)=E(u)^{h_j}m_j,\qquad F^iU=\bigoplus_{j=1}^r E(u)^{\max(i-h_j,0)}\mathfrak S e_j.
\end{equation}
Taking $i=d$ in \eqref{eq prismatic filtered basis}, we see that the $E(u)^d m_j$ generate $j(F^dU)$. By Step~1, $E(u)^dM\subseteq j(U)$, so $j(F^dU)=E(u)^dM$. Thus the $m_j$ generate the free module $M$ of rank $r$ and hence form a basis. This proves the assertion about bases in \cite[Lemma~2.23]{IKY1} in our case.

We now check that the filtration commutes with pullback. For this, we work with Breuil--Kisin prisms, which cover the final object of the prismatic topos by \cite[Proposition~1.16]{IKY2}. Let $f:(\mathfrak S,(E(u)))\to(A,I)$ be a morphism of prisms. Since $f(E(u))$ generates $I$, the formula \eqref{eq prismatic filtered basis} holds after pullback along $f$. Hence the integral de Rham filtration commutes with pullback to an integral point even over a ramified extension. On common covers it also identifies the reductions of the modules in \eqref{eq prismatic de rham filtration}, so these modules and their filtrations descend and agree on overlaps. The formula \eqref{eq prismatic filtered basis} also gives the properties for tensor products, duals, and integral idempotents, while a Tate twist reduces the general interval $[a,b]$ to $[0,b-a]$.
\end{proof}

\subsection{Crystalline norms and CM tori}\label{sec crystalline norms}

In this subsection, we define the crystalline norms using Proposition~\ref{prop integral realization open} and compare them with the Hodge--Tate norms. Theorem~\ref{thm local norm comparison} gives the explicit comparison that will be used in Proposition~\ref{prop local comparison on S}. For CM tori, we apply this comparison to the prismatic $F$-crystals given by Lemma~\ref{lem toric crystalline good prime}.

Let $K/\mathbf Q_p$ be a finite extension and let $\mathcal E$ be a finite and locally free prismatic $F$-crystal on $\operatorname{Spf}\mathcal O_K$. Fix an isomorphism between the \'etale realization of $\mathcal E$ and $V_{\mathbf Z_p}$. Assume that on each prism $(A,(\xi))$, we can locally choose bases such that the linearized Frobenius $j$ of $\mathcal E$ is diagonal with entries that are powers of $\xi$. Suppose $V=V_{\mathbf Z_p}[1/p]$. The de Rham comparison identifies $D_{\mathrm{int}}(\mathcal E)[1/p]$ with $D_{\mathrm{dR}}(V)$ as filtered modules. Thus, for each $n$, the lattice
\begin{equation*}
    \operatorname{gr}^n D_{\mathrm{int}}(\mathcal E)\subset \operatorname{gr}^n D_{\mathrm{dR}}(V)
\end{equation*}
defines a norm, which we denote by $\|\cdot\|_{\mathrm{cris}}$. If $\mathcal E$ is pulled back along an integral point from a crystal as in Proposition~\ref{prop integral realization open}, then these lattices are the pullbacks of the graded pieces of $D_{\mathrm{int}}$ for that crystal.

We will also use the effect of changing the \'etale lattice in Proposition~\ref{prop ainf norm}. If $p^eV_{\mathbf Z_p}\subset W_{\mathbf Z_p}\subset V_{\mathbf Z_p}$ and both lattices have locally filtered free realizations, full faithfulness lifts the inclusion and multiplication by $p^e$ to morphisms of crystals. On $\operatorname{gr}^nD_{\mathrm{int}}$, both composites are multiplication by $p^e$. Hence
\begin{equation*}
    \|s\|_{\mathrm{cris},V_{\mathbf Z_p}}\le\|s\|_{\mathrm{cris},W_{\mathbf Z_p}}\le p^e\|s\|_{\mathrm{cris},V_{\mathbf Z_p}}.
\end{equation*}
At integral points, we use \cite[Theorem~5.6]{BS} for this full faithfulness.

Now, we compare the crystalline norms defined above with the Hodge--Tate norms of Section~\ref{sec ht points}.

\begin{theorem}\label{thm local norm comparison}
Suppose that $\mathcal E$ is locally filtered free, that $V_{\mathbf Z_p}$ has rank $r\ge1$, and that its Hodge--Tate weights lie in $[a,b]$. Then on every Hodge graded piece,
\begin{equation*}
    p^{-\frac{(b-a)(r-1)}{p-1}}\|s\|_{\mathrm{HT}}
       \le\|s\|_{\mathrm{cris}}
       \le p^{\frac{(b-a)(r-1)}{p-1}}\|s\|_{\mathrm{HT}}.
\end{equation*}
If all weights are equal, the norms agree. This estimate also holds at every integral point of a locally filtered free prismatic $F$-crystal, independently of the point and its residue field.
\end{theorem}

\begin{proof}
The idea of proof is straightforward. We first show that the value of the crystal on the Fontaine prism is contained in the \'etale lattice tensored with $A_{\inf}$. This inclusion gives the first inequality. Applying this inequality to the dual after a Tate twist gives the other. For clarity, we divide the proof into three steps.

\noindent\textbf{Step~1.} We first compute how Tate twists affect the two norms, so that we can reduce to weights in $[0,d]$. The formula \eqref{eq prismatic filtered basis} then describes the Nygaard filtration on the Fontaine prism. This allows us to use the integral comparison of \cite{BMS} to compare this module with the original \'etale lattice.

Suppose $A_{\inf}=W(\mathcal O_{\mathbf C_p}^{\flat})$. For a compatible system $\epsilon$ of primitive $p$-power roots of unity, write
\begin{equation*}
    \mu=[\epsilon]-1,\qquad c=\varphi^{-1}(\mu),\qquad
    \xi=\mu/c,\qquad t=\log(1+\mu).
\end{equation*}
Then $\ker\theta=(\xi)$ and $\theta(c)=\zeta_p-1$. In the convention for the prism $(A_{\inf},(\xi))$, the module of $\mathbf Z_p(-w)$ and the image of its linearized Frobenius are
\begin{equation*}
    c^wA_{\inf}\otimes\mathbf Z_p(-w),\qquad
    \mu^wA_{\inf}\otimes\mathbf Z_p(-w).
\end{equation*}
These are \cite[Example~4.24]{BMS} transported by inverse Frobenius. Since $\theta(\mu/t)=1$, their de Rham generator agrees with $t^we_{-w}$ up to a unit of reduction $1$. Thus taking Tate twist preserves the crystalline norms, as it preserves the Hodge--Tate norms by Proposition~\ref{prop ht compatibility}. We may put the weights in $[0,d]$, with $d=b-a$.

Evaluate $\mathcal E$ on the Fontaine prism and set
\begin{equation*}
    M=\mathcal E(A_{\inf},(\xi)),\qquad U=\varphi^*M,
    \qquad N=V_{\mathbf Z_p}\otimes A_{\inf}.
\end{equation*}
The formula \eqref{eq prismatic filtered basis} gives bases $(e_j)$ of $U$ and $(m_j)$ of $M$ on the Fontaine prism such that
\begin{equation}\label{eq norm prismatic basis}
    j(e_j)=\xi^{h_j}m_j,\qquad
    F^iU=\bigoplus_j\xi^{\max(i-h_j,0)}A_{\inf}e_j, \qquad 0\le h_j\le d.
\end{equation}
Here $F^iU=j^{-1}(\xi^iM)$, and the integral de Rham realization over $\mathcal O_{\mathbf C_p}$ is $U/\xi U$ with the image filtration.

By \cite[Corollary~3.8]{BS}, the \'etale realization gives an isomorphism
\begin{equation*}
    M\otimes_{A_{\inf}}W(\mathbf C_p^\flat)\simeq V_{\mathbf Z_p}\otimes_{\mathbf Z_p}W(\mathbf C_p^\flat).
\end{equation*}
Under this identification, Frobenius acts by $1\otimes\varphi$, and $j$ is its linearization. In the convention of \cite{BMS}, $U$ is a Breuil--Kisin--Fargues module. By the proof of \cite[Lemma~4.26]{BMS}, if a Breuil--Kisin--Fargues module is stable under inverse Frobenius, then every element fixed by Frobenius after extending scalars to $W(\mathbf C_p^\flat)$ already belongs to the original module. Applying this fact to $U^\vee$ and to $U\{d\}=\mu^{-d}U\otimes\mathbf Z_p(d)$ gives
\begin{equation*}
    \mu^dN\subseteq j(U)\subseteq N.
\end{equation*}
These two applications use $j(U)\subseteq M$ and $\xi^dM\subseteq j(U)$, respectively. Applying $1\otimes\varphi^{-1}$ to these inclusions gives
\begin{equation}\label{eq prismatic etale bounds}
    c^dN\subseteq M\subseteq N.
\end{equation}
Since $c$ is a unit in $B_{\mathrm{dR}}^+$, we have $M\otimes B_{\mathrm{dR}}^+=V\otimes B_{\mathrm{dR}}^+$.

\noindent\textbf{Step~2.} Next, we use the comparison over $B_{\mathrm{dR}}^+$ to identify the Hodge--Tate graded pieces and establish the first inequality between the two norms.

By the de Rham comparison in \cite[Proposition~5.3, Remark~5.4, and Construction~5.5]{BS}, we have
\begin{equation*}
    \Xi=j(U\otimes B_{\mathrm{dR}}^+)=D_{\mathrm{dR}}(V)\otimes_KB_{\mathrm{dR}}^+\subset V\otimes B_{\mathrm{dR}}.
\end{equation*}
Choose a basis $f_j$ of $D_{\mathrm{dR}}(V)$ adapted to its Hodge filtration, with degrees $h_j$. Since the de Rham comparison is an isomorphism of filtered $B_{\mathrm{dR}}$-modules, the basis $(f_j)$ gives
\begin{equation*}
    \begin{aligned}
    V\otimes B_{\mathrm{dR}}^+&=\bigoplus_j t^{-h_j}B_{\mathrm{dR}}^+f_j,\\
    \Xi\cap t^i(V\otimes B_{\mathrm{dR}}^+)&=\bigoplus_j t^{\max(i-h_j,0)}B_{\mathrm{dR}}^+f_j.
    \end{aligned}
\end{equation*}
The map $x\mapsto\theta(t^{-i}x)$ sends the intersection above onto $F_{\le i}^{\mathrm{HT}}$ and its submodule contained in $t\Xi$ onto $F_{\le i-1}^{\mathrm{HT}}$. It follows that the map
\begin{equation*}
    F^iU\longrightarrow F_{\le i}^{\mathrm{HT}}/F_{\le i-1}^{\mathrm{HT}}, \qquad x\longmapsto[\theta(t^{-i}j(x))]
\end{equation*}
agrees with the Hodge--Tate comparison on the $i$th Hodge graded piece after inverting $p$. Here we identify $\operatorname{gr}^i B_{\mathrm{dR}}$ with $\mathbf C_p(i)$ by sending the class of $t^i$ to $\epsilon^{\otimes i}$ as in Section~\ref{sec ht points}. By \eqref{eq norm prismatic basis}, the image of $F^iU\otimes B_{\mathrm{dR}}^+$ under $j$ is $\Xi\cap t^i(V\otimes B_{\mathrm{dR}}^+)$. Note that this map is independent of the choice of lift, since two lifts differ by an element of $\xi F^{i-1}U$ whose image lies in $F_{\le i-1}^{\mathrm{HT}}$.

For $x\in F^iU$, the inclusion $M\subseteq N$ gives $\xi^{-i}j(x)\in N$. Since
\begin{equation*}
    \theta(\xi/t)=(\zeta_p-1)^{-1},\qquad|\zeta_p-1|=p^{-1/(p-1)},
\end{equation*}
the representative above has norm at most $p^{i/(p-1)}$, and passing to the quotient does not increase this norm. Thus we have
\begin{equation}\label{eq norm graded inclusion}
    \|s\|_{\mathrm{HT}}\le p^{i/(p-1)}\|s\|_{\mathrm{cris}}\quad\text{on }\operatorname{gr}^iD_{\mathrm{dR}}(V).
\end{equation}

\noindent\textbf{Step~3.} Now we prove the reverse inequality by applying \eqref{eq norm graded inclusion} to $\mathcal E^\vee(-d)$. The bases in \eqref{eq norm prismatic basis} identify the crystalline norm on the graded module of the dual with the dual norm on the opposite graded piece, while Proposition~\ref{prop ht compatibility} gives the same statement for Hodge--Tate norms. For $\mathcal E^\vee(-d)$, we can again choose local bases such that the matrix of the linearized Frobenius is diagonal. The diagonal entries are $\xi^{d-h_j}$, and these exponents lie in $[0,d]$. Apply \eqref{eq norm graded inclusion} to $\operatorname{gr}^{d-i}D_{\mathrm{dR}}(V^\vee(-d))$, and then take dual norms, we have
\begin{equation*}
    p^{-i/(p-1)}\|s\|_{\mathrm{HT}}
       \le\|s\|_{\mathrm{cris}}
       \le p^{(d-i)/(p-1)}\|s\|_{\mathrm{HT}}.
\end{equation*}
If $r\ge2$, this finishes the proof. If all degrees are equal, a Tate twist makes them zero, and \eqref{eq prismatic etale bounds} gives $M=N$; the comparison in degree zero then identifies these two lattices defining the norms. This also proves the case $r=1$. Note that pull back preserves the bases and the comparisons used above, so the same estimate applies at every integral point with the same constant.
\end{proof}

The next lemma gives crystalline representations attached to CM tori. Its fiber at a fixed CM point provides the arithmetic input that is used in Theorem~\ref{thm canonical crystallinity}.

\begin{lemma}\label{lem toric crystalline good prime}
Let $T$ be a torus and $(T,h)$ a Shimura datum with reflex field $E$. Suppose that $p>2$ and $T_{\mathbf Q_p}$ is unramified, and let $\mathcal T$ be its smooth model over $\mathbf Z_p$. Take $K=K^p\mathcal T(\mathbf Z_p)$, with $K^p$ small enough that the canonical local systems associated with representations of $T^c$ are defined on $S_K(T,h)$. Let $v\mid p$ be a place of $E$ and $x$ a closed point over $E_v$ with residue field $F$. Then $E_v/\mathbf Q_p$ and $F/E_v$ are unramified. 

Moreover, for every representation $V$ of $T^c$, the fiber $V_x$ of the associated local system is crystalline. If $K_p$ preserves the lattice $V_{\mathbf Z_p}$ and a Tate twist makes its Hodge indices in $[0,p-2]$, then Proposition~\ref{prop integral realization open} gives a unique prismatic $F$-crystal over $\mathcal O_F$ whose \'etale realization is $(V_{\mathbf Z_p})_x$. Moreover, this crystal is finite locally free and locally filtered free, and its crystalline norms are preserved under finite extensions of $F$.
\end{lemma}

\begin{proof}
We apply Shimura reciprocity to the point and to the local system. Since $T_{\mathbf Q_p}$ is unramified, the inertia subgroup of $G_{\mathbf Q_p}$ fixes the Hodge cocharacter and hence $E_v/\mathbf Q_p$ is unramified. At $v$, the reflex norm gives a continuous homomorphism $E_v^\times\to T(\mathbf Q_p)$. The image of $\mathcal O_{E_v}^{\times}$ is compact and hence lies in the maximal compact subgroup $\mathcal T(\mathbf Z_p)$. Therefore by Shimura reciprocity, inertia subgroup at $v$ fixes every point at level $K$, so $F/E_v$ is unramified.

For the second claim, we again use Shimura reciprocity. With our convention for the Artin map, the Artin symbol of $u\in\mathcal O_F^\times$ acts on $V_x$ through the image of $N_{F/E_v}(u)^{-1}$ under the reflex norm at $v$. After extending coefficients to split $T$, each character is a product of conjugates of Lubin--Tate characters and an unramified character, by \cite[Proposition~B.4(i) and the following paragraph]{Con}. Hence $V_x$ is crystalline.

Finally, Proposition~\ref{prop integral realization open} gives the desired integral realization over $\mathcal O_F$. Therefore, for any finite extension $F'/F$, the pullback to $\operatorname{Spf}\mathcal O_{F'}$ has \'etale realization $(V_{\mathbf Z_p})_x|_{G_{F'}}$, and by \cite[Theorem~5.6]{BS}, it is the unique crystal with this realization. By Proposition~\ref{prop integral realization open}, the filtration on the de Rham lattice commutes with this pullback. Thus the lattices defining the crystalline norms agree after extending scalars to $\mathcal O_{\mathbf C_p}$.
\end{proof}

The following lemma identifies the integral de Rham realization of the prismatic crystal with the first de Rham cohomology of the abelian scheme as filtered modules. It will be used in Proposition~\ref{prop hodge integral comparison} at the fixed CM point.

\begin{lemma}\label{lem abelian integral comparison}
Let $K/\mathbf Q_p$ be finite, let $\mathcal A/\mathcal O_K$ be an abelian scheme with generic fiber $A$, and put $T=H^1_{\mathrm{\acute et}}(A_{\mathbf C_p},\mathbf Z_p)$. Let $\mathcal E$ be a finite locally free prismatic $F$-crystal on $\operatorname{Spf}\mathcal O_K$, with locally filtered free Nygaard filtration and specified \'etale realization $T$. Under the geometric de Rham comparison,
\begin{equation*}
    D_{\mathrm{int}}(\mathcal E)=H^1_{\mathrm{dR}}(\mathcal A/\mathcal O_K)
\end{equation*}
as filtered lattices in $H^1_{\mathrm{dR}}(A/K)$. This equality commutes with finite extensions of $K$. If $K/\mathbf Q_p$ is unramified and $p>2$, Proposition~\ref{prop integral realization open} gives such a crystal for $T$.
\end{lemma}

\begin{proof}
The main idea is to identify the two Breuil--Kisin--Fargues modules through their common \'etale realization and $B_{\mathrm{dR}}^+$-lattice, and then compare their integral de Rham realizations by specialization. On the Fontaine prism $(A_{\inf},(\xi))$, suppose
\begin{equation*}
    M=\mathcal E(A_{\inf},(\xi)),\qquad U=\varphi^*M.
\end{equation*}
Let $j:U\to M[1/\xi]$ be the linearized Frobenius. The pointwise rational comparison in \cite[Proposition~5.3 and Construction~5.5]{BS} identifies the filtration indices with those of $H^1$, namely $0$ and $1$. Hence the local basis description of $\mathcal E$ shows that $j(U)\subset M$. The linearized Frobenius on $U$ is $\varphi^*j$, so $U$ is a finite free Breuil--Kisin--Fargues module in the sense of \cite{BMS}. Since the \'etale realization of $U$ is $T$, the pointwise comparison of \cite[Proposition~5.3, Remark~5.4, and Construction~5.5]{BS} identifies its $B_{\mathrm{dR}}^+$-lattice with that of the de Rham cohomology of $A$, which implies
\begin{equation*}
    \Xi=j(U\otimes_{A_{\inf}}B_{\mathrm{dR}}^+)=H^1_{\mathrm{dR}}(A/K)\otimes_KB_{\mathrm{dR}}^+\subset T\otimes_{\mathbf Z_p}B_{\mathrm{dR}}.
\end{equation*}
The de Rham and Hodge cohomology modules of an abelian scheme are finite locally free and commute with base change, by \cite[Proposition~2.5.2(i)--(ii)]{BBM}. Hence \cite[Remark~14.4 and Theorem~14.5(iii)]{BMS} imply that $H^1_{A_{\inf}}(\widehat{\mathcal A}_{\mathcal O_{\mathbf C_p}})$ and $H^2_{A_{\inf}}(\widehat{\mathcal A}_{\mathcal O_{\mathbf C_p}})$ are finite free. By \cite[Theorem~13.1, Remark~13.20, and Theorem~14.5]{BMS}, the first has the same pair $(T,\Xi)$, where the embedding of $\Xi$ is the geometric comparison. The full faithfulness of \cite[Theorem~4.28]{BMS} therefore gives an isomorphism
\begin{equation*}
    U\xrightarrow{\sim}H^1_{A_{\inf}}(\widehat{\mathcal A}_{\mathcal O_{\mathbf C_p}})
\end{equation*}
inducing the identity on both $T$ and $\Xi$.

The comparison of \cite[Theorem~14.3(ii)]{BMS} now implies an isomorphism
\begin{equation*}
    U/\xi U\xrightarrow{\sim}H^1_{\mathrm{dR}}(\mathcal A/\mathcal O_K)\otimes_{\mathcal O_K}\mathcal O_{\mathbf C_p}.
\end{equation*}
Indeed, $H^2_{A_{\inf}}$ is free, so multiplication by $\xi$ on it is injective. The long exact sequence for reduction modulo $\xi$ then identifies the first cohomology of the reduced complex with $H^1_{A_{\inf}}/\xi H^1_{A_{\inf}}$. Here $U/\xi U=D_{\mathrm{int}}(\mathcal E)\otimes_{\mathcal O_K}\mathcal O_{\mathbf C_p}$. By \cite[Theorem~14.5(i)]{BMS} and the description of reduction modulo $\xi$ in the proof of \cite[Proposition~11.5]{IIK}, the isomorphism above agrees with the geometric de Rham comparison after inverting $p$.

Note that these two filtrations agree after inverting $p$. Since the quotient by each step is torsion-free, each step is the intersection of the corresponding $\mathbf C_p$-subspace with the common lattice. Then these filtrations actually agree over $\mathcal O_{\mathbf C_p}$, and faithful flatness of $\mathcal O_K\to\mathcal O_{\mathbf C_p}$ proves the statement over $\mathcal O_K$. Let $K'/K$ be finite. By \eqref{eq prismatic filtered basis}, $D_{\mathrm{int}}(\mathcal E)$ and its filtration commute with extension of scalars to $\mathcal O_{K'}$. The same holds for $H^1_{\mathrm{dR}}(\mathcal A/\mathcal O_K)$ with its Hodge filtration. Thus tensoring with $\mathcal O_{K'}$ gives the equality over $\mathcal O_{K'}$. If $K/\mathbf Q_p$ is unramified and $p>2$, then $T[1/p]$ is crystalline by \cite[Theorem~14.6(i)]{BMS}, with Hodge indices in $[0,1]$, so Proposition~\ref{prop integral realization open} gives the required prismatic realization.
\end{proof}

\subsection{The \texorpdfstring{$A_{\inf}$}{Ainf}-norm}\label{sec ainf norm}

For the height on $S$, we use a combination of crystalline and Hodge--Tate norms at the finite places.
This choice between the two at each place is what causes the torus height $h(T, r, \chi)$ in \cite{PST} to only be defined up to a logarithmic error.
We introduce a third norm, the $A_{\inf}$-norm, which allows us to define the norms at all places, thus giving a canonical height that is free of the choice of metric at each prime.
The reason we do not use this to also define the height on $S$ is that the $A_{\inf}$-norm is defined pointwise, which is sufficient for heights of zero-dimensional Shimura varieties, which topologically are  a finite set of points.
However, we need the relative theory of the crystalline norm to prove we get a p-adically continuous metric on a general Shimura variety.
To compare the two, this $A_{\inf}$-norm will agree with the crystalline norm under good reduction assumptions, and we bound its difference with the Hodge--Tate norm.

Fix a prime $p$ and finite extension $K/\Q_p$, and let $V$ be a de Rham representation of $G_K$ with a stable lattice $V_{\Z_p}$, and let $\Fil^bD_{\dR}(V)$ be the highest nonzero step of its Hodge filtration.
Let $\Xi = D_{\dR}(V)\otimes_K B_{\dR}^+$ and let $U$ be the Breuil--Kisin--Fargues module attached to the pair $(V_{\Z_p}, \Xi)$ by \cite[Theorem~4.28]{BMS}.
The lattice $U/\xi U$ defines a norm on $D_{\dR}(V)\otimes_K\C_p$, and we call its restriction to $\Fil^bD_{\dR}(V)$ the $A_{\inf}$-norm.

\begin{proposition}\label{prop ainf norm}
The $A_{\inf}$-norm $\norm{\cdot}_{\inf}$ has the following properties on $\Fil^b D_{\dR}(V)$.
\begin{enumerate}[(1)]
    \item It takes values in $p^\Q$, depends only on the pair $(V_{\Z_p}, \Xi)$ over $\C_p$, and is invariant under finite extensions of $K$.
    \item It is functorial for $G_K$-equivariant maps of lattices that carry the highest Hodge component into the highest Hodge component, and compatible with tensor products and integral idempotents.
    Moreover, if $p^eV_{\Z_p} \subset W_{\Z_p} \subset V_{\Z_p}$, then $\norm{s}_{\inf, V_{\Z_p}} \le \norm{s}_{\inf, W_{\Z_p}} \le p^e\norm{s}_{\inf, V_{\Z_p}}$.
    \item If $V_{\Z_p}$ is the \'etale realization of a finite locally free prismatic $F$-crystal on $\operatorname{Spf}\mc{O}_K$ which is locally filtered free, then $\norm{\cdot}_{\inf}$ is equal to its crystalline norm.
    \item Suppose that $V$ is a free module of rank one over a field $E \subset K$ acting $G_K$-equivariantly, the lattice $V_{\Z_p}$ is $\mc{O}_E$-stable, and the Hodge--Tate weights lie in $[a, b]$.
    Then there is a constant $C$, depending only on $p$, $[E : \Q_p]$, and $b - a$, such that $\abs{\log(\norm{s}_{\inf}/\norm{s}_{\mathrm{HT}})} \le C$ on $\Fil^bD_{\dR}(V)$.
\end{enumerate}
\end{proposition}

\begin{proof}
The first property is simply because $U/\xi U$ is an $\mc{O}_{\C_p}$-lattice in a $\C_p$-vector space and the norms in $\C_p$ are $\abs{\C_p^\times} = p^\Q$.
Moreover, since $D_{\dR}$ commutes with finite extensions of $K$, both $(V_{\Z_p}, \Xi)$ and the module $U$, and hence the norm, are unchanged by finite extension of $K$.

The second property follows from the functoriality properties laid out in \cite[Thm. 4.28]{BMS}.
Explicitly, suppose we have a $G_K$-equivariant map of de Rham representations $V \to W$ that restricts to a map of lattices $V_{\Z_p} \to W_{\Z_p}$.
Then the functoriality given in \emph{loc cit} gives a map of Breuil--Kisin--Fargues modules and a map $U_V/\xi U_V \to U_W/\xi U_W$.
Since this map preserves the Hodge filtration and we assumed that the highest Hodge components are mapped to each other, it induces a map between the lattices defining the norms.
Letting $f \colon D_{\dR}(V) \to D_{\dR}(W)$ be the map, the above logic gives
\[\norm{f(s)}_{\inf, W_{\Z_p}} \le \norm{s}_{\inf, V_{\Z_p}}.\]
Apply this fact to the inclusion and projection of an integral summand, this shows that the inclusion is an isometry.
Also apply this to $W_{\Z_p}\hookrightarrow V_{\Z_p}$ and $p^e\colon V_{\Z_p}\to W_{\Z_p}$, it gives the two inequalities.
Moreover, the same equivalence respects tensor products.
In a tensor product of lattice bases, the coordinates of $s\otimes t$ are the pairwise products, so their maximum absolute value is $\norm{s}_{\inf}\norm{t}_{\inf}$.

For (3), let $\mathcal E$ be the crystal in the statement. By \cite[Prop. 5.3, Const. 5.5]{BS}, we have
\begin{equation*}
    U\simeq\varphi^*\mathcal E(A_{\inf},(\xi)).
\end{equation*}
As in the proof of Lemma~\ref{lem abelian integral comparison}, its reduction modulo $\xi$ is $D_{\mathrm{int}} \otimes_{\mc{O}_K} \mc{O}_{\C_p}$ under the rational de Rham comparison.
Since the crystal is locally filtered free, its integral Hodge filtration has locally free quotients.
Therefore, its highest step is the intersection of this integral module with the rational highest Hodge line, which is the lattice defining $\norm{\cdot}_{\inf}$.

For (4), both norms are compatible with Tate twists, so we may assume $a = 0$.
Since both norms are compatible with finite extensions, we may also assume that $K$ contains the normal closure of $E$ over $\Q_p$.
Then $E \otimes_{\Q_p} B_{\mathrm{dR}}^+ = \prod_\sigma B_{\mathrm{dR}}^+$, where $\sigma$ runs through all embeddings $E \to K$.
Write $V_{\Z_p} = \mc{O}_Ev$, and let $v_\sigma$ be the $\sigma$-component of $v$.
The lattice $\Xi$ is $E$-stable, so its $\sigma$-component is $t^{k_\sigma}B_{\mathrm{dR}}^+v_\sigma$, where the integer $k_\sigma$ is determined by the Hodge--Tate weight at $\sigma$.
Thus the pair $(V_{\Z_p}, \Xi)$ with its $\mc{O}_E$-action is isomorphic, through $v$, to the pair of $E$ and the function $k \in \Hom(\Hom(E, \C_p), [0, b - a])$ given by $k(\sigma) = k_\sigma$.
The norm $\norm{\cdot}_{\inf}$ is determined by $(E, k)$, and so is $\norm{\cdot}_{\mathrm{HT}}$ on $\Fil^bD_{\mathrm{dR}}(V) \otimes_K \C_p$, since the map $x \mapsto \theta(t^{-i}x)$ in the proof of Theorem~\ref{thm local norm comparison} recovers the Hodge--Tate filtration from $\Xi$.
For each pair $(E, k)$, these two norms are defined on the same $\C_p$-vector space of finite dimension and hence their quotient is bounded by some constant $C$.
There are finitely many extensions of $\Q_p$ of degree $[E : \Q_p]$ in $\clos{\Q}_p$, and finitely many functions in $\Hom(\Hom(E, \C_p), [0, b - a])$, which proves that the bound is uniform.
\end{proof}

\section{Crystallinity and integral models}\label{sec crystallinity}

In this section, we compare the model norms of $\overline L$ at CM points with the crystalline and Hodge--Tate norms of Section~\ref{sec global geometry}. The main conclusion is Proposition~\ref{prop local comparison on S}, which shows that the finite model norms agree with the crystalline norms outside a fixed finite set of places. At the remaining places, the ratio of the model norm to the Hodge--Tate norm is bounded by constants independent of the CM point. Proposition~\ref{prop local comparison on S} is used in Theorem~\ref{thm degree comparison on S} to compare the height on $S$ with the degree attached to a CM torus, proving Theorem~\ref{thm introduction comparison}.

The key input is Theorem~\ref{thm canonical crystallinity}, which shows that the canonical $p$-adic local systems are crystalline at almost all places. Its proof requires auxiliary local systems that are crystalline on the rigid generic fiber of the open formal model and geometrically isomorphic to the canonical local systems. We construct these auxiliary local systems from periodic Higgs--de Rham flows, and then compare algebraic de Rham connections to show that they agree with the canonical local systems after extending the base field to an algebraic closure.

The arrangement of this section is as follows. In Section~\ref{sec dR connection comparison}, we compare the de Rham connection of the logarithmic Fontaine--Laffaille realization with the original connection. Together with crystallinity on the open formal model, this comparison allows us to apply the comparison in degree zero of \cite{DLLZ2} to recover the geometric local system in Section~\ref{sec periodic flows}, where we also apply these results to the periodic flows of \cite{EG}. Section~\ref{sec cohomological rigidity} verifies the hypotheses for Shimura varieties, using cohomological rigidity and an embedding into a Shimura datum of higher real rank. We then prove Theorem~\ref{thm canonical crystallinity} in Section~\ref{sec crystalline model}. Finally, Proposition~\ref{prop uniform cm integrality independent} shows that all CM points lie in the open integral model outside a fixed finite set of places, and Proposition~\ref{prop hodge integral comparison} identifies the highest crystalline Hodge lattice with the chosen model lattice at these places. Together with the local norm comparisons of Section~\ref{sec global geometry}, these prove Proposition~\ref{prop local comparison on S}.

\subsection{Comparison of the de Rham connections}\label{sec dR connection comparison}

The logarithmic Fontaine--Laffaille functor of \cite[Theorem~2.16]{LYZ} gives a local system on the open generic fiber. In this subsection, we identify its algebraic de Rham connection with the original connection and prove that it is crystalline on the rigid generic fiber of the open formal model.

\begin{proposition}\label{prop logarithmic de rham comparison}
Let $k$ be a finite field of characteristic $p>2$, suppose $K=W(k)[1/p]$, and let $\overline{\mathcal X}$ be a smooth proper $W(k)$-scheme with geometrically connected generic fiber. Let $\mathcal D$ be a relative simple normal crossings divisor, and put $X=\overline{\mathcal X}_K\setminus\mathcal D_K$. Suppose that $M=(E,\nabla,\operatorname{Fil},\varphi)$ is a torsion-free logarithmic Fontaine--Laffaille object on the formal completion of $(\overline{\mathcal X},\mathcal D)$, with weights in $[0,p-2]$ and nilpotent residues. Denote by $(E_K,\nabla)$ the algebraization of its logarithmic connection. Then
\begin{equation*}
    W=D^{\log}(M)^\vee\otimes_{\mathbf Z_p}\mathbf Q_p
\end{equation*}
is de Rham, and there is an isomorphism of algebraic connections which is functorial
\begin{equation*}
    (E_K,\nabla)|_X\simeq D_{\mathrm{dR}}^{\mathrm{alg}}(W).
\end{equation*}
This isomorphism commutes with endomorphisms of $M$, including an action of an unramified coefficient ring.
\end{proposition}

\begin{proof}
The proof is divided into three steps. We first extend the pairing defining $D^{\log}$ to the de Rham period sheaf. Then we use Taylor isomorphisms to make the pairing compatible with the connections and obtain a global map on $X$. Finally, the ordinary Fontaine--Laffaille comparison shows that this map is an isomorphism on the tube of the open model. Thus, we are able to show that the induced map of connections is algebraic and use its horizontality to conclude that it is an isomorphism throughout $X$.

\noindent\textbf{Step~1.} Choose an affine open subset of $\overline{\mathcal X}$ with \'etale coordinates $z_1,\ldots,z_d$ in which $\mathcal D$ is given by $z_1\cdots z_s=0$ and $z_{s+1},\ldots,z_d$ are units. Let $R$ be the $p$-adic completion of its coordinate ring. Write $B_{\log}^+(R)$ for the period ring of \cite[\S2.2.1]{LYZ}. On an affinoid perfectoid cover of the complement of the boundary, the maps on Witt vectors give a homomorphism from the divided power envelope whose completion
defines $B_{\log}^+(R)$ to $B_{\mathrm{dR}}^+$. Here the covers and their compatibility with $R$ are those of \cite[Lemmas~2.6--2.9]{LYZ}; see also \cite[Corollary~4.7]{Scholze}.

We check that this homomorphism extends to the completion used in $B_{\log}^+(R)$. Choose compatible $p$-power roots of $p$ and put $\xi=[p^\flat]-p$, which generates $\ker\theta$ on these covers. We give $B_{\mathrm{dR}}^+/(\xi^m)$ its natural complete Banach topology as in \cite[\S2.2]{DLLZ2}. For fixed $m$, the image of the divided power envelope in $B_{\mathrm{dR}}^+/(\xi^m)$ is bounded, since $\xi^b/b!$ vanishes in this quotient for $b\ge m$. For the divided powers of $(p,\xi)$, the terms
\begin{equation*}
    \frac{p^a\xi^b}{a!b!},\qquad a+b\ge n,
\end{equation*}
vanish when $b\ge m$; otherwise their $p$-adic valuations are at least
\begin{equation*}
    \frac{p-2}{p-1}a-v_p((m-1)!).
\end{equation*}
Note that this bound tends to infinity with $n$. Taking the limit in each quotient, and then in $m$, we have a continuous map $B_{\log}^+(R)\to B_{\mathrm{dR}}^+$ whose image is bounded modulo every $\xi^m$.

Choose the lift $\Phi$ of Frobenius on $R$ with $\Phi(z_i)=z_i^p$, as in \cite[Setup~2.1]{LYZ}. Put $T_n=D_\Phi^{\log}(M/p^nM)$ and $T=\varprojlim_n T_n$. If $B$ is the image of $B_{\log}^+(R)$ in $B_{\log}^+(R)[1/p]$, the evaluation pairing of \cite[\S2.2.2]{LYZ} takes values in $p^{-n}B/B$. Under $p^{-n}b\mapsto b\bmod p^nB$, these pairings are compatible with reduction modulo $p^n$, because the transition on $T_n$ is induced by the map $M/p^nM\xrightarrow{p}M/p^{n+1}M$. Therefore, the boundedness proved above gives a pairing $E\times T\to\mathbb B_{\mathrm{dR}}^+$. Note that it is linear in $E$ through the homomorphism $\kappa_\Phi$ of \cite[Lemma~2.9]{LYZ}.

\noindent\textbf{Step~2.} We use the isomorphisms (namely the Taylor isomorphism) of \cite[Theorem~2.3 and Proposition~2.15]{LYZ} to change the scalar structure from $\kappa_\Phi$ to the structural map $\iota:R\to\mathcal O\mathbb B_{\mathrm{dR}}^+$, where the period sheaf is defined as in \cite[\S6 and erratum]{Scholze}. Both maps agree modulo $\ker\theta$. On the complement of the boundary, we recover the usual Taylor formula by the identity
\begin{equation*}
    \prod_{j=0}^{n-1}(\nabla_{z_i\partial_{z_i}}-j)
    =z_i^n\nabla_{\partial_{z_i}}^n.
\end{equation*}
Its terms converge in the $\ker\theta$-adic topology, and it identifies the connection induced by $\nabla$ with the connection that differentiates only the period coefficients after extension through $\kappa_\Phi$.

Let $e_\Phi$ be the linear map induced by the pairing in Step~1,
\begin{equation*}
    e_\Phi:E\otimes_{R,\kappa_\Phi}\mathcal O\mathbb B_{\mathrm{dR}}^+
    \longrightarrow T^\vee\otimes_{\mathbf Z_p}\mathcal O\mathbb B_{\mathrm{dR}}^+,
\end{equation*}
and let $\tau_{\iota,\kappa_\Phi}$ be the Taylor isomorphism. Since the coefficients of $e_\Phi$ are horizontal, the composite $e_\Phi\circ\tau_{\iota,\kappa_\Phi}$ commutes with the connections. By \cite[equation~(2.7)]{LYZ} and the cocycle condition for the Taylor isomorphisms, the composite $e_\Phi\circ\tau_{\iota,\kappa_\Phi}$ is equivariant. For different Frobenius lifts, the Taylor isomorphisms of \cite[Proposition~2.15]{LYZ} identify the corresponding evaluation pairings of $e_\Phi$. Moreover, the local realizations commute with restriction to smaller affine open subsets by \cite[Proposition~2.13(2)]{LYZ}, and the pairings are compatible with these restrictions. Thus these horizontal maps glue, and after inverting the Tate period we obtain
\begin{equation*}
    E_K^{\mathrm{an}}|_{X^{\mathrm{an}}}\otimes\mathcal O\mathbb B_{\mathrm{dR}}
    \longrightarrow W\otimes_{\mathbf Q_p}\mathcal O\mathbb B_{\mathrm{dR}}.
\end{equation*}

\noindent\textbf{Step~3.} Finally, we restrict this map to the tube of the open model. By \cite[Theorem~2.16(1)]{LYZ}, the local system there is the ordinary Fontaine--Laffaille realization. On this tube, the map constructed in Steps~1 and~2 agrees with the period map of \cite[\S2(h)]{Fal}, as formulated in \cite[Theorem~2.6.3 and \S2.6.4]{Lov}. The comparison has an inverse up to the $(p-2)$th power of the cyclotomic period, so it becomes an isomorphism after inverting the Tate period.

After a finite unramified extension of $K$, a closed point of the open special fiber lifts to an integral point $x$. The comparison at $x$ makes $W_x$ de Rham. Hence $W$ is de Rham on $X$ by \cite[Theorem~3.9]{LZ}. Pushing forward the global period map from the pro-\'etale site, using \cite[Corollary~6.19]{Scholze}, gives a horizontal analytic map
\begin{equation*}
    (E_K,\nabla)^{\mathrm{an}}|_{X^{\mathrm{an}}}
    \longrightarrow D_{\mathrm{dR}}(W)
\end{equation*}
which is an isomorphism at $x$. By nilpotence of the residues on the left and \cite[Proposition~3.4.15]{DLLZ2} on the right, both connections are regular and have rational exponents. Thus, by full faithfulness as in the proof of \cite[Lemma~4.1.2]{DLLZ2}, this analytic map comes from a morphism of algebraic connections. A horizontal morphism of algebraic connections on a smooth connected variety in characteristic zero has constant rank, so the map is an isomorphism everywhere. Because the pairing in Step~1 and the Taylor isomorphism in Step~2 are compatible with endomorphisms of $M$, the isomorphism $(E_K,\nabla)|_X\simeq D_{\mathrm{dR}}^{\mathrm{alg}}(W)$ is also compatible with these endomorphisms.
\end{proof}

For the application to periodic Higgs--de Rham flows in Proposition~\ref{prop rigid geometric matching}, we also need $W$ to be crystalline on the rigid generic fiber of the open formal model, so we need the following lemma.

\begin{lemma}\label{lem ordinary realization crystalline}
Under the hypotheses and notation of Proposition~\ref{prop logarithmic de rham comparison}, the restriction of $W$ to the rigid generic fiber of the formal completion of $\overline{\mathcal X}\setminus\mathcal D$ is crystalline.
\end{lemma}

\begin{proof}
Note that on the open formal model, $M$ restricts to an ordinary Fontaine--Laffaille object with weights in $[0,p-2]$. By \cite[Theorem~2.16(1)]{LYZ}, the restriction of $W$ is the rationalization of the covariant Fontaine--Laffaille realization of this object. Proposition~2.16 and Theorem~3.1 of \cite{IKY1} identify this realization with a crystalline $\mathbf Z_p$-local system, proving this lemma.
\end{proof}

\subsection{Geometric local systems and periodic flows}\label{sec periodic flows}

The preceding subsection shows that the local system obtained from a logarithmic Fontaine--Laffaille object has the same algebraic de Rham connection as the original object and is crystalline on the rigid generic fiber of the open formal model. To apply this result in Theorem~\ref{thm canonical crystallinity}, we will use periodic Higgs--de Rham flows to construct such objects from the rigid connections appearing there. It remains to show that an isomorphism of algebraic de Rham connections also identifies the corresponding local systems over the geometric generic fiber. We prove this in Lemma~\ref{lem geometric recovery de rham} before defining the construction in Proposition~\ref{prop rigid geometric matching}.

For finite extensions $K/\mathbf Q_p$ and $L/\mathbf Q_p$, an embedding $\tau:L\hookrightarrow K$, and a de Rham $L$-local system $V$, write
\begin{equation*}
    D_{\mathrm{dR}}^{\mathrm{alg}}(V)_\tau
    =D_{\mathrm{dR}}^{\mathrm{alg}}(V)
      \otimes_{L\otimes_{\mathbf Q_p}K,\,\tau}K.
\end{equation*}
Here $D_{\mathrm{dR}}^{\mathrm{alg}}$ is applied to the underlying $\mathbf Q_p$-local system, and the homomorphism $L\otimes_{\mathbf Q_p}K\to K$ sends $a\otimes b$ to $\tau(a)b$.

\begin{lemma}\label{lem geometric recovery de rham}
Let $K/\mathbf Q_p$ and $L/\mathbf Q_p$ be finite extensions, fix an embedding $\tau:L\hookrightarrow K$, and let $X/K$ be smooth and geometrically connected, with $x\in X(K)$. If two de Rham $L$-local systems $V,W$ on $X$ have isomorphic algebraic connections $D_{\mathrm{dR}}^{\mathrm{alg}}(V)_\tau$ and $D_{\mathrm{dR}}^{\mathrm{alg}}(W)_\tau$, then
\begin{equation*}
    V|_{X_{\overline K}}\simeq W|_{X_{\overline K}}
\end{equation*}
as $L$-local systems.
\end{lemma}

\begin{proof}
We apply the de Rham comparison for $H^0$ to the local system of $L$-linear homomorphisms from $V$ to $W$. With a geometric point over $x$ as base point, put
\begin{equation*}
    H=\operatorname{Hom}_{\pi_1(X_{\overline K}),L}(V,W).
\end{equation*}
Since $L/\mathbf Q_p$ is separable, $\underline{\operatorname{Hom}}_L(V,W)$ is a direct summand of $\underline{\operatorname{Hom}}_{\mathbf Q_p}(V,W)$ and is de Rham. Here $\underline{\operatorname{Hom}}_L(V,W)$ denotes the local system of $L$-linear homomorphisms from $V$ to $W$. Theorem~1.1 and Lemma~4.1.2 of \cite{DLLZ2} give
\begin{equation*}
    H\otimes_{L,\tau}B_{\mathrm{dR}}\simeq\operatorname{Hom}_{\nabla}
    \bigl(D_{\mathrm{dR}}^{\mathrm{alg}}(V)_\tau,D_{\mathrm{dR}}^{\mathrm{alg}}(W)_\tau\bigr)\otimes_KB_{\mathrm{dR}}.
\end{equation*}
By construction, homomorphisms on these two sides agree at $x$ under the de Rham comparisons for $V_x$ and $W_x$ (see \cite[Theorem~3.2.7(4) and \S4.1]{DLLZ2}).

With a basis $h_1,\ldots,h_m$ of $H$ over $L$, the given connection isomorphism implies an invertible $B_{\mathrm{dR}}$-linear combination of the maps $(h_j)_x$. Hence, in any bases of $V_x,W_x$ over $L$, the polynomial
\begin{equation*}
    \det\!\left(\sum_{j=1}^m T_j(h_j)_x\right)
    \in L[T_1,\ldots,T_m]
\end{equation*}
is nonzero. Since $L$ is infinite, it is nonzero at some $(c_1,\ldots,c_m)\in L^m$. The geometric homomorphism $\sum_jc_jh_j$ is then invertible at $x$, and thus is an isomorphism of geometric local systems.
\end{proof}

\begin{proposition}\label{prop rigid geometric matching}
Let $X$ be a smooth geometrically connected variety over a number field $F$, with a smooth projective compactification $\overline X$ and a normal crossings divisor $D=\overline X\setminus X$. Fix an ample line bundle on $\overline X$ and a positive integer $r$. Suppose that the following conditions hold.
\begin{enumerate}[(1)]
\item  There are only finitely many isomorphism classes of irreducible complex local systems of rank $r$ on $X$ with unipotent local monodromy along $D$. 
\item After a finite extension of $F$, the corresponding logarithmic connections $(E_i,\nabla_i)$ and Griffiths-transverse filtrations $\operatorname{Fil}_i$ are defined over $F$. Each $E_i$ has degree zero, and its associated logarithmic Higgs bundle is slope stable over $\overline F$ with respect to the chosen ample line bundle.
\item The compactification $\overline X$ has a smooth projective model $\overline{\mathcal X}$ over $\mathcal O_F[1/N]$, and $D$ extends to a relative normal crossings divisor $\mathcal D$. These filtered connections extend to $\overline{\mathcal X}$ with logarithmic poles along $\mathcal D$. The filtrations are locally split, and the associated Higgs bundles on every geometric special fiber are slope stable. The open complement $\mathcal X$ has an $\mathcal O_F[1/N]$-point.
\end{enumerate}
Then after replacing $N$ by a suitable positive multiple, for every $v\nmid N$ of residue characteristic $p$, there are finite unramified extensions $K/F_v$ and $L/\mathbf Q_p$, an embedding $\tau:L\hookrightarrow K$, and de Rham $L$-local systems $W_i$ of rank $r$ on $X_K$ such that $W_i$ is crystalline on $\widehat{\mathcal X}_{\mathcal O_K,\eta}$ and
\begin{equation*}
    D_{\mathrm{dR}}^{\mathrm{alg}}(W_i)_\tau
    \simeq(E_i,\nabla_i)|_{X_K}
\end{equation*}
as algebraic connections.
\end{proposition}

\begin{proof}
We first verify that the connections in~(1) exhaust the geometrically stable logarithmic connections needed for \cite[Corollary~5.5]{EG}. The models and filtrations in~(2)--(3) then give periodic Higgs--de Rham flows. Finally, we use \cite{SYZ} to construct their realizations and apply Proposition~\ref{prop logarithmic de rham comparison} and Lemma~\ref{lem ordinary realization crystalline} to prove the two required properties.

After shifting the finitely many filtrations, their nonzero graded pieces have indices in $[0,a]$ for a fixed integer $a$. We replace $N$ by a suitable positive multiple so that $F_v/\mathbf Q_p$ is unramified and $p>\max\{r,a+1,2\}$ for every $v\nmid N$. Fix such a place $v$ and put $K_0=F_v$ and $R=\mathcal O_{F_v}=W(k)$.

To verify the hypothesis of \cite[Corollary~5.5]{EG} over $K_0$, we compare the geometric isomorphism classes over $\mathbf C$ and $\overline K_0$. By \cite[Corollary~B.3]{EV}, the rational Chern classes of a logarithmic connection with nilpotent residues vanish. The same holds for the Deligne canonical extension of every subconnection. These extensions have the same reduced Hilbert polynomial, so geometric stability is equivalent to geometric irreducibility, and the Hilbert polynomial of a rank-$r$ connection is fixed. By \cite[Theorem~1.1]{Lan}, the moduli space of stable logarithmic connections with this Hilbert polynomial is of finite type. Thus, the conditions that the underlying sheaf be locally free and that the residues be nilpotent define a locally closed subscheme, which is also of finite type. The Riemann--Hilbert correspondence identifies its complex points with the finitely many classes in~(1). Therefore, the moduli space must have dimension 0, and its geometric points over $\overline K_0$ are represented by the same connections. Since $(E_i,\nabla_i)_{K_0}$ is geometrically irreducible, its automorphism group is $\mathbf G_m$ by Schur's lemma. Thus Hilbert's Theorem~90 shows that every geometrically stable connection over $K_0$ in this moduli space is isomorphic to one of the $(E_i,\nabla_i)_{K_0}$.

Condition~(3) gives stable integral models for these connections, since stability of the associated Higgs bundle implies stability of the reduction as a connection. Stable models are unique up to isomorphism, so their chosen filtrations verify the remaining hypothesis of \cite[Corollary~5.5]{EG}. By that result and \cite[Corollary~3.40]{EG}, the models lie in periodic Higgs--de Rham flows. We use the chosen filtration whenever a model recurs, so all terms have indices in $[0,a]$.

Since there are finitely many flows, we can choose a positive integer $f$ divisible by all their periods and regard each flow as $f$-periodic. Let $L/\mathbf Q_p$ be the unramified extension of degree $f$, and let $K/K_0$ be a finite unramified extension containing $L$. After base change to $\mathcal O_K$, we apply \cite[Lemma~1.2 and Theorem~3.4]{SYZ} to each flow modulo $p^n$. Since these constructions are compatible under reduction, taking the inverse limit gives a logarithmic Fontaine--Laffaille object with an $\mathcal O_L$-action. Its filtered connection is the direct sum of the $f$ filtered connections in the flow, numbered from $0$ to $f-1$ starting with $(E_i,\nabla_i,\operatorname{Fil}_i)$. On the $j$th summand, $b\in\mathcal O_L$ acts by $\sigma^j(b)$, where $\sigma$ is the Frobenius automorphism of $L$.

As a consequence, the covariant rational realization has rank $r$ over $L$, and we denote it by $W_i$. Proposition~\ref{prop logarithmic de rham comparison} identifies its algebraic de Rham connection with this direct sum, and this identification is compatible with the coefficient action. Thus the $\tau$-component of the underlying connection is $(E_i,\nabla_i)|_{X_K}$, where $\tau:L\hookrightarrow K$ is the inclusion. Lemma~\ref{lem ordinary realization crystalline} proves that $W_i$ is crystalline on $\widehat{\mathcal X}_{\mathcal O_K,\eta}$.
\end{proof}

\subsection{Cohomological rigidity and Shimura data}\label{sec cohomological rigidity}

Proposition~\ref{prop rigid geometric matching} constructs the auxiliary crystalline local systems, while Lemma~\ref{lem geometric recovery de rham} identifies their geometric restrictions. For the application in Theorem~\ref{thm canonical crystallinity}, we still need the finite families in conditions~\textup{(1)--(3)} of Proposition~\ref{prop rigid geometric matching}. We use the geometric preparations of Esnault--Groechenig in \cite[Appendix~A.1]{PST} to obtain these families, and \cite[Proposition~6.3]{PST} to reduce general Shimura data to higher real rank.

\begin{proposition}\label{prop rigidity spreading}
Let $X$ be a smooth geometrically connected variety over a number field $F$, with a smooth projective compactification $\overline X$ and strict normal crossings boundary $D$. Fix an ample line bundle on $\overline X$, an embedding $F\hookrightarrow\mathbf C$, and a base point $x\in X(\mathbf C)$. Put $\Gamma=\pi_1(X(\mathbf C),x)$ and suppose that
\begin{equation*}
    H^1(\Gamma,U)=0
\end{equation*}
for every finite-dimensional complex representation $U$ of $\Gamma$. For every positive integer $r$, conditions~\textup{(1)--(3)} of Proposition~\ref{prop rigid geometric matching} hold after a finite extension of $F$ and the removal of finitely many primes.
\end{proposition}

\begin{proof}
For every irreducible representation $\rho$ of rank $r$ with unipotent boundary monodromy, the hypothesis gives $H^1(\Gamma,\operatorname{End}(\rho))=0$. By \cite[Remark~A.2(a)]{PST}, its Deligne extension is strongly cohomologically rigid. The moduli space over $\mathbf C$ in \cite[Corollary~A.7]{PST} is of finite type and has only isolated points, so these connections form finitely many isomorphism classes. This proves~\textup{(1)}.

Theorem~A.8 and Remark~A.9 of \cite{PST} give filtrations satisfying Griffiths transversality with locally free graded pieces and stable logarithmic Higgs bundles of degree zero. The isolated moduli points are algebraic over $F$, and taking closed points of an atlas of the moduli stack above them defines the connections over a finite extension. For each connection, the filtrations with the chosen Hilbert polynomials and these properties form a nonempty locus of finite type in a scheme of flags. Choosing closed points of these loci gives suitable filtrations over a common number field. After replacing $F$ by this field, we extend the compactification and the filtered connections over $\mathcal O_F[1/N]$ as in \cite[Proposition~A.10(a), (c), and (d)]{PST}. We may further replace $N$ by a suitable positive multiple so that the model is smooth with relative strict normal crossings boundary and the Higgs bundles have geometrically slope stable reductions. Finally, a closed point of $X$ becomes rational after a finite extension and extends to the open model after replacing $N$ by a suitable positive multiple. These choices give~\textup{(2)--(3)}.
\end{proof}

We next pass to a Shimura datum of higher real rank, as in \cite[\S7.1]{PST}, so we can apply Margulis superrigidity.

\begin{lemma}\label{lem higher rank enlargement}
Let $(G,X)$ be a Shimura datum with $G=G^c$. There is a closed immersion of Shimura data $(G,X)\hookrightarrow(H,Y)$ such that $H=H^c$ and every $\mathbf Q$-simple factor of $H^{\mathrm{ad}}$ has total real rank at least two.
\end{lemma}

\begin{proof}
This is \cite[Proposition~6.3]{PST}, since the isogeny $H^{\mathrm{der}}\to H^{\mathrm{ad}}$ preserves the real ranks of the $\mathbf Q$-simple factors.
\end{proof}

For a sufficiently small neat level on $(H,Y)$, the fundamental group $\Gamma$ of each connected component satisfies $H^1(\Gamma,U)=0$ for every finite-dimensional complex representation $U$. Indeed, since $H=H^c$ and every $\mathbf Q$-simple adjoint factor has total real rank at least two, this follows from Margulis superrigidity as in \cite[\S7.1]{PST}; see also \cite[Corollary~16.1.7]{Mor}. Proposition~\ref{prop rigidity spreading} therefore gives the hypotheses of Proposition~\ref{prop rigid geometric matching}. Moreover, the vanishing of $H^1$ implies that every finite-dimensional complex representation of $\Gamma$ is semisimple.

\subsection{Crystallinity of canonical local systems}\label{sec crystalline model}

We now combine the preceding subsections to show that the canonical local system fixed in Section~\ref{sec models} is crystalline on $\widehat{\mathcal S}_{v,\eta}$ for almost all $v$. We first need the following abstract result on $p$-adic local systems.

\begin{proposition}\label{prop arithmetic crystallinity descent}
Let $R=W(k)$ for a finite field $k$, let $K=\operatorname{Frac}(R)$, and let $\mathcal S/R$ be smooth with geometrically connected generic fiber $S$. Let $x\in\mathcal S(R)$. Let $V$ and $W$ be finite-dimensional $\mathbf Q_p$-local systems on $S$, and suppose that
\begin{enumerate}[(1)]
\item $W$ restricts to a crystalline local system on $\widehat{\mathcal S}_\eta$;
\item $V$ and $W$ become isomorphic on $S_{\overline K}$;
\item the Galois representation $V_x$ is crystalline.
\end{enumerate}
Then $V$ restricts to a crystalline local system on $\widehat{\mathcal S}_\eta$. The same conclusion holds if these conditions are satisfied after finite extensions of the coefficient field and a finite unramified extension of $K$.
\end{proposition}

\begin{proof}
We first construct a crystalline Galois representation from the homomorphisms between $W$ and $V$ on $S_{\overline K}$. Then its evaluation map will give the required surjection onto $V$. Choose a geometric point over $x$, and let $\pi_1(S_{\overline K})$ denote the geometric \'etale fundamental group with this base point. Put
\begin{equation*}
    H=\operatorname{Hom}_{\pi_1(S_{\overline K})}(W,V).
\end{equation*}
The arithmetic fundamental group acts on $H$ by conjugation, and the geometric fundamental group acts trivially. Thus $H$ is a representation of $\operatorname{Gal}(\overline K/K)$. The section defined by $x$ identifies $H$ with a Galois subrepresentation of $\operatorname{Hom}(W_x,V_x)$. Both $W_x$ and $V_x$ are crystalline, so $H$ is crystalline.

Let $\pi:S\to\operatorname{Spec}K$ be the structure map. Evaluation gives a map of arithmetic local systems
\begin{equation*}
    \pi^*H\otimes W\longrightarrow V.
\end{equation*}
Note that it is surjective, since after restriction to $S_{\overline K}$, the space $H$ contains an isomorphism $W\to V$. The pullback $\pi^*H$ is crystalline on $\widehat{\mathcal S}_\eta$. Crystalline rational local systems are closed under tensor products and quotients, as reviewed in \cite[\S 2.3.3]{IKY2}; hence $V$ is crystalline there.

Finally, crystallinity can be checked after a finite extension of the coefficient field, since $V$ is a direct summand of its scalar extension viewed as a $\mathbf Q_p$-local system. The same holds after a finite unramified extension of $K$. Indeed, this base change of $\mathcal S$ is finite \'etale. By full faithfulness, the descent data on $V$ induce descent data on its crystalline realization. By finite \'etale descent, $V|_{\widehat{\mathcal S}_\eta}$ has a crystalline realization on $\widehat{\mathcal S}$.
\end{proof}

We apply Proposition~\ref{prop arithmetic crystallinity descent} to the auxiliary local systems constructed in Proposition~\ref{prop rigid geometric matching}.

\begin{theorem}\label{thm canonical crystallinity}
For the fixed Shimura datum and representation, after replacing $E$ by a finite extension and
$N$ by a suitable positive multiple, the canonical local system $\Lambda_p\otimes\mathbf Q_p$ is crystalline on $\widehat{\mathcal S}_{v,\eta}$ for every $v\nmid N$. Moreover, for $p$ larger than its fixed Hodge weight range plus one, $\Lambda_p$ has the locally filtered free prismatic realization of Proposition~\ref{prop integral realization open} after a fixed Tate twist.
\end{theorem}

\begin{proof}
We first prove crystallinity of the canonical local system when $G=G^c$ and every rational simple adjoint factor has total real rank at least two. The results of Sections~\ref{sec dR connection comparison}--\ref{sec cohomological rigidity} and Proposition~\ref{prop arithmetic crystallinity descent} reduce this problem to crystallinity at one fixed CM point. Then we treat the general case using Lemma~\ref{lem higher rank enlargement} and the functoriality of canonical local systems, and obtain the integral realization of $\Lambda_p$ from Proposition~\ref{prop integral realization open}.

Fix one connected component and put $V_p=\Lambda_p\otimes\mathbf Q_p$. By \cite[Theorem~5.3.1]{DLLZ2}, this is a de Rham local system and its algebraic de Rham connection is $(V_{\mathrm{dR}},\nabla)$.

Choose a smooth projective toroidal compactification with normal crossings boundary. After passing to a sufficiently small neat level, the boundary monodromy on the fixed representation is unipotent, and it remains unipotent on every irreducible subquotient. Indeed, a loop around a toric boundary divisor corresponds to an integral element in the center of the unipotent radical of the associated rational parabolic subgroup. Such an element always acts unipotently in every algebraic representation of $G$.

This choice of level also removes the finite stabilizers in the toroidal charts; see \cite[\S5.2]{DLLZ2}. After replacing $N$ by a suitable positive multiple, the finite cover extends to a finite \'etale cover of smooth models. Thus we may check crystallinity on this cover.

The cohomological vanishing in Section~\ref{sec cohomological rigidity} makes the corresponding complex local system semisimple. After a finite extension of $E$, its regular connection consequently has a decomposition
\begin{equation*}
    (V_{\mathrm{dR}},\nabla)\simeq\bigoplus_i(E_i,\nabla_i)^{\oplus m_i}
\end{equation*}
into geometrically irreducible algebraic connections, with multiplicities $m_i$. Indeed, Proposition~\ref{prop rigidity spreading} defines the finitely many connections of the required ranks over a number field. The isomorphisms of algebraic connections between the two sides are parametrized by a scheme of finite type over this number field. Since this scheme has a complex point, we may replace $E$ by a finite extension and fix such a decomposition over $E$.

For each rank occurring in the decomposition above, Proposition~\ref{prop rigidity spreading} gives a finite list of all irreducible connections of such rank with nilpotent residues along the boundary up to isomorphism. Choose a fixed CM point $x$ on this component. After possibly extending $E$ and replacing $N$ by a suitable positive multiple, $x$ extends to an $\mathcal O_E[1/N]$-point of $\mathcal S$. The finite families of filtered connections and the decomposition above also extend over $\mathcal O_E[1/N]$, with the properties required by Proposition~\ref{prop rigid geometric matching}. At a place $v\nmid N$, Proposition~\ref{prop rigid geometric matching} gives local systems $W_i$ crystalline on the open formal model after finite unramified extensions of $E_v$ and the coefficient field. Applying the construction in Proposition~\ref{prop rigid geometric matching} with a common period for all the finitely many flows, we obtain a common unramified coefficient field $L/\mathbf Q_p$ and a finite unramified extension $K/E_v$ containing $L$. For each $i$, the component of the de Rham realization of $W_i$ corresponding to $\tau:L\hookrightarrow K$ is isomorphic to $(E_i,\nabla_i)_K$. Set $W_p=\bigoplus_iW_i^{\oplus m_i}$. For an $L$-local system, the subscript $\tau$ below denotes the component of its de Rham realization for $a\otimes b\mapsto\tau(a)b$ on $L\otimes_{\mathbf Q_p}K$. Then the proposition and the fixed decomposition give
\begin{equation*}
    D_{\mathrm{dR}}^{\mathrm{alg}}(W_p)_\tau\simeq(V_{\mathrm{dR}},\nabla)_K\simeq D_{\mathrm{dR}}^{\mathrm{alg}}(V_p\otimes_{\mathbf Q_p}L)_\tau.
\end{equation*}
Therefore, Lemma~\ref{lem geometric recovery de rham} gives
\begin{equation*}
    (W_p)_{\overline K}\simeq(V_p\otimes_{\mathbf Q_p}L)_{\overline K}.
\end{equation*}

We next prove that $(V_p)_x$ is crystalline outside a fixed finite set of primes. Choose a maximal special torus $T\subset G$ through $x$ containing $Z(G)^\circ$, and a point $y$ on its zero-dimensional Shimura variety at a fixed neat level mapping to $x$. Since the image of $T$ in $G^{\mathrm{ad}}_{\mathbf R}$ is fixed by the Cartan involution associated with $x$, the quotient $T/Z(G)^\circ$ is compact over $\mathbf R$. Since $G=G^c$, the split ranks of $Z(G)^\circ$ over $\mathbf Q$ and $\mathbf R$ agree. It follows that the split ranks of $T$ agree as well, and hence $T=T^c$. Thus the restriction of $V$ from $G$ to $T$ is a representation of $T^c$. After replacing $E$ by a finite extension, we may further assume that $y$ is also $E$-rational. To apply Lemma~\ref{lem toric crystalline good prime}, we exclude $2$, the primes ramified in the number fields fixed above, and the finitely many primes at which $T$ is ramified or its level at $p$ is not maximal. This lemma then shows that the fiber at $y$ of the canonical local system attached to $V|_T$ is crystalline at every remaining prime. By functoriality, this fiber is isomorphic to $(V_p)_x$.

Now we can apply Proposition~\ref{prop arithmetic crystallinity descent} with coefficients in $L$ to $V_p\otimes_{\mathbf Q_p}L$ and $W_p$. Crystallinity then descends from $L$ to $\mathbf Q_p$ and from $K$ to $E_v$, so $V_p$ is crystalline. Since there are only finitely many connected components, we may further replace $N$ by a suitable positive multiple so that the conclusion holds on all of the components.

It remains to consider a general Shimura datum. For this, we first pass from $(G,X)$ to its central quotient $(G^c,X^c)$, where $X^c$ is the image of $X$. Choose compatible compact open subgroups so that the quotient map induces a morphism of Shimura varieties. Since $V$ is a representation of $G^c$, functoriality identifies the original canonical local system with the pullback of the one attached to $V$ on the Shimura variety for $(G^c,X^c)$; see \cite[\S5.2 and Theorem~5.3.1]{DLLZ2}. Again, after replacing $E$ by a finite extension and $N$ by a suitable positive multiple, we may choose smooth models such that this morphism extends, which allows us to pull back crystalline realizations.

Now, after reducing to the case $(G^c,X^c)$, Lemma~\ref{lem higher rank enlargement} embeds this Shimura datum into a Shimura datum $(H,Y)$ which satisfies the rank condition considered above. Choose a faithful algebraic representation of $H$, whose canonical local system is crystalline by the case proved above. Since its restriction to $G^c$ remains faithful and $G^c$ is reductive, the given representation $V$ is a direct summand of a finite direct sum of tensor products of this restriction and its dual. By functoriality, restricting the representation from $H$ to $G^c$ corresponds to the pull back of its canonical local system. Therefore, the canonical local system attached to $V$ is a direct summand of a finite direct sum of tensor products of this pullback and its dual. Since crystallinity is preserved under all these operations, we prove the statement.

Finally, note that a fixed Tate twist can make the smallest Hodge index zero. If the largest index after this twist is at most $p-2$, Proposition~\ref{prop integral realization open} gives the required prismatic $F$-crystal with the twist of $\Lambda_p$ as its \'etale realization.
\end{proof}

\subsection{Integrality of CM points}\label{sec cm integrality}

Theorem~\ref{thm canonical crystallinity} gives the crystalline realization on the tube of the open special fiber. To use it at all CM points in Proposition~\ref{prop local comparison on S}, we must show that these points are integral in the open model outside some fixed finite set of primes. We prove this fact using an auxiliary $2$-adic local system.

\begin{proposition}\label{prop uniform cm integrality independent}
After replacing $E$ by a finite extension and $N$ by a suitable positive multiple, there exists a smooth projective model $\overline{\mathcal S}$ of $\overline S$ over $\mathcal O_E[1/N]$ whose boundary $\mathcal D$ is a relative strict normal crossings divisor and such that every CM point of $S$ extends to a point of $\mathcal S=\overline{\mathcal S}\setminus\mathcal D$ over $\overline{\mathbf Z}[1/N]$.
\end{proposition}

\begin{proof}
We use an auxiliary $\mathbf Z_2$-local system to relate the action of inertia on its fibers at CM points to its monodromy around the toroidal boundary. On the one hand, at odd primes, Shimura reciprocity shows that inertia acts on these fibers through finite groups. Thus inertia acts trivially at a sufficiently small level, where the monodromy group is torsion-free. On the other hand, the local pro-$2$ monodromy around the toroidal boundary is faithful. If a CM point specialized to the boundary, the Kummer description of inertia would contradict these two facts.

\noindent\textbf{Step~1.} We first use an auxiliary $\mathbf Z_2$-local system to prove that inertia acts trivially at CM points and then extend it over the open model so that its monodromy near the boundary can be computed using Kummer covers, following the idea in \cite[\S8]{PST}. Let $\mathbb L$ be the canonical $\mathbf Z_2$-local system associated with the adjoint representation on $\operatorname{Lie}(G^{\mathrm{ad}})$ and a lattice $\Lambda_2$ stable under the level. We may pass to a smaller level so that its monodromy lies in the torsion-free pro-$2$ group $1+4\operatorname{End}(\Lambda_2)$. This reduction is sufficient because every CM point lifts to this finite cover, and the morphism of open varieties extends over the rings of integers after replacing $N$ by a suitable positive multiple.

For any CM point $P$ and any place of odd residue characteristic $p$, inertia acts on $\mathbb L_P$ through a finite quotient. Indeed, after a finite extension of the field of definition, Shimura reciprocity describes this representation through the CM torus, so its image is abelian. By local class field theory, the action of inertia is determined by the action of local units. The principal units have trivial image in a pro-$2$ group, and the remaining quotient of the units is finite. Since the field extension is finite, inertia also acts through a finite quotient over the original field. As the action takes values in the torsion-free group $1+4\operatorname{End}(\Lambda_2)$, it must be trivial.

Choose a CM point $P_0$ on each geometric connected component and replace $E$ by a finite extension such that all these points are defined. We then replace $N$ by a suitable positive multiple so that $2\mid N$ and $\overline S$ has a smooth projective model $\overline{\mathcal S}$ over $\mathcal O_E[1/N]$ whose boundary is a relative strict normal crossings divisor, and each $P_0$ extends to a section of $\mathcal S$. We now fix one component.

Fix $v\nmid N$, let $R$ be the completed strict henselization of $\mathcal O_{E,v}$, and put $K=\operatorname{Frac}(R)$. Since every finite quotient of the monodromy group has order prime to the residue characteristic, the restriction of $\mathbb L$ to $S_{\overline K}$ comes from a local system on $\mathcal S_R$ by \cite[Theorem~A.7 and Corollary~A.12]{LO}. The section $P_0$ has trivial Galois action on its fiber, so the local system on $\mathcal S_R$ agrees with $\mathbb L$ on both the geometric fundamental group and this section, hence on the arithmetic fundamental group. Applying this to every finite quotient gives an extension of $\mathbb L$ over $\mathcal S_R$.

\noindent\textbf{Step~2.} Now we show that specialization of a CM point $P$ to the boundary would imply a nontrivial inertia action on $\mathbb L$. We first describe the monodromy in characteristic zero. Choose a smooth toroidal chart at a stratum where $r$ boundary components meet. The $r$ rays of its cone have primitive generators in a lattice in the center of the corresponding unipotent radical. Since this cone is nonsingular, these generators form part of a basis of this lattice. The local monodromy operators $T_1,\ldots,T_r$ are the images of these lattice elements under the adjoint representation; see \cite[Chapter~V, Proposition~1.6 and \S3]{Mil3}. Their logarithms are linearly independent over $\mathbf Q_2$, since the differential of the adjoint representation of $G^{\mathrm{ad}}$ is injective. As the operators commute, this gives
\begin{equation*}
    \prod_{j=1}^r T_j^{b_j}=1\quad\Longrightarrow\quad\sum_{j=1}^r b_j\log T_j=0\quad\Longrightarrow\quad b_1=\cdots=b_r=0\qquad(b_j\in\mathbf Z_2).
\end{equation*}
Thus $\mathbf Z_2^r$ acts faithfully through the operators $T_1,\ldots,T_r$.

Now let $P$ be a CM point at a place above $v$. Since $\overline{\mathcal S}$ is proper, $P$ extends to a section over the ring of integers at this place. Suppose that its specialization lies on the boundary. After a finite extension and completion of the maximal unramified extension, we may work over a complete strictly henselian discrete valuation ring $R'$. Since the boundary stratum is smooth, we can lift this specialization to an $R'$-point of that stratum. Choose \'etale coordinates over $R'$ along this section, then the completed local ring and the boundary are given by
\begin{equation*}
    A=R'[[t_1,\ldots,t_r,s_1,\ldots,s_m]],\qquad
    \mathcal D=(t_1\cdots t_r=0).
\end{equation*}

Consider a finite \'etale Galois cover of $\operatorname{Spec} A[1/(t_1\cdots t_r)]$ whose degree is a power of $2$. For sufficiently large $n$, we adjoin a $2^n$th root of each $t_j$ to $A$. This gives a regular complete local ring. By Abhyankar's lemma in \cite[Exp.~XIII, Prop.~5.2]{SGA1}, the normalization of this ring in the pullback of the cover is \'etale in codimension one. The purity theorem in \cite[Exp.~X, Thm.~3.4]{SGA2} then shows that this normalization is finite \'etale over the whole ring. This ring is strictly henselian, so the cover must be constant. Consequently, the local pro-$2$ fundamental group is $\mathbf Z_2(1)^r$. These Kummer covers also identify its action on $\mathbb L$ with the local action at the geometric generic point of the lifted section, since their deck transformations are given by the same roots of unity. Thus this action is the injective one described above, up to conjugation and the choices of generators.

Now suppose $a_j=v_{R'}(P^*t_j)>0$. Every unit of $R'$ is a $2^n$th power for each $n\ge 1$. Thus the map on local inertia induced by $P$ sends a generator of $\mathbf Z_2(1)$ to $(a_1,\ldots,a_r)$ in $\mathbf Z_2(1)^r$. Therefore, its action on $\mathbb L_P$ is $\prod_jT_j^{a_j}$. By Step~1, inertia acts trivially on $\mathbb L_P$, so $\prod_{j=1}^r T_j^{a_j}=1$. Since $\mathbf Z_2^r$ acts faithfully through the $T_j$, we have $a_1=\cdots=a_r=0$. This contradiction proves the proposition.
\end{proof}

\subsection{Comparison with model metrics}\label{sec model comparison}

We now compare the model norm with the crystalline and Hodge--Tate norms at CM points. The main result is Proposition~\ref{prop local comparison on S}. At the fixed CM point, we use Lemma~\ref{lem abelian integral comparison} to compare integral de Rham realizations.

By the following lemma, it suffices to check that the two Hodge line bundles in Proposition~\ref{prop hodge integral comparison} agree at one point on each component.

\begin{lemma}\label{lem formal line comparison}
Let $R$ be a complete discrete valuation ring with uniformizer $\varpi$, and let $\mathfrak X$ be a flat formal $R$-scheme locally topologically of finite type. Suppose that its special fiber is integral. Let $\mathfrak L_1$ and $\mathfrak L_2$ be line bundles on $\mathfrak X$, and fix an analytic isomorphism $\iota:\mathfrak L_{1,\eta}\xrightarrow{\sim}\mathfrak L_{2,\eta}$ on its rigid generic fiber. Then there is a unique integer $m$ such that
\begin{equation*}
    \iota(\mathfrak L_1)=\varpi^m\mathfrak L_2.
\end{equation*}
Moreover, if these lattices have equal pullbacks along one point $\operatorname{Spf}R'\to\mathfrak X$, where $R'/R$ is a finite extension of complete discrete valuation rings, then $m=0$.
\end{lemma}

\begin{proof}
Choose a nonempty affine open subset $\operatorname{Spf}A$ of $\mathfrak X$ such that both line bundles are trivial. After choosing trivializations, we can write $\iota$ as multiplication by some $f\in A[1/\varpi]^\times$. Choose $a,b\geq0$ such that $g=\varpi^af$ and $h=\varpi^bf^{-1}$ belong to $A$, then $gh=\varpi^{a+b}$. If $a+b>0$, then $gh\in\varpi A$. Since $A/\varpi A$ is a domain, $\varpi$ divides $g$ or $h$. We divide $g$ or $h$ by $\varpi$. By flatness over $R$, the product is then $\varpi^{a+b-1}$. We repeat until the product is $1$. Thus
\begin{equation*}
    f=\varpi^{-a}g=\varpi^m u,\qquad u\in A^\times.
\end{equation*}
The exponent is independent of the choice of local bases, and the values obtained on two formal affine opens agree wherever they overlap. The special fiber is integral, so every two nonempty opens meet. Therefore, the local exponents determine a unique integer $m$ on $\mathfrak X$. If the two lattices agree after pullback to the given point, then $\varpi^m R'=R'$, which implies $m=0$.
\end{proof}

Since formal units have absolute value one on the rigid generic fiber, the equality in Lemma~\ref{lem formal line comparison} then gives
\begin{equation*}
    \frac{\|s\|_1}{\|\iota(s)\|_2}=|\varpi|^{-m}.
\end{equation*}
Now, we apply Lemma~\ref{lem formal line comparison} to the model fixed in Section~\ref{sec models}. After a fixed finite extension of $E$, the geometrically connected components of $S$ are defined over $E$. We replace $N$ by a suitable positive multiple so that their models have geometrically integral fibers, $2\mid N$, every rational prime ramified in $E$ divides $N$, and the Hodge indices of $V$ lie in an interval of length at most $p-2$ for every $p\nmid N$. Recall that in Section~\ref{sec models} we chose a filtered algebraic bundle $\mathcal V$ on $\overline{\mathcal S}$, with $\mathcal L=\operatorname{Fil}^b\mathcal V$ over $\mathcal O_E[1/N]$. Write $\widehat{\mathcal V}_v$ and $\widehat{\mathcal L}_v$ for their completions on $\widehat{\mathcal S}_v$. For $v\nmid N$, Theorem~\ref{thm canonical crystallinity} and Proposition~\ref{prop integral realization open} give a prismatic $F$-crystal $\mathcal E_v$ with specified \'etale realization $\Lambda_p$. For convenience, we also write $\mathcal V_{\mathrm{cris},v} =D_{\mathrm{int}}(\mathcal E_v)$ for its integral de Rham realization. Then the canonical filtered comparison with $V_{\mathrm{dR}}$ identifies the rational realizations of $\mathcal V_{\mathrm{cris},v}$ and $\widehat{\mathcal V}_v$.

\begin{proposition}\label{prop hodge integral comparison}
After replacing $N$ by a suitable positive multiple, we have
\begin{equation*}
    \operatorname{Fil}^b\mathcal V_{\mathrm{cris},v}=\widehat{\mathcal L}_v\qquad(v\nmid N).
\end{equation*}
Consequently, the crystalline norm and the $\mathcal L$-model norm agree at every algebraic point of $\widehat{\mathcal S}_{v,\eta}$.
\end{proposition}

\begin{proof}
The canonical comparison identifies the rigid generic fibers of the two line bundles in the statement. Since the special fiber of each component is integral, Lemma~\ref{lem formal line comparison} reduces the proof to comparing their pullbacks at one integral CM point on each component.

We fix a CM point $P_0$ on one component and first realize the fibers of the canonical local systems and de Rham bundle at $P_0$ by a CM motive. Let $T$ be the Mumford--Tate torus of $P_0$ and $T_V$ its image in $\operatorname{GL}(V)$. Since $T_V$ is the Mumford--Tate group of a polarizable Hodge structure, \cite[Proposition~1.6 and \S3.41]{Mil2} gives a family of abelian motives on the Shimura variety for $T_V$ at a sufficiently small level. We pull this family back along $T\to T_V$ and take its fiber at a lift of $P_0$. By functoriality for morphisms of Shimura data and Hecke translations, its Betti, adelic \'etale, and filtered algebraic de Rham realizations identify with the canonical fibers at $P_0$.

By \cite[Propositions~4.6 and~4.7]{Mil1}, we may choose a CM abelian variety $A$ such that the CM motive at $P_0$ is isomorphic over $\overline{\mathbf Q}$ to a direct summand of a finite direct sum of tensor products of $H^1(A)$, $H^1(A)^\vee$, and Tate motives. The projector onto this summand is an absolute Hodge correspondence. After a finite extension $F/E$, we may further assume that $P_0$, $A$, the projector, and the isomorphism of motives are defined over $F$. By \cite[Theorem~0.3]{Bla}, the absolute Hodge projector and the isomorphism of motives are compatible with the $p$-adic de Rham comparison. The isomorphism of motives therefore identifies the two de Rham realizations compatibly with the canonical $p$-adic comparison at $P_0$ by \cite[Proposition~5.4.1, Proposition~5.5.9, and Remark~5.5.10]{DLLZ2}. For $H^1(A)$, the $p$-adic comparison is the geometric one used in Lemma~\ref{lem abelian integral comparison}, as verified in \cite[\S11]{IIK}.

Under the isomorphism above, the inclusion and projection of the direct summand have matrices over $\mathbf A_f$ in the adelic \'etale realization and over $F$ in the de Rham realization. Therefore, both maps are integral outside finitely many primes. Moreover, after replacing $N$ by a suitable positive multiple divisible by these primes and those ramified in $F$, we may assume that $P_0$ extends to an $\mathcal O_F[1/N]$-point of $\mathcal S$ and that $A$ extends to an abelian scheme $\mathcal A$ over the same ring. Then the image of the integral projector is $P_0^*\Lambda_p$ in the \'etale realization for every $p\nmid N$ and $P_0^*\mathcal V$ in the de Rham realization.

Finally, to show that the crystalline and model norms agree at $P_0$, we use the integral comparison for $H^1(A)$ together with the projector mentioned above. Fix a place $v\mid p$ of $E$ with $p\nmid N$ and a place $w\mid v$ of $F$. The point $P_0$ gives a map $\operatorname{Spf}\mathcal O_{F_w}\to\widehat{\mathcal S}_v$. Since $F_w/\mathbf Q_p$ is unramified and $p>2$, Lemma~\ref{lem abelian integral comparison} gives a prismatic $F$-crystal with \'etale realization $H^1_{\mathrm{\acute et}}(A_{\overline{F_w}},\mathbf Z_p)$ and filtered integral de Rham realization $H^1_{\mathrm{dR}}(\mathcal A/\mathcal O_{F_w})$.

Now we apply the tensor product and Tate twists chosen above to this crystal. On the \'etale realization, the integral projector has image $P_0^*\Lambda_p$. By \cite[Theorem~5.6]{BS}, the projector lifts uniquely to the crystal, and the given \'etale identification identifies its image with $P_0^*\mathcal E_v$. By the compatibility with tensor product and pullback in Proposition~\ref{prop integral realization open}, the integral de Rham realization of this summand is the image of the de Rham projector, namely $P_0^*\widehat{\mathcal V}_v$. The two Hodge filtrations on this lattice agree over $F_w$ and have locally free quotients. Therefore, their highest steps also agree, which implies
\begin{equation*}
    P_0^*\operatorname{Fil}^b\mathcal V_{\mathrm{cris},v}=P_0^*\widehat{\mathcal L}_v.
\end{equation*}
By Lemma~\ref{lem formal line comparison}, the two line bundles agree on this component and hence define the same norm. Since there are only finitely many components, we can choose one $N$ that works for all components.
\end{proof}

Now, by Proposition~\ref{prop uniform cm integrality independent}, every CM point lies in the formal tube outside a fixed finite set of places. The equality of the model and crystalline norms proved above, together with the bounds in Proposition~\ref{prop local uniform boundedness}, gives the following comparison at all finite places.

\begin{proposition}\label{prop local comparison on S}
There is a finite set $B$ of finite places of $E$, independent of the CM point, with the following properties.
\begin{enumerate}
    \item If $v\notin B$, every CM point is integral at every place above $v$, and the $\mathcal L$-norm on its fiber equals the crystalline norm.
    \item For each $v\in B$, there is a constant $C_v$ such that for every CM point $P$ and every nonzero vector $s$ in the fiber of $L$ at $P$, we have
    \begin{equation*}
       \left|\log\frac{\|s\|_{\mathcal L,v}}{\|s\|_{\mathrm{HT},v}}\right|\le C_v.
    \end{equation*}
    Here $\|\cdot\|_{\mathrm{HT},v}$ is the Hodge--Tate norm on $L$ defined in Section~\ref{sec ht points}. Moreover, if Theorem~\ref{thm local norm comparison} applies to a crystalline norm at $v$, this norm and the model norm only differ by a bounded factor.
\end{enumerate}
\end{proposition}

\begin{proof}
Take the finite set $B$ to contain the places excluded by Propositions~\ref{prop uniform cm integrality independent} and \ref{prop hodge integral comparison}. For $v\notin B$, every CM point lies in $\widehat{\mathcal S}_{v,\eta}$, where the model norm and the crystalline norm agree by Proposition~\ref{prop hodge integral comparison}. Meanwhile, at each $v\in B$, Proposition~\ref{prop local uniform boundedness} bounds the logarithmic ratio of the Hodge--Tate norm and the model norm on the proper compactification. Then the bound in this proposition for the crystalline norm follows by combining the preceding estimate with Theorem~\ref{thm local norm comparison}.
\end{proof}

\section{Heights of CM Tori}\label{sec torus}

In this section, we define the height of a pair of a CM torus with a character of that torus, and then compare this height with the global height on a Shimura variety given in Sections \ref{sec global geometry} and \ref{sec crystallinity}.
In Section \ref{sec torus data} we show how the choice of representation, lattice, and polarization give an adelic $\Q$-line bundle on the zero-dimensional Shimura variety $\Sh(T, r)$ for neat levels and then descend this line bundle to maximal level.
We define the height $h(T, r, \chi)$ as the degree of a point on $\Sh(T, r)$ with respect to this adelic line bundle, normalized by the discriminant of the polarization.
In Section \ref{sec torus constancy}, we show that this height is independent of the geometric point chosen and the choice of lattice and polarization.
We then compute how this height changes under tensor products and morphisms of tori.
Finally in Section \ref{sec torus comparison}, we prove Theorem \ref{thm introduction comparison} by comparing this height to the height on Shimura varieties.

\subsection{Adelic Line Bundles}\label{sec torus data}

Let $(T, r)$ be the Shimura datum of a torus, where $r \colon \mb{S} \to T_\R$.
Let $E(T, r)$ be the reflex field and $E_T$ the splitting field of $T$, and $d_T \coloneqq \abs{\disc(E_T)}$ the absolute discriminant of $E_T$.
Let $K_T \coloneqq \prod_p K_{T,p} \subset T(\mb{A}_f)$ be the maximal compact subgroup of $T$.
As in Section~\ref{sec models}, let $T^c \coloneqq T/T^s$, where $T^s$ is the minimal $\Q$-subtorus such that $T/T^s$ has the same split rank over $\Q$ and $\R$.
As an example, if $T = \Res_{E/\Q} \mb{G}_m$ for a CM field $E$ with maximal totally real subfield $F$, then $T^s = \ker(N_{F/\Q} \colon \Res_{F/\Q} \mb{G}_m \to \mb{G}_m)$.

The character group $X^*(T^c)=\Hom(T^c_{\clos{\Q}},\mb{G}_{m,\clos{\Q}})$ has a natural action of $\Gal(\clos{\Q}/\Q)$ given by conjugation.
A character $\chi\in X^*(T^c)$ determines an irreducible $\Q$-representation $V_\chi$ of $T^c$, which splits over $\clos{\Q}$ to the Galois conjugates $\psi$ of $\chi$, each acting on a line $\ell_\psi\subset V_{\chi, \clos{\Q}}$.
The map $r$ gives $V_\chi$ a Hodge structure and each line $\ell_\psi$ lies in a Hodge component $V^{p, q} \subset V_{\chi, \C}$.
We make the following assumption about this Hodge structure.
\begin{assump}\label{assump: Highest weight Hodge character}
    There exists a character $\chi \in X^*(T^c)$ such that $\ell_{\chi, \C} = V_\chi^{b,a}$ is the highest Hodge component.
\end{assump}
We now fix such $\chi$.
Since complex conjugation maps $V_\chi^{p, q}$ to $V_\chi^{q, p}$ and $V_\chi$ is pure of weight $a + b$, we have
\[\Fil^a V_{\chi,\C} = V_{\chi,\C}, \qquad\Fil^b V_{\chi,\C} = \ell_{\chi, \C}, \qquad\Fil^{b+1} V_{\chi,\C} = 0.\]

Since $V_\chi$ is irreducible and splits into one-dimensional characters over $\clos{\Q}$, the algebra $E_\chi\coloneqq\End_T(V_\chi)$ is a field, and dimension reasons give that $V_\chi$ is one-dimensional over it.
For each conjugate character $\psi$ of $\chi$, the action of $E_\chi$ on $\ell_\psi$ gives an embedding $\iota_\psi\colon E_\chi\hookrightarrow\clos{\Q}$, and $\psi\mapsto\iota_\psi$ identifies the Galois orbit of $\chi$ with the embeddings of $E_\chi$.
We fix an embedding of $E_\chi$ into $\clos{\Q}$ through $\iota_\chi$.
Since $T^c$ has the same split rank over $\Q$ and $\R$ and complex conjugation acts on $X^*(T^c)$ by a Galois-equivariant involution, the field $E_\chi$ is totally real or CM.
If $E_\chi$ is totally real, conjugation fixes every line $\ell_{\psi,\C}$, so every line has type $(p,p)$.
Purity and Assumption~\ref{assump: Highest weight Hodge character} then forces $E_\chi = \Q$.
Finally, $E_\chi \subset E(T,r)$, since the Hodge filtration is defined over $E(T,r)$ and $\Fil^b=\ell_\chi$.

We next choose a lattice and a polarization.
We let $\Lambda_\chi \subset V_\chi$ be any $K_T$-stable lattice.
Since $T$ acts on $V_\chi$ through $\End_T(V_\chi)^\times = E_\chi^\times$, the compact group $K_T$ acts through $\widehat{\mc{O}}_{E_\chi}^\times$, so one possible choice is $\Lambda_\chi = \mc{O}_{E_\chi} \subset E_\chi \cong V_\chi$.
Let $x \mapsto \clos{x}$ be complex conjugation on $E_\chi$, which is trivial when $E_\chi = \Q$.
A polarization of $V_\chi \cong E_\chi$ is then a trace
\begin{equation*}
    q_\alpha(x, y) = \Tr_{E_\chi/\Q}(\alpha x \clos{y}),
\end{equation*}
where $\alpha \in E_\chi^\times$ satisfies $\clos{\alpha} = (-1)^{a + b}\alpha$, and the real numbers $i^{p_\psi - q_\psi}\iota_\psi(\alpha) > 0$ are positive for all conjugates $\psi$ of $\chi$.
Here $(p_\psi, q_\psi)$ is the type of $\ell_{\psi, \C}$.
We fix some such $\alpha_\chi \in E_\chi^\times$, which exists since the conditions are open.


We now show how our choice of lattice and polarization gives us an adelic line bundle and hence heights on the zero-dimensional Shimura variety $Z_{K_T} \coloneqq S_{K_T}(T, r)$.
First, we define the local metric at a neat level $K = \prod_p K_p \subset K_T$.
Since $\chi$ is a character of $T^c$, the representation $V_\chi$ defines a filtered automorphic vector bundle $\mc{V}_{\chi, \dR}$ on $Z_K$, whose filtration is defined over $E(T, r)$.
Let $L_{\chi, K}$ be the automorphic line bundle given by $\Fil^b\mc{V}_{\chi, \dR}$.
At the infinite places, we equip $L_{\chi, K}$ with the Hodge norm given by the polarization $q_{\alpha_\chi}$, normalized by the similitude character as in Section \ref{sec models}.
At the fixed embedding $E(T,r)\hookrightarrow\C$, the Hodge norm on the fiber $\ell_{\chi,\C}$ at $z=[1,g]$ is
\begin{equation*}
    \norm{x}^2 = \abs{\nu(g)}_f \cdot i^{b - a}q_{\alpha_\chi}(x, \clos{x}), \qquad \abs{\nu(g)}_f = \prod_p\abs{\nu(g_p)}_p,
\end{equation*}
where $\nu$ is the similitude character of $q_{\alpha_\chi}$ and $x \mapsto \clos{x}$ is complex conjugation on $V_{\chi, \C}$. At each other embedding, we identify the base change of $L_{\chi,K}$ with the corresponding automorphic line bundle on the conjugate Shimura variety by \cite[Chapter~III, Theorem~5.1(b)]{Mil3}. We then use the same formula for its Hodge norm.
At the finite places, we use the $p$-adic de Rham comparison of \cite[Thm 5.3.1]{DLLZ2}.
It identifies the fiber of $\mc{V}_{\chi, \dR}$ at a point with $D_{\dR}$ of the fiber of the $p$-adic local system attached to $V_{\chi, \Q_p}$.
This fiber is de Rham by \cite[Thm. 1.2]{LZ} and the comparison isomorphism respects filtrations, so we can identify the fiber of $L_{\chi, K}$ with $\Fil^bD_{\dR}$.
We equip $L_{\chi, K}$ with the $A_{\inf}$-norm of Section \ref{sec ainf norm} attached to the fiber of the lattice $\Lambda_\chi \otimes \Z_p$.
Note that by Proposition \ref{prop ainf norm}, this norm takes values in $p^\Q$, is preserved under finite field extensions, and does not depend on the level $K$.

We claim these norms define an adelic line bundle $\overline L_{\chi, K}$ on $Z_K$.
Since $Z_K$ is a finite set of points, it suffices to show that the metrics at all but finitely many places come from a single integral model of $L_{\chi, K}$.
Let $N$ be divisible by $2$, every ramified prime of $T$, all $p$ with $K_p \subsetneq K_{T, p}$, and finally every prime  $p < b - a + 2$.
Since $T^c$ splits over a CM field, the standard principal bundle for $\mb S\xrightarrow{r}T_\R\to T^c_\R$ has an integral model away from finitely many primes by \cite[Proposition~4.2.3]{Lov2}. After replacing $N$ by a suitable positive multiple, we pull back this model to the normalization $\mc Z_K$ of $\mc O_{E(T,r)}[1/N]$ in $Z_K$ and use $\Lambda_\chi$ to obtain a model $\mc V_\chi$ of $\mc V_{\chi,\dR}$.
Let $\mc L_{\chi,K}$ be the intersection of $\mc V_\chi$ with $L_{\chi,K}$ in the generic fiber.

Let $p \nmid N$ and let $x$ be a point of $\mc{Z}_K$ over $p$.
By \cite[\S4.2.2]{Lov2} and \cite[Thm. 7.9, Rmk. 7.11]{BS}, the fiber of $\mc{V}_\chi$ at $x$ is the integral de Rham lattice of the prismatic $F$-crystal of $(\Lambda_\chi \otimes \Z_p)_x$.
This crystal is locally filtered free by Lemma \ref{lem toric crystalline good prime}, so Proposition \ref{prop ainf norm} tells us the model norm of $\mc{L}_{\chi, K}$ is the $A_{\inf}$-norm.

Note that one can think of $\overline L_{\chi, K}$ as a Hermitian $\Q$-line bundle on $\mc{Z}_K$, extended to all of $\Spec \mc{O}_{E(T, r)}$.
The integral model $\mc{L}_{\chi, K}$ gives the norms for $p \nmid N$, and at the finitely many remaining places, the $A_{\inf}$-norms take values in $p^\Q$ and so on a positive tensor power of $L_{\chi, K}$, they are the norms of $\mc{O}_{F_v}$-lattices.
So, we can extend $\mc{L}_{\chi, K}$ over all of $\Spec \mc{O}_{E(T, r)}$, and then the degree at a point is just the Arakelov degree.
However, we keep the adelic language since heights on general Shimura varieties $S$ need it because the Hodge metric is singular along the boundary.

We now descend to the maximal level $K_T$.
Choose a neat subgroup $K \subset K_T$.
The action of the quotient $K_T/K$ on $\overline L_{\chi, K}$ preserves the metric since we chose the lattice to be $K_T$-stable and the similitude character takes $K_T$ to $\widehat{\Z}^\times$.
Point stabilizers are subgroups of $K_T/K$, so they act trivially on the fibers of $[K_T : K]\overline L_{\chi, K}$.
Therefore $[K_T : K]\overline L_{\chi, K}$ descends to $Z_{K_T}$, and we can divide by $[K_T : K]$ to get an adelic $\Q$-line bundle $\overline L_{\chi, K_T}$ on $Z_{K_T}$.
This is independent of the choice of $K$, since the $A_{\inf}$-norm does not depend on the level and the metrics agree on common refinements.

\subsection{Defining the Height}\label{sec torus constancy}

We now show that the degree of $\overline L_{\chi, K_T}$ does not depend on the point of $Z_{K_T}$ chosen, and then define the height as the normalized degree that does not depend on the choice of lattice or polarization.
Recall in Section \ref{sec torus data} that to create $\overline L_{\chi, K}$, we chose the data of a $K_T$-stable lattice $\Lambda \subset V_\chi$ and a polarization $q$ of $V_\chi$, with similitude character $\nu$.
We write $\overline L_{K, \Lambda, q}$ for $\overline L_{\chi, K}$ to emphasize the dependence on $\Lambda$ and $q$.
The height of a geometric point $z$ of $Z_K$, defined over a number field $F$, with respect to the adelic line bundle $\overline L_{K, \Lambda, q}$ is
\[h_{K, \Lambda, q}(z) \coloneqq \frac{\widehat{\deg}(z^*\overline L_{K, \Lambda, q})}{[F : \Q]} = -\sum_w n_w\log\norm{s}_w,\]
where $w$ ranges over all places of $F$ and $n_w = [F_w : \Q_{v_0}]/[F : \Q]$.
The choice of nonzero element $s$ of the fiber $L_{\chi, K, z}$ does not matter due to the product formula.
Moreover, the norms are compatible under pullback to smaller level, so we can define $h_{K, \Lambda, q}$ for any $K \subset K_T$ stabilizing $\Lambda$.

\begin{proposition}\label{prop torus constancy}
For every $K_T$-stable lattice $\Lambda \subset V_\chi$ and every polarization $q$ of $V_\chi$, the function $h_{K, \Lambda, q}$ is constant on $Z_K(\clos{\Q})$.
In particular, the degree of $\overline L_{\chi, K_T}$ is independent of the geometric point of $Z_{K_T}$.
\end{proposition}
\begin{proof}
This is stated in \cite[Lem. 11.2]{PST}, but they use $T(\Q) K_p = T(\Q_p)$, which can fail, so we give a different argument using the density of $E_\chi^\times$.
For any $z_1, z_2 \in Z_K(\clos{\Q})$, there exists $t \in T(\mb{A}_f)$ such that $z_2 = tz_1$ with $t$ acting as $[g] \mapsto [gt^{-1}]$ on $Z_K$.
The element $t$ acts on $V_\chi \otimes_\Q \mb{A}_f$ by multiplication by an element $t_\chi \in (E_\chi \otimes_\Q \mb{A}_f)^\times$.
So translation pulls-back $(\Lambda, q)$ at $z_2$ to $(t_\chi^{-1}\Lambda, \abs{\nu(t^{-1})}_f q)$, where $t_\chi^{-1}\Lambda \coloneqq t_\chi^{-1}\widehat\Lambda \cap V_\chi$.
Hence functoriality gives $h_{K, \Lambda, q}(z_2) = h_{K, t_\chi^{-1}\Lambda, cq}(z_1)$, where $c \coloneqq \abs{\nu(t^{-1})}_f \in \Q$.
Replacing $q$ by $cq$ only affects the contribution at infinity, and changes the degree by $-\frac{1}{2}\log c$, which is a rational linear combination of $\log p$.
Moreover, the contributions at finite places are rational multiples of $\log p$ so the difference $h_{K, \Lambda, q}(z_2) - h_{K, \Lambda, q}(z_1)$ is also a rational linear combination of $\log p$.
Thus, it suffices to show that the difference
\[h_{K, t_\chi^{-1}\Lambda, cq}(z_1) - h_{K, \Lambda, q}(z_1)\]
has no $\log p$ contribution for all primes $p$.

Fix a prime $p$ and let $n = [E_\chi : \Q]$ be the degree of $E_\chi$.
The stabilizer of $\Lambda_p$ in $(E_\chi \otimes \Q_p)^\times$ is open and $E_\chi^\times$ is dense in $(E_\chi \otimes \Q_p)^\times$, so there is an $a \in E_\chi^\times$ such that $at_{\chi, p}^{-1}\Lambda_p = \Lambda_p$.
Multiplication by $a \in E_\chi = \End_T(V_\chi)$ is a $T$-equivariant automorphism of $V_\chi$, so we can scale our lattice by $a$ and $h_{K, t_\chi^{-1}\Lambda, cq}(z_1) = h_{K, at_\chi^{-1}\Lambda, q'}(z_1)$, where $q'(x, y) = cq(a^{-1}x, a^{-1}y)$.
The lattice $at_\chi^{-1}\Lambda$ agrees with $\Lambda$ at $p$, so both heights have the same multiple of $\log p$ contribution from the finite places.
Recalling that the polarization can be written as a trace form, if $q = q_\alpha$, then $q' = q_{\alpha\beta}$ where $\beta = \frac{c}{a \clos{a}}$.
Each embedding $\iota_\psi$ of $E_\chi$ occurs equally often among the infinite places of $F$, so the contribution of archimedean places to this difference is $-\frac{1}{2n}\log|N_{E_\chi/\Q}\beta|$.
Put $E_{\chi, p} \coloneqq E_\chi \otimes_\Q \Q_p$.
The similitude satisfies $q(t_{\chi, p}x, t_{\chi, p}y) = \nu(t_p)q(x, y)$ and hence the trace form gives $t_{\chi, p}\clos{t_{\chi, p}} = \nu(t_p)$.
Taking norms gives $2v_p(N_{E_{\chi, p}/\Q_p}t_{\chi, p}) = nv_p(\nu(t_p)) = nv_p(c)$.
Since $at_{\chi, p}^{-1}$ stabilizes $\Lambda_p$, its norm is a $p$-adic unit, so $v_p(N_{E_\chi/\Q}a) = v_p(N_{E_{\chi, p}/\Q_p}t_{\chi, p})$ and combining gives $v_p(N_{E_\chi/\Q}\beta) = 0$.
Thus the coefficient of $\log p$ in the contribution of archimedean places is zero.
This holds for all primes $p$ and hence the two heights are the same.
\end{proof}

In this way, we can refer to the height $h_{K, \Lambda, q} \coloneqq h_{K, \Lambda, q}(z)$ for any geometric point $z \in Z_K(\clos{\Q})$.
This height still depends on our choice of lattice and polarization, and we now determine the dependence.

\begin{proposition}\label{prop: torus lattice level change}
    Let $K' \subset K \subset T(\mb{A}_f)$ be two compact open subgroups and let $\Lambda' \subset \Lambda$ be $K$-stable lattices in $V_\chi$.
    Then
    \[h_{K', \Lambda, q} = h_{K, \Lambda, q}\]
    and
    \[0 \le h_{K, \Lambda, q} - h_{K, \Lambda', q} \le \log [\Lambda : \Lambda'].\]
\end{proposition}
\begin{proof}
    The first equality is because the adelic line bundle degree is unchanged under level pull-back.
    In general, for any prime $p$, we have that $p^{v_p([\Lambda : \Lambda'])}\Lambda_p \subset \Lambda_p' \subset \Lambda_p$ and hence the second part of Proposition \ref{prop ainf norm} gives us the desired inequality.
\end{proof}

If we identify $V_\chi$ with $E_\chi$, we can give an explicit formula for this difference when $\Lambda$ is chosen to be $\mc{O}_{E_\chi}$-stable.
In this case, we can view $\Lambda \subset V_\chi \cong E_\chi$ as a fractional ideal and note that any such $\Lambda$ is $K_T$-stable.

\begin{proposition}\label{prop: fractional ideal degree}
Set $n = [E_\chi : \Q]$ and let $\mf{a} \subset E_\chi$ be a fractional ideal, let $q_\alpha$ and $q_{\alpha_0}$ be polarizations of $V_\chi = E_\chi$.
Then
\[
    h_{K_T, \mf{a}, q_\alpha} - h_{K_T, \mc{O}_{E_\chi}, q_{\alpha_0}} = -\frac{1}{2n}\log\frac{\abs{\disc(q_\alpha|\mf{a})}}{\abs{\disc(q_{\alpha_0}|\mc{O}_{E_\chi})}}.
\]
\end{proposition}
\begin{proof}
For each $p$, choose $c_p \in E_{\chi, p}^\times$ such that $\mf{a} \otimes \Z_p = c_p\mc{O}_{E_\chi, p}$.
Through our embedding $\iota_\chi \colon E_\chi \to E(T, r)$, the element $c_p$ acts on the fibers of $L_{\chi, K}$ through multiplication.
This multiplication is an isomorphism of integral $p$-adic local systems so Proposition \ref{prop ainf norm} gives $\norm{s}_{\mf{a}, v} = \abs{c_p}_v^{-1}\norm{s}_{\mc{O}_{E_\chi}, v}$ at every $v \mid p$.
This holds for all primes $p$ and hence the finite part of the difference of heights is $-\frac{1}{n}\log N(\mf{a})$.
At infinity, the Hodge norms at a place extending $\iota_\psi \colon E_\chi \to \clos{\Q}$ differ by $\abs{\iota_\psi(\alpha/\alpha_0)}^{1/2}$.
Thus the total difference is
\[h_{K, \mf{a}, q_\alpha} - h_{K, \mc{O}_{E_\chi}, q_{\alpha_0}} = -\frac{1}{n} \log N(\mf{a}) -\frac{1}{2n}\log\abs{N_{E_\chi/\Q}(\alpha/\alpha_0)}.\]
Then noting that $\abs{\disc(q_\alpha|\mf{a})} = \abs{\disc(E_\chi)}\abs{N_{E_\chi/\Q}(\alpha)}N(\mf{a})^2$ gives us the desired form.
\end{proof}

This immediately gives us the following invariant quantity.

\begin{corollary}\label{cor: canonical torus height}
    Let $\Lambda \subset V_\chi$ be an $\mc{O}_{E_\chi}$-stable lattice and $q$ a polarization of $V_\chi$.
    Let $K \subset T(\mb{A}_f)$ be an open compact subgroup.
    Then the quantity
    \[h(T, r, \chi) \coloneqq h_{K, \Lambda, q} + \frac{1}{2[E_\chi : \Q]} \log \abs{\disc(q|\Lambda)}\]
    is independent of the choice of $\Lambda, q$, and $K$.
\end{corollary}

\begin{remark}
    By the Minkowski argument in \cite[Lem. 11.3]{PST}, we can always find some lattice $\Lambda_\chi$ and polarization $q_{\alpha_\chi}$ so that the difference between this height and the degree of the line bundle is
    \[\abs*{h(T, r, \chi) - h_{K_T, \Lambda_\chi, q_{\alpha_\chi}}} \le 1 + \log d_T.\]
    To be more precise, we choose $\Lambda = \mc{O}_{E_\chi}$ and then Minkowski's second theorem allows us to find $\alpha \in \mc{O}_{E_\chi}$ such that
    \[
        1 \le \abs{\disc(q_{\alpha_\chi}|\Lambda_\chi)} \le (3n)^n d_T^{n/2 + 1},
    \]
    where $n = [E_\chi : \Q]$.
    The explicit bound of $1 + \log d_T$ then follows.
\end{remark}

Finally, we compute how our height function $h(T, r, \chi)$ behaves under multiplication of characters and morphisms.

\begin{proposition}\label{prop torus operations}
If $f \colon (T_1, r_1) \to (T_2, r_2)$ is a morphism of Shimura data of tori and $\chi \in X^*(T^c_{2, \clos{\Q}})$ is a character of $T_2$ satisfying Assumption \ref{assump: Highest weight Hodge character}, then $\chi \circ f \in X^*(T_{1, \clos{\Q}})$ also satisfies the assumption and
\[h(T_1, r_1, \chi \circ f) = h(T_2, r_2, \chi).\]

Moreover, if $(T, r)$ is Shimura datum for a torus and suppose $\chi_1, \chi_2 \in X^*(T^c_{\clos{\Q}})$ are characters of $T$ satisfying Assumption \ref{assump: Highest weight Hodge character}.
Then $\chi_1 \cdot \chi_2 \in X^*(T_{\clos{\Q}})$ also satisfies the assumption and
\[\abs*{h(T, r, \chi_1\chi_2) - h(T, r, \chi_1) - h(T, r, \chi_2)} \le [E_T : \Q]\log d_T.\]
\end{proposition}

\begin{proof}
We follow the arguments of \cite[$\S11.3$]{PST}.

We begin with proving the first statement.
Since $f$ is a map of Hodge data, it is defined over $\Q$ and $f \circ r_1 = r_2$.
Thus any conjugate of $\chi$ that restricts to $\chi\circ f$ occurs in the highest Hodge component of $V_\chi$. By Assumption~\ref{assump: Highest weight Hodge character}, any such conjugate must equal $\chi$. Hence $\chi \circ f$ also satisfies this assumption and $V_{\chi \circ f} = V_\chi$ with $T_1$ acting on $V_\chi$ through $f$.
The equality of vector spaces gives $E_\chi = E_{\chi \circ f}$ and we choose the same lattice and polarization on both sides.
By \cite[Thm. 5.3.1]{DLLZ2}, the $p$-adic de Rham comparison is functorial for morphisms of Shimura datum and hence $f$ identifies the pairs $(V_{\Z_p}, \Xi)$ defining the $A_{\inf}$-norm.
Thus Proposition \ref{prop ainf norm} says that the norms at every prime agree, and so the adelic line bundle on $Z_{T_2}$ is pulled back to the adelic line bundle on $Z_{T_1}$.
The normalizations also agree and hence we get an equality of heights $h(T_1, r_1, \chi \circ f) = h(T_2, r_2, \chi)$.

Now we prove the second statement.
For $i = 1, 2$, let $V_i \coloneqq V_{\chi_i}$ and $\Lambda_i \coloneqq \mc{O}_{E_{\chi_i}} \subset V_i$, and let $q_i \coloneqq q_{\alpha_i}$ be a polarization of $V_i$.
Set $E_i \coloneqq E_{\chi_i}$ have degree $n_i \coloneqq [E_i : \Q]$.
On $V_1 \otimes V_2$, we have the lattice $\Lambda_1 \otimes \Lambda_2 \subset V_1 \otimes V_2 \cong E_1 \otimes E_2$ and the polarization $q_1 \otimes q_2 = q_{\alpha_1 \otimes \alpha_2}$ on it.
We note that if $\psi_1$ is a conjugate character to $\chi_1$ and $\psi_2$ to $\chi_2$, then the Hodge type of $\ell_{\psi_1, \C} \otimes \ell_{\psi_2, \C}$ is the sum of the types of the individual characters.
By purity and Assumption \ref{assump: Highest weight Hodge character}, the highest Hodge component of $V_{1} \otimes V_{2}$ is just $\ell_{\chi_1, \C} \otimes \ell_{\chi_2, \C}$.
This implies the same for $V_{\chi_1\chi_2} \subset V_{1} \otimes V_{2}$ and hence $\chi_1\chi_2$ satisfies Assumption \ref{assump: Highest weight Hodge character}.

Since the highest Hodge component of $V_1 \otimes V_2$ is the line $\ell_{\chi_1, \C} \otimes \ell_{\chi_2, \C}$, the choice of lattice $\Lambda_1 \otimes \Lambda_2$ and polarization $q_1 \otimes q_2$, and using the $A_{\inf}$-norm at all finite places allows us to define an adelic line bundle and height
\[h_{K, \Lambda_1 \otimes \Lambda_2, q_1 \otimes q_2}.\]
By Proposition \ref{prop ainf norm}, the $A_{\inf}$-norm on $\Lambda_1 \otimes \Lambda_2$ is just the product of the $A_{\inf}$-norms on $\Lambda_1$ and $\Lambda_2$ respectively.
Similarly, the Hodge norm of $q_1 \otimes q_2$ is just the product of that on $q_1$ and $q_2$, and hence we have
\[h_{K, \Lambda_1 \otimes \Lambda_2, q_1 \otimes q_2} = h_{K, \Lambda_1, q_1} + h_{K, \Lambda_2, q_2}.\]
Thus, we can express the sum of heights as a single adelic line bundle degree by Corollary \ref{cor: canonical torus height} as
\[h(T, r, \chi_1) + h(T, r, \chi_2) = h_{K, \Lambda_1 \otimes \Lambda_2, q_1 \otimes q_2} + \frac{\log \abs{\disc(q_1|\Lambda_1)}}{2n_1} + \frac{\log \abs{\disc(q_2|\Lambda_2)}}{2n_2}.\]

Now we compare this degree with $h(T, r, \chi_1\chi_2)$.
Since $\ell_{\chi_1, \C} \otimes \ell_{\chi_2, \C} \cong \ell_{\chi_1\chi_2, \C}$ is the highest Hodge component of $V_1 \otimes V_2$, a Galois automorphism fixes $\chi_1\chi_2$ if and only if it fixes $\chi_1$ and $\chi_2$, implying that $E_{\chi_1\chi_2} = E_1E_2$.
Let $R$ be the maximal order in $E_1 \otimes E_2$.
It contains $\mc{O}_{E_1} \otimes \mc{O}_{E_2}$ and is also $K$ stable.
Then since the tensor product $E_1 \otimes E_2$ is a product of number fields, one of which is $E_1\cdot E_2 = E_{\chi_1\chi_2}$, there exists some idempotent $e_{\chi_1\chi_2} \in R$ such that $E_{\chi_1\chi_2} \cong e_{\chi_1\chi_2}(E_1 \otimes E_2)$ and $\Lambda_{\chi_1\chi_2} \coloneqq \mc{O}_{E_{\chi_1\chi_2}} = e_{\chi_1\chi_2}R$.
By Proposition \ref{prop ainf norm}, the $A_{\inf}$-norm respects multiplication by idempotents.
Moreover, the polarization is a trace form on the product of fields $E_1 \otimes E_2$, and hence splits orthogonally for each field and we let $q_{\chi_1\chi_2}$ denote the part on $E_{\chi_1\chi_2}$, which is $q_{\alpha_{\chi_1\chi_2}}$ for $\alpha_{\chi_1\chi_2} = e_{\chi_1\chi_2}(\alpha_1 \otimes \alpha_2)$.
Thus, the Hodge norms agree at infinity and we get
\[h_{K, \Lambda_{\chi_1\chi_2}, q_{\chi_1\chi_2}} = h_{K, R, q_1 \otimes q_2}.\]
Thus, we get that
\[h(T, r, \chi_1\chi_2) = h_{K, R, q_1 \otimes q_2} + \frac{\log\abs{\disc(q_{\chi_1\chi_2}|\Lambda_{\chi_1\chi_2})}}{2n_{12}},\]
where $n_{12} = [E_{\chi_1\chi_2}:\Q]$.
We can now calculate the difference as
\begin{align*}
    &h(T, r, \chi_1) + h(T, r, \chi_2) - h(T, r, \chi_1\chi_2) \\
    &\quad = \paren*{h_{K, \Lambda_1 \otimes \Lambda_2, q_1 \otimes q_2} - h_{K, R, q_1 \otimes q_2}} + \frac{\log\abs{\disc(q_1|\Lambda_1)}}{2n_1} \\
    &\qquad + \frac{\log\abs{\disc(q_2|\Lambda_2)}}{2n_2} - \frac{\log\abs{\disc(q_{\chi_1\chi_2}|\Lambda_{\chi_1\chi_2})}}{2n_{12}}.
\end{align*}

The change of lattice from $\Lambda_1 \otimes \Lambda_2$ to $R$ can be bounded by Proposition \ref{prop ainf norm} or Proposition \ref{prop: torus lattice level change} by $\log[R : \mc{O}_{E_1} \otimes \mc{O}_{E_2}]$.
We can loosely bound this since the square of the index divides the discriminant of $\mc{O}_{E_1} \otimes \mc{O}_{E_2}$, which is $\abs{\disc(E_1)}^{n_2}\abs{\disc(E_2)}^{n_1}$.
Since $E_i \subset E_T$, we get
\[0 \le h_{K, R, q_1 \otimes q_2} - h_{K, \Lambda_1 \otimes \Lambda_2, q_1 \otimes q_2} \le \log[R : \mc{O}_{E_1} \otimes \mc{O}_{E_2}] \le \frac{n_1 + n_2}{2}\log d_T.\]

As for the discriminant terms, we note that for a number field $F$ and trace form $q_\alpha$ on it, the discriminant is $\abs{\disc(q_\alpha|\mc{O}_F)} = \abs{\disc(F)}\abs{N_{F/\Q}\alpha}$.
We can precisely write $\alpha_{\chi_1\chi_2} = \iota_{\chi_1}(\alpha_1)\iota_{\chi_2}(\alpha_2)$ and hence
\[\frac{\log\abs{N_{E_{\chi_1\chi_2}/\Q}\alpha_{\chi_1\chi_2}}}{2n_{12}} = \frac{\log\abs{N_{E_1/\Q}\alpha_1}}{2n_1} + \frac{\log\abs{N_{E_2/\Q}\alpha_2}}{2n_2}.\]
The terms involving the polarizations cancel. The remaining term satisfies
\begin{equation*}
    0\le \frac12\log\frac{\abs{\disc(E_1)}^{1/n_1}\abs{\disc(E_2)}^{1/n_2}}{\abs{\disc(E_1E_2)}^{1/n_{12}}}
    \le \frac{\log d_T}{2[E_T:\Q]}.
\end{equation*}
Combining everything, we get that
\[-\frac{n_1 + n_2}{2}\log d_T \le h(T, r, \chi_1) + h(T, r, \chi_2) - h(T, r, \chi_1\chi_2) \le \frac{\log d_T}{2[E_T : \Q]},\]
and hence
\[\abs*{h(T, r, \chi_1\chi_2) - h(T, r, \chi_1) - h(T, r, \chi_2)} \le [E_T : \Q]\log d_T.\]
\end{proof}

\subsection{Comparison with Heights on Shimura Varieties}\label{sec torus comparison}

We now prove Theorem~\ref{thm introduction comparison} and compare the torus height $h(T, r, \chi)$ with a global height on a Shimura variety it embeds in.
Let $(S, V, \Lambda, q, \clos{L})$ be as in Section \ref{sec models}, with $S = \Sh_K(G, X)$ a Shimura variety, $V$ a rational representation of $G$ whose highest Hodge component is a line with a $K$-stable lattice $\Lambda$ and polarization $q$, and $\clos{L}$ the resulting adelic line bundle on $S$.

\begin{theorem}\label{thm degree comparison on S}
Let $i\colon(T, r) \hookrightarrow (G, X)$ be a zero-dimensional Shimura subdatum, let $K' \coloneqq K \cap T(\mb{A}_f)$, and let $\chi$ be the character of $T$ on the highest Hodge component of $V$.
For every geometric point $z$ of $S_{K'}(T, r)$,
\[\abs{h_{\overline L}(i(z)) - h(T, r, \chi)} \le C\paren*{1 + \log d_T + \log[K_T : K']},\]
where $C$ depends only on the data $(S, V, \Lambda, q, \clos{L})$.
\end{theorem}
\begin{proof}
First note that pulling back adelic line bundles does not change degrees and therefore if $\pi \colon \Sh_{K'}(T, r) \to \Sh_{K_T}(T, r)$ denotes the quotient map, we can write the left hand side as
\[h_{\clos{L}}(i(z)) - h(T, r, \chi) = \frac{\widehat{\deg} z^*(i^*\clos{L} - \pi^* \clos{L}_{\chi, K_T})}{[\Q(z) : \Q]} - \frac{\log \abs{\disc(q_{\alpha_\chi} | \Lambda_\chi)}}{2[E_\chi : \Q]}\]
for any choice of polarization $q_{\alpha_\chi}$ and $\mc{O}_{E_\chi}$-stable lattice $\Lambda_\chi$ of $V_\chi$.
So to bound the difference, we choose $\Lambda_\chi$ and $q_{\alpha_\chi}$ and bound how much the metrics given by $\clos{L}$ and $\clos{L}_{\chi, K_T}$ differ at $z$.

Let $T_0 \subset T$ be the Mumford--Tate group of $r$.
Viewed as a $T_0$-representation, the vector space $V$ splits up into a product of irreducible representations $V = \prod_i V_i^{n_i}$, and let $V_1$ be the irreducible $T_0$-representation containing $\ell_\chi$.
Then $n_1 = 1$ because the highest Hodge component $\ell_{\chi, \C}^{n_1}$ is a line.
Since $T$ commutes with $T_0$, it also preserves $V_1$ meaning $V_1 \cong V_\chi$ and hence $\End_{T_0}(V_1) = \End_T(V_\chi) = E_\chi$.
Let $A$ denote the center of $\End_{T_0}(V) = \prod_i M_{n_i}(E_i)$ with maximal order $\mc{O}_A$, and let $R \coloneqq A \cap \End_\Z(\Lambda)$.
By applying \cite[Thm. 4.1]{DO} with $C_{41} = 1$, there exists a constant $C = C(S, V, \Lambda)$ such that $[\mc{O}_A : R] \le C(d_{T_0}[K_{T_0} : K \cap T_0(\mb{A}_f)])^C$.
Note that $d_{T_0} \le d_T$ and $[K_{T_0} : K \cap T_0(\mb{A}_f)] \le [K_T : K']$ so we can replace all bounds with those over $T$.
We remark that if $V$ is not faithful, then we can apply \cite[Thm. 4.1]{DO} to $\Lambda \oplus \Lambda_W \subset V \oplus W$ for some faithful representation $(\Lambda_W, W)$ and then project.
We replace $\Lambda$ with $\Lambda' \coloneqq [\mc{O}_A : R]\mc{O}_A \Lambda$, which is $\mc{O}_A$-stable and satisfies $[\mc{O}_A : R] \Lambda \subset \Lambda' \subset \Lambda$.
The lattice $\Lambda'$ and its components are also $K'$-stable since $T$ acts through $\End_T(V) \subset \End_{T_0}(V)$, and hence its action commutes with $A$.
Thus, the index is bounded by $[\Lambda : \Lambda'] \le [\mc{O}_A : R]^{\dim V}$.
The benefit is that now $\Lambda'$ splits up into a product of lattices over the components $V_i^{n_i}$, and hence there is an idempotent $e_\chi \in \mc{O}_A$ such that $e_\chi \mc{O}_A = \mc{O}_{E_\chi}$.
We set $\mf{a} \coloneqq \Lambda_\chi \coloneqq e_\chi \Lambda'$, which is $\mc{O}_{E_\chi}$-stable and hence a fractional ideal of $E_\chi$.

By Proposition \ref{prop local comparison on S}, there exists a finite set of places $B$, depending only on the data $(S, V, \Lambda, q, \clos{L})$, such that for every CM point, the metric given by $\clos{L}$ is the crystalline norm for places outside $B$, and differs from the Hodge--Tate norm by a bounded factor for places in $B$.
For places outside $B$, Proposition \ref{prop integral realization open} and the third part of Proposition \ref{prop ainf norm} give that the crystalline norm is the $A_{\inf}$-norm of $(V, \Lambda)$.
For places in $B$, Proposition \ref{prop local comparison on S} bounds the difference between the norm given by $\clos{L}$ and the Hodge--Tate norm from $\Lambda$.

By Propositions~\ref{prop ainf norm} and~\ref{prop ht compatibility}, replacing $\Lambda$ by $\Lambda'$ at a place over $p$ changes the logarithm of either norm by at most $v_p([\Lambda:\Lambda'])\log p$. Both norms from $\Lambda'$ agree on $\ell_\chi$ with those from $\Lambda_\chi$. Finally, we use the fourth part of Proposition \ref{prop ainf norm} to bound the difference between Hodge--Tate norm and $A_{\inf}$-norm on $\Lambda_\chi$, which is uniform over all CM points since $[E_\chi : \Q] = \dim V_\chi \le \dim V$.
Thus in total, the difference in the metrics at the finite places is bounded by
\[C + \log[\mc{O}_A : R] + \log [\Lambda : \Lambda']\le C' (1 + \log d_T + \log [K_T : K']).\]

Finally at infinity, we first scale $q$ by a fixed integer so that it is integral on $\Lambda$, and this affects the height on $S$ by a fixed constant.
The polarization $q$ splits into a sum of polarizations for each component $V_i^{n_i}$ and we take $q_{\alpha_\chi}$ to be the part of $q$ on $V_1 \cong V_\chi$.
So, the Hodge norms at infinity agree and we get that
\[\abs*{\frac{\widehat{\deg} z^*(i^*\clos{L} - \pi^* \clos{L}_{\chi, K_T})}{[\Q(z) : \Q]}} \le C(1 + \log d_T + \log [K_T : K']).\]

To bound the last part, the orthogonality of $q$ gives
\[1 \le \abs{\disc(q_{\alpha_\chi} | \mf{a})} \le \abs{\disc(q | \Lambda')} = [\Lambda : \Lambda']^2\abs*{\disc(q | \Lambda)}.\]
Thus its logarithm is again $O(1 + \log d_T + \log [K_T : K'])$, proving the theorem.
\end{proof}

\section{Heights of Partial CM Types and the Height Bound}\label{sec cm}

In this section, we compare the height function $h(T, r, \chi)$ with Colmez's height function on Galois class functions given in terms of periods in \cite{Col}.
When $G$ is adjoint and $\chi$ is the character on the canonical bundle of $S$, we use \cite[Proposition~2.3]{Zha} to express $h(T,r,\chi)$ in terms of Faltings heights.
Faltings heights of CM abelian varieties can be bounded as in \cite[Cor. 3.3]{Tsi}, and hence heights of partial CM-types are also bounded.
We then compare $h(T,r,\chi)$ with $h_{\overline L}(P)$ and pass to a Weil height to prove Theorem~\ref{thm introduction height}.
We first review Colmez's height function and also express our height in terms of periods in Section \ref{sec cm periods} before comparing the two in Section \ref{sec cm colmez}, proving Theorem \ref{thm introduction colmez}.
Then in Section \ref{sec cm height bound} we show how to get a character $\chi$ of a special point $(T, r)$ satisfying Assumption \ref{assump: Highest weight Hodge character} and thus prove Theorem \ref{thm introduction height}, and then deduce the Andr\'e--Oort Conjecture.

\subsection{Colmez's height function and periods}\label{sec cm periods}

We first recall Colmez's height function from \cite{Col}.
Let $\mc{CM}$ be the space of locally constant functions $f \colon \Gal(\clos{\Q}/\Q) \to \Q$ that factor through the Galois group of a CM field and such that $f(g) + f(cg)$ does not depend on $g$, where $c$ is complex conjugation.
Let $\mc{CM}^0 \subset \mc{CM}$ be the subspace of class functions, and let $f \mapsto f^0$ denote averaging over conjugation, for which $f(g) + f(cg)$ is still constant since $c$ is central in the Galois group of a CM field.
Now let $E$ be a CM field and let $\Phi$ be a CM-type of $E$ and $\tau \in \Hom(E, \C)$.
We define the function $a_{\Phi, \tau} \in \mc{CM}$ by $a_{\Phi, \tau}(g) = \mathbf{1}_{\Phi}(g\tau)$, that is it is $1$ precisely when $g\tau \in \Phi$.
Note that $a_{\Phi, \tau} \in \mc{CM}$ because $a_{\Phi, \tau}(g) + a_{\Phi, \tau}(cg) = 1$.
Colmez then defines a height function $ht(\Phi, \tau)$ through complex and $p$-adic periods of an abelian variety with CM by $(\mc{O}_E, \Phi)$.
Moreover, he proves the following about this height function.

\begin{theorem}[{\cite[Thm. II.2.10]{Col}}]
    There exists a unique $\Q$-linear map $ht \colon \mc{CM}^0 \to \R$ such that $ht(a_{\Phi, \tau}^0) = ht(\Phi, \tau)$.
    Moreover, if $A$ is an abelian variety with CM by $(\mc{O}_E, \Phi)$, then
    \[h_{\mathrm{Falt}}(A) = \sum_{\tau \in \Phi} \paren*{ht(a_{\Phi, \tau}^0) - \frac{1}{2} \mu_{\mathrm{Art}}(a_{\Phi, \tau}^0)},\]
    where $\mu_{\mathrm{Art}} : \mc{CM}^0 \to \R$ is another $\Q$-linear map defined by log discriminant terms.
    The term $h_{\mathrm{Falt}}(A)$ denotes the Faltings height of $A$, with archimedean metric normalized as in \cite[Defn. 3.1]{Zha}.
\end{theorem}

\begin{remark}
    We adopt the convention of \cite{Zha} by using the negative of Colmez's original function.
\end{remark}

In order to compare our height $h(T, r, \chi)$ with Colmez's height function, we mimic Colmez and express the height of a character through periods.
Recall that $\chi$ gives a filtered automorphic vector bundle $\mc{V}_{\chi, \dR}$ on $Z_K \coloneqq \Sh_K(T, r)$ whose filtration is defined over $E(T, r)$, as well as the line bundle $L_{\chi, K} \coloneqq \Fil^b \mc{V}_{\chi, \dR}$.
Fix a nonzero $\lambda \in V_\chi$ giving the lattice $\Lambda = \mc{O}_{E_\chi} \lambda \subset V_\chi$ and a polarization $q_\alpha$ integral on $\Lambda$, giving the adelic line bundle $\clos{L}_{K, \Lambda, q_\alpha}$ with underlying line bundle $L_{\chi, K}$.
Let $z \in Z_{K}(F)$ be an $F$-point for $F/\Q$ Galois and $F \supset E(T, r)$, and fix a nonzero section $\omega \in L_{\chi, K, z}$.
We also fix a distinguished embedding $\sigma_0 \colon F \to \C$ and choose $z$ with $z^{\sigma_0} = [1, 1]$ so that the fiber of the \'etale local system defined by $\Lambda$ at $z^{\sigma_0}$ is $\Lambda \otimes \widehat{\Z}$.

For each embedding $\sigma:F\to\C$, let $\omega^\sigma$ be the image of $\omega$ at $z^\sigma$, and define
\begin{equation*}
    \abs{\Pi_\sigma}=\frac{\norm{\omega^\sigma}}{\abs{\sigma\iota_\chi(\alpha)}^{1/2}}.
\end{equation*}
Now, for each place $v\mid p$ of $F$, let $V_{\chi,p}$ be the $p$-adic \'etale realization of $V_\chi$ at $z$ over $F_v$. It is de Rham and has lattice $\Lambda\otimes\Z_p$. For each embedding $\sigma:F\to\C_p$ inducing $v$, let $\omega^\sigma$ be the image of $\omega$ in $D_{\dR}(V_{\chi,p})\otimes_{F_v,\sigma}\C_p$.
As in the complex case, $E_\chi$ acts on $\omega^\sigma$ through $\sigma \circ \iota_\chi$.

\begin{lemma}\label{lem cm period height formula}
Suppose that for every $p$, the Breuil--Kisin--Fargues module $U$ of the lattice $\Lambda \otimes \Z_p$ is free over $\mc{O}_{E_\chi} \otimes A_{\inf}$, and let $u_p \in U$ be a generator.
For each $\sigma \colon F \to \C_p$, write $\omega^\sigma = \Pi_{\sigma, p}\clos{u_{p, \sigma}}$, where $\clos{u_{p, \sigma}}$ is the component of the reduction of $u_p$ modulo $\xi$ in the line containing $\omega^\sigma$, and $\Pi_{\sigma, p} \in \C_p^\times$.
Then
\[h(T, r, \chi) = \frac{1}{[F : \Q]}\paren*{-\sum_{\sigma \colon F \to \C}\log\abs{\Pi_\sigma} + \sum_p\sum_{\sigma \colon F \to \C_p}v_p(\Pi_{\sigma, p})\log p} - \frac{\log\abs{\disc(E_\chi)}}{2[E_\chi : \Q]}.\]
\end{lemma}
\begin{proof}
We use $\clos{L}_{K, \Lambda, q_\alpha}$ to compute $h(T, r, \chi)$ by taking the degree of the section $\omega$.
Set $n = [E_\chi : \Q]$.
Since the Hodge norm is $\norm{\omega^{\sigma}}^2 = \abs{\sigma(\iota_\chi(\alpha))} \abs{\Pi_\sigma}^2$, after summing over $\sigma$ the difference of the archimedean contributions of $h_{K, \Lambda, q_\alpha}(z)$ and the $-\log\abs{\Pi_\sigma}$ is $-\frac{1}{2n}\log\abs{N_{E_\chi/\Q}(\alpha)}$.

Now fix $\sigma \colon F \to \C_p$ and let $\tau_\sigma = \sigma \circ \iota_\chi \colon E_\chi \to \C_p$.
Let $\Xi = D_{\dR}(V_{\chi, p}) \otimes_{F_v, \sigma} B_{\dR}^+$, and let $\ell_{\sigma \circ \iota_\chi} \subset \Xi/\xi\Xi$ be the line on which $E_\chi$ acts through $\tau_\sigma$.
Then $\omega^\sigma \in \ell_{\sigma \circ \iota_\chi}$.
By definition, the $A_{\inf}$-norm is taken with respect to $U/\xi U \cap \ell_{\sigma \circ \iota_\chi}$.
Specifically, we can write $U/\xi U \cap \ell_{\sigma \circ \iota_\chi} = \mc{O}_{\C_p} \cdot e_\sigma$ and thus $\omega^\sigma = c e_\sigma$ for $c \in \C_p^\times$, and then $\norm{\omega^\sigma}_{\inf} = \abs{c}_p$.
By our freeness assumption, we have $U/\xi U = (\mc{O}_{E_\chi} \otimes \mc{O}_{\C_p})\clos{u}_p$.
For each prime $\mf{q} \mid p$ of $E_\chi$, choose a generator $\alpha_{\mf{q}}$ for $\mc{O}_{E_{\chi, \mf{q}}}$ over $\Z_p$ with minimal polynomial $f_\mf{q}(t) \in \Z_p[t]$.
Thus, we can realize $\mc{O}_{E_\chi} \otimes \mc{O}_{\C_p}$ as the image of $\prod_\mf{q}\mc{O}_{\C_p}[t]/(f_\mf{q}(t))$ in $\prod_\tau \mc{O}_{\C_p, \tau}$, where $\tau$ runs over all embeddings $E_\chi \to \C_p$.
The line $\ell_{\sigma \circ \iota_\chi}$ is the copy of $\mc{O}_{\C_p}$ corresponding to $\tau_\sigma$, and summing over all embeddings $\sigma \colon F \to \C_p$ sums over all $\tau$ $[F : E_\chi]$ times.
The difference between the $A_{\inf}$-norm and $\Pi_{\sigma, p}$ is precisely the difference between intersecting $U/\xi U$ with $\ell_{\sigma \circ \iota_\chi}$ and projecting it to the line, which is the difference between intersecting the image of $\prod_{\mf{q}} \mc{O}_{\C_p}[t]/(f_\mf{q}(t))$ in $\prod_\tau \mc{O}_{\C_p, \tau}$ with $\mc{O}_{\C_p, \tau_\sigma}$ and projecting to that coordinate, which gives all of $\mc{O}_{\C_p, \tau_\sigma}$.

For each prime $\mf{q}$, the map $\mc{O}_{\C_p}[t]/(f_\mf{q}(t)) \to \prod_\tau \mc{O}_{\C_p}$ is given by mapping $t$ to the roots $(\tau(\alpha_\mf{q}))_\tau$, where the product is taken over all $\tau$ inducing $\mf{q}$.
So, the intersection with $\mc{O}_{\C_p, \tau_\sigma}$ is given by the $\tau_\sigma$-th row in the inverse of the Vandermonde matrix $(\tau(\alpha_\mf{q})^i)_{\tau, i}$, and hence
\[\norm{\omega^\sigma}_{\inf} = \abs{\Pi_{\sigma, p}}_p \abs*{\prod_{\tau \neq \tau_\sigma}(\tau(\alpha_\mf{q}) - \tau_\sigma(\alpha_\mf{q}))}_p^{-1}.\]
The product of these over all $\tau_\sigma$ for a given $\mf{q}$ is $\abs{\disc(f_\mf{q})}_p^{-1} = \abs{\disc(E_{\chi, \mf{q}}/\Q_p)}_p^{-1}$.
Thus, for each finite prime $p$, using the intersection in place of the projection adds $\frac{1}{n}\log\abs{\disc(E_\chi)}_p$ to the normalized degree.

Combining everything,
\[h_{K, \Lambda, q_\alpha}(z) - \frac{1}{[F : \Q]}\paren*{-\sum_{\sigma \colon F \to \C}\log\abs{\Pi_\sigma} + \sum_p\sum_{\sigma \colon F \to \C_p}v_p(\Pi_{\sigma, p})\log p}\]
\[= -\frac{\log \abs{N_{E_\chi/\Q}(\alpha)}}{2n} - \frac{\log \abs{\disc(E_\chi)}}{n}.\]
Since $\abs{\disc(q_\alpha|\mc{O}_{E_\chi})} = \abs{\disc(E_\chi)}\abs{N_{E_\chi/\Q}(\alpha)}$, adding the normalization term of $h(T, r, \chi)$ proves the lemma.
\end{proof}

This period height generalizes in the following way.

\begin{defn}\label{defn cm degree of repn}
    Let $(T, r)$ be a Shimura datum for a torus, and let $W$ be a rational representation of $T^c$ with a polarization with similitude $\nu_W$.
    Assume that $E$ is CM or $\Q$ and acts $T$-equivariantly on $W$, and that $W$ is free of rank one over $E$. We require the adjoint of $u\in E$ for the polarization to be $\clos u$.
    Let $z \in \Sh_K(T, r)(F)$ be an $F$-point for $F/\Q$ Galois and $F \supset E, E(T, r)$, and fix $w \in W$ and identify $W \cong E$ through $w$ with lattice $\Lambda = \mc{O}_E w$.
    Moreover fix an embedding $\sigma_0 \colon F \to \C$ and assume $z^{\sigma_0} = [1, 1]$.
    As above, suppose for every $p$ that the Breuil--Kisin--Fargues module of $\Lambda \otimes \Z_p$ is free over $\mc{O}_E \otimes A_{\inf}$ with generator $u_p$.
    Since $F$ is Galois over $\Q$ and contains $E$, it contains all conjugates of $E$.
    Moreover, the comparison with $W_\C$ commutes with $E$ so the fiber of the automorphic vector bundle $\mc{W}_{\dR}$ at $z$ is free of rank one over $E \otimes F \cong \prod_{\tau \colon E \to F} F_\tau$.
    For each $\tau \colon E \to F$, let $\omega_\tau$ be a nonzero vector in the line of $\mc{W}_{\dR, z}$ on which $E$ acts through $\tau$.
    We can then define the periods $\Pi_\sigma$ and $\Pi_{\sigma, p}$ as above with $w, \nu_W, \omega_\tau, \sigma \circ \tau$ instead of $\lambda, \nu, \omega, \sigma \circ \iota_\chi$.
    We say the degree of the representation $W$ and embedding $\tau$ is
    \[\widehat{\deg}(T, r, W, \tau, z) \coloneqq \frac{1}{[F : \Q]}\paren*{-\sum_{\sigma \colon F \to \C}\log\abs{\Pi_\sigma} + \sum_p\sum_{\sigma \colon F \to \C_p}v_p(\Pi_{\sigma, p})\log p}.\]
    Note that by the product formula, this degree does not depend on $\omega_\tau, u_p$, or $w$.
\end{defn}

In this notation, Lemma \ref{lem cm period height formula} can be written as
\[h(T, r, \chi) = \widehat{\deg}(T, r, V_\chi, \iota_\chi, z) - \frac{1}{2[E_\chi : \Q]}\log \abs{\disc(E_\chi)}\]
with $\omega = \omega_{\iota_\chi}$.

\begin{proposition}\label{prop: cm degree of repn add}
    Suppose that $(V, W)$ are two representations satisfying the assumptions of Definition \ref{defn cm degree of repn} for the same $(T, r), E$, and $z$, with lattices $\mc{O}_E v$ and $\mc{O}_E w$ respectively. 
    Also write $q_\alpha$ and $q_\beta$ for the polarizations of $V$ and $W$ in the bases $v$ and $w$, respectively. With the polarization $q_{\alpha\beta}$ in the basis $v\otimes w$ and the lattice $\mc O_E(v\otimes w)$, the tensor product $V\otimes_E W$ satisfies the same assumptions. Moreover,
    \[\widehat{\deg}(T, r, V \otimes_E W, \tau, z) = \widehat{\deg}(T, r, V, \tau, z) + \widehat{\deg}(T, r, W, \tau, z).\]
\end{proposition}
\begin{proof}
    Let $U_V$ and $U_W$ be the Breuil--Kisin--Fargues modules of $\mc{O}_E v \otimes \Z_p$ and $\mc{O}_E w \otimes \Z_p$, with generators $u_p$ and $u_p'$.
    The tensor product $U_V \otimes_{\mc{O}_E \otimes A_{\inf}} U_W$ is still free of rank one over $\mc{O}_E \otimes A_{\inf}$ with generator $u_p \otimes u_p'$, and is also a Breuil--Kisin--Fargues module.
    Its \'etale lattice and $B_{\dR}^+$-lattice are the tensor products over $\mc{O}_E$ of those of $U_V$ and $U_W$, which are those of $\mc{O}_E(v \otimes w) \otimes \Z_p$, so \cite[Thm. 4.28]{BMS} identifies it with the module of the lattice $\mc{O}_E(v \otimes w) \otimes \Z_p$.
    The vector $\omega_\tau \otimes \omega_\tau'$ spans the line of $V \otimes_E W$ on which $E$ acts through $\tau$, and $\nu_{V \otimes W} = \nu_V\nu_W$.
    Thus the periods of $\omega_\tau \otimes \omega_\tau'$ with respect to $v \otimes w$ and $u_p \otimes u_p'$ are the products of those of $\omega_\tau$ and $\omega_\tau'$, which proves the proposition.
\end{proof}

\subsection{Comparison with Colmez's Height Function}\label{sec cm colmez}

We now compare our degree of Definition \ref{defn cm degree of repn} with Colmez's height function.
First, we explain how the $H^1$ of a CM abelian variety gives a datum $(T, r, W, \tau, z)$.
Let $E$ be a CM field and $A$ be an abelian variety with CM of type $(\mc{O}_E, \Phi)$.
Then $H_1(A(\C), \Z)$ can be realized as a fractional ideal of $E$, and we may choose $A$ so that it is principal $H_1(A(\C), \Z) = \mc{O}_E\cdot v$, for some $v \in H_1(A(\C), \Z)$.
Let $W = H^1(A, \Q)$ and let $w \in W = \Hom(H_1(A(\C), \Z), \Q)$ be given by $w(x v) = \Tr_{E/\Q}(x)$.
Then $H^1(A(\C), \Z) = \mf{d}_E^{-1}\mc{O}_E w$, where $\mf{d}_E$ is the different of $E$.

Now let $T_E \coloneqq \set{x \in \Res_{E/\Q} \mb{G}_m : x \clos{x} \in \mb{G}_m}$ be the torus of elements of $E^\times$ with rational similitude.
A CM-type $\Phi$ gives a map $E \otimes_\Q \R \to \prod_{\tau \in \Phi} \C_\tau$, which by abuse of notation we also denote $\Phi$.
Then $T_E(\R)$ is the set of elements of $\C^{[E : \Q] / 2}$ whose absolute values are all the same and nonzero.
Under this identification, let $r_\Phi \colon \mb{S} \to T_{E, \R}$ be given by the map $r_\Phi(z) = (z)_{\tau \in \Phi}$.
Then $W = H^1(A, \Q) \cong E$ is a $T_E = T_E^c$-representation, and the line for which $E$ acts through $\tau \colon E \to \C$ has Hodge type $(1, 0)$ if $\tau \in \Phi$ and $(0, 1)$ otherwise.
A choice of polarization on $A$ gives a polarization $q = q_\alpha$ on $H^1(A, \Q)$, which we can realize as $q_\alpha(x, y) = \Tr_{E/\Q}(\alpha x \clos{y})$, and a similitude character $\nu(x) = x \clos{x}$ satisfying $\nu \circ r_\Phi(z) = N(z)$, where $N\colon \C^\times \to \R^\times$ is the norm map.
Now choose a Galois number field $F \supset E$ over which $A$, the $\mc{O}_E$-action, and the polarization are all defined, and such that $A$ has good reduction everywhere.
We take the lattice $\Lambda = \mc{O}_E w$, which differs from $H^1(A(\C), \Z)$ by the different, and fix an embedding $\sigma_0 \colon F \to \C$ and choose the level structure induced by $w$ so that, after potentially enlarging $F$, we get a point $z \in \Sh_K(T_E, r_\Phi)(F)$ so that $z^{\sigma_0} = [1, 1]$.

\begin{remark}
    The Shimura datum $(T_E, r_\Phi)$ is the datum $(S_E, s_\Phi)$ found in \cite[Prop. 10.8]{PST} but they use the highest weight line of $\bigwedge^{[E:\Q]/2} H^1(A, \Q)$ and compare this height with the Faltings height of $A$, up to logarithmic errors.
    We work with $H^1(A, \Q)$ and embeddings $E \to \C$ to compute the $\tau$-component of the Faltings height exactly.
\end{remark}

\begin{lemma}\label{lem cm ainf free}
Fix $\sigma \colon F \to \C_p$ and let $U$ be the Breuil--Kisin--Fargues module of the lattice $H^1_{\mathrm{\acute et}}(A \otimes_{F, \sigma} \C_p, \Z_p)$.
Then $U_\Lambda = \mf{d}_E U$ is the Breuil--Kisin--Fargues module for $\Lambda \otimes \Z_p$ and both $U$ and $U_\Lambda$ are free of rank one over $\mc{O}_E \otimes A_{\inf}$.
Let $\mc{A}/\mc{O}_F$ be the abelian scheme extending $A$ and set $H^1(\mc{A}) \coloneqq H^1_{\dR}(\mc{A}/\mc{O}_F)$, then $U/\xi U = H^1(\mc{A}) \otimes_{\mc{O}_F, \sigma} \mc{O}_{\C_p}$.
Moreover for every embedding $\tau \colon E \to \C_p$, let $\pi_\tau$ denote the projection of $U/\xi U \otimes \C_p$ onto $\ell_\tau$, the line on which $E$ acts through $\tau$.
Then
\[\pi_\tau(U_\Lambda/\xi U_\Lambda) = \tau(\mf{d}_E)\pi_\tau(U/\xi U) = U/\xi U \cap \ell_\tau.\]
\end{lemma}
\begin{proof}
As in the proof of Lemma \ref{lem abelian integral comparison}, we have $U \cong H^1_{A_{\inf}}(\widehat{\mc{A}}_{\mc{O}_{\C_p}})$ and $U/\xi U = H^1(\mc{A}) \otimes_{\mc{O}_F, \sigma} \mc{O}_{\C_p}$ as lattices.
Then since $H^1_{\mathrm{\acute et}}(A \otimes_{F, \sigma} \C_p, \Z_p) = H^1(A(\C), \Z) \otimes \Z_p = \mf{d}_E^{-1} \mc{O}_E w \otimes \Z_p = \mf{d}_E^{-1} \Lambda \otimes \Z_p$, functoriality gives $U_\Lambda = \mf{d}_E U$.
The module $H^1(\mc{A}) \otimes_{\mc{O}_F} \mc{O}_{F, v}$ is free of rank one over $\mc{O}_E \otimes_{\Z} \mc{O}_{F_v}$, with $v$ the place of $F$ induced by $\sigma$, by \cite[Lem II.1.2]{Col}, showing that $U/\xi U$ is free of rank one over $\mc{O}_E \otimes \mc{O}_{\C_p}$.
Nakayama's lemma then lets us lift a generator of $U/\xi U$ over $\mc{O}_E \otimes \mc{O}_{\C_p}$ to a generator of $U$ over $\mc{O}_E \otimes A_{\inf}$.
Both $U$ and $\mc{O}_E \otimes A_{\inf}$ are free and of the same rank over $A_{\inf}$, giving the free of rank one condition for $U$.
The different $\mf{d}_E\otimes\Z_p$ is principal in $E\otimes\Q_p$, giving the condition for $U_\Lambda$ as well.
Finally, the last statement is due to the same difference of projection and intersection argument in Lemma \ref{lem cm period height formula}.
\end{proof}

Thus, we can now talk about $\widehat{\deg}(T_E, r_\Phi, H^1(A, \Q), \tau, z)$ as it satisfies the requirements of Definition \ref{defn cm degree of repn}.
We now compare this value with Colmez's height function.

\begin{lemma}\label{lem cm abelian periods}
For every CM-type $(E, \Phi)$, let $A$ be an abelian variety with CM of type $(\mc{O}_E, \Phi)$ constructed as above so we have the datum $(T_E, r_\Phi, H^1(A, \Q), \tau, z)$.
For every $\tau \colon E \to F$, we have
\[\widehat{\deg}(T_E, r_\Phi, H^1(A, \Q), \tau, z) = ht(a_{\Phi, \tau}^0).\]
\end{lemma}
\begin{proof}
For simplicity, we write $h(\tau) = \widehat{\deg}(T_E, r_\Phi, H^1(A, \Q), \tau, z)$.
First we show that
\[ht(a_{\Phi, \tau}^0) = \frac{1}{2}\paren*{h(\tau) - h(\clos{\tau})} - \frac{1}{2} \log 2\pi.\]
For each pair of conjugate embeddings $\sigma,\clos\sigma:F\to\C$, choose $0\ne v_\sigma\in H_1(A^\sigma(\C),\Q)$ and put $v_{\clos\sigma}=c(v_\sigma)$.
Under these choices, the height $ht(a_{\Phi, \tau}^0) = ht(\Phi, \tau)$ can be written as
\begin{align*}
[F:\Q]ht(\Phi,\tau)
    ={}&-\frac12\sum_{\sigma:F\to\C}\log\abs*{\frac{2\pi\,\omega_\tau^\sigma(v_\sigma)}{\omega_{\clos\tau}^\sigma(v_\sigma)}}\\
    &+\frac12\sum_p\log p\sum_{\sigma:F\to\C_p}\bigl(v_{p,C}(\omega_\tau^\sigma)-v_{p,C}(\omega_{\clos\tau}^\sigma)\bigr).
\end{align*}
This is due to \cite[Lem. II.2.9]{Col} with details also provided in \cite[$\S3.3$]{Zha}, where what we call $v_\sigma$ they call $u_\sigma$.
At the finite places, the valuations $v_{p, C}(\omega_\tau^\sigma)$ are given with respect to the intersection $(H^1(\mc{A}) \otimes_{\mc{O}_F, \sigma} \mc{O}_{\C_p}) \cap \ell_{\sigma\tau}$.
By Lemma \ref{lem cm ainf free}, this intersection is generated by $\clos{u}_{p, \sigma\tau}$, the projection of a generator of $U_\Lambda/\xi U_\Lambda$, so the valuations agree $v_p(\Pi_{\sigma, p, \tau}) = v_{p, C}(\omega_\tau^\sigma)$ for every $\sigma \colon F \to \C_p$.
At infinity, the trace form has coefficients of the same absolute value at $\sigma\tau$ and $\sigma\clos\tau$. Hence, in the basis given by $xv_\sigma\mapsto\Tr_{E/\Q}(x)$, the factors from the Hodge norms cancel in the ratio, and we obtain
\begin{equation*}
    \frac{\abs{\Pi_{\sigma,\tau}}}{\abs{\Pi_{\sigma,\clos\tau}}}
      =\abs*{\frac{\omega_\tau^\sigma(v_\sigma)}{\omega_{\clos\tau}^\sigma(v_\sigma)}}.
\end{equation*}
Together with the finite valuations, this gives the formula for $h(\tau)-h(\clos\tau)$.

It remains to compute $h(\tau)+h(\clos\tau)$. Write $W^c$ for $W=H^1(A,\Q)$ with the conjugate action of $E$. In the basis $w$, the map $xw\otimes yw\mapsto x\clos y$ identifies $W\otimes_E W^c$ with $E(-1)$ and carries $\mc O_E(w\otimes w)$ onto $\mc O_E\otimes_\Z\Z(-1)$. Indeed, the action is through $t\clos t=\nu(t)$. Scaling the trace polarization changes the numerator and denominator of each complex period by the same factor. Thus Proposition~\ref{prop: cm degree of repn add} and Lemma~\ref{lem cm tate twist} give $h(\tau)+h(\clos\tau)=-\log 2\pi$.
\end{proof}

Now we compare our height $h(T, r, \chi)$ with Colmez's height function $ht \colon \mc{CM}^0 \to \R$.
First given $(T, r, W, \tau)$ from Definition \ref{defn cm degree of repn} consisting of Shimura torus datum $(T, r)$, a $T^c$-representation $W$ which is pure of weight $w$ and free of rank one over $E$, a CM field or $\Q$, and $\tau \colon E \to \C$, we define a function $a_{W, \tau}^0 \in \mc{CM}^0$.
For each $\tau' \colon E \to \C$, let $p(\tau')$ be the Hodge index of the line of $W_\C$ on which $E$ acts as $\tau'$, so that the line has Hodge type $(p(\tau'), w - p(\tau'))$.
Now define $a_{W, \tau} \colon \Gal(\clos{\Q}/\Q) \to \Q$ by
\[a_{W, \tau}(g) \coloneqq p(g \circ \tau).\]
Complex conjugation swaps the line of $\tau$ with that of $\clos{\tau}$ and hence $a_{W, \tau}(g) + a_{W, \tau}(cg) = w$, meaning $a_{W, \tau} \in \mc{CM}$ and $a_{W, \tau}^0 \in \mc{CM}^0$.
For example, with our data $(T_E, r_\Phi, H^1(A, \Q))$ from above, we have $a_{H^1(A, \Q), \tau} = a_{\Phi, \tau}$.
Then for data $(T, r, \chi)$ satisfying Assumption \ref{assump: Highest weight Hodge character}, we define $a_{r, \chi} = a_{V_\chi, \iota_\chi}$.

\begin{lemma}\label{lem cm tate twist}
Let $(T, r)$ be a Shimura datum for a torus with a character $\lambda \colon T \to \mb{G}_m$ such that $\lambda \circ r \colon \C^\times \to \R^\times$ is given by some power $N^m$ of the norm map, and let $\Q(nm)$ be the one-dimensional representation on which $T$ acts through $\lambda^{-n}$.
Let $(T, r, W, \tau, z)$ be as in Definition~\ref{defn cm degree of repn} with $W = E(nm) \coloneqq E \otimes_\Q \Q(nm)$.
Then
\[\widehat{\deg}(T, r, E(nm), \tau, z) = nm\log 2\pi = ht(a_{E(nm), \tau}^0).\]
\end{lemma}
\begin{proof}
The Hodge type of the lines of $E(nm)$ is $(-nm, -nm)$, since $\lambda^{-n} \circ r = N^{-nm}$, and so $a_{E(nm), \tau} = -nm$, which gives the second equality since $ht(1) = -\log 2\pi$.
For the first equality, the Breuil--Kisin--Fargues module of $\mc{O}_E \otimes \Z_p(nm)$ is $\mc{O}_E \otimes A_{\inf}\{nm\}$, and the periods of $E(nm)$ for $\tau$ are those of $\Q(nm)$, so $\widehat{\deg}(T, r, E(nm), \tau, z) = \widehat{\deg}(T, r, \Q(nm), 1, z)$.
The character $\lambda^{-n}$ trivially satisfies Assumption \ref{assump: Highest weight Hodge character} with $V_{\lambda^{-n}} = \Q(nm)$ and $E_{\lambda^{-n}} = \Q$, so Lemma~\ref{lem cm period height formula} gives $\widehat{\deg}(T, r, \Q(nm), 1, z) = h(T, r, \lambda^{-n})$.
We can also view the character $\lambda$ as a morphism of Shimura data $\lambda \colon (T, r) \to (\mb{G}_m, N^m)$ and hence Proposition \ref{prop torus operations} gives $h(T, r, \lambda^{-n}) = h(\mb{G}_m, N^m, id^{-n})$.

Now, since the height is independent of the level, we compute it at $[1,1]$ on $\Sh_K(\mb G_m,N^m)$ for a neat level $K\subset\widehat{\Z}^\times$.
Let $\Lambda = \Z w$ for a Betti generator $w$ of $\Q(nm)$ and choose the polarization $q(xw, yw) = xy$ so $\abs{\disc(q|\Lambda)} = 1$ and the normalization term vanishes.
At infinity, the de Rham generator $e$ of $\Q(nm)$ is $(2\pi i)^{-nm}w$ in Betti cohomology, so its Hodge norm is $\norm{e}_\infty = (2\pi)^{-nm}$.
At every prime $p$, the reduction of a generator of $A_{\inf}\{nm\}$ is $e$ so $\norm{e}_p = 1$.
Hence
\[\widehat{\deg}(T, r, E(nm), \tau, z) = h(T, r, \lambda^{-n}) = h(\mb{G}_m, N^m, id^{-n}) = nm\log 2\pi.\]
\end{proof}

\begin{theorem}\label{thm cm general comparison}
For every $(T, r, \chi)$ satisfying Assumption~\ref{assump: Highest weight Hodge character},
\[h(T, r, \chi) = ht(a_{r,\chi}^0) - \frac{1}{2[E_\chi : \Q]}\log\abs{\disc(E_\chi)}.\]
\end{theorem}
\begin{proof}
Recall that $E_\chi$ is a CM field or $\Q$.
If $E_\chi = \Q$, then $V_\chi \cong \Q(-m)$ for some $m$ and $\chi \circ r = N^m$, and so applying Lemma \ref{lem cm tate twist} with $E = \Q$ and $n = -1$ and using Lemma \ref{lem cm period height formula} gives the equality.

Now assume $E_\chi$ is a CM field and recall the function $a_{r,\chi}$ was defined by $a_{r,\chi}(g) = p(g \circ \iota_\chi)$, where the line of $V_\chi$ on which $E_\chi$ acts as $g \circ \iota_\chi$ has Hodge type $(p(g \circ \iota_\chi), b + a - p(g \circ \iota_\chi))$, and $p(\iota_\chi) = b$.
We know that $a_{r,\chi}$ takes integer values in $[a, b]$ and $a_{r,\chi}(g) + a_{r,\chi}(cg) = a + b$ so we can find $b - a$ CM types $\Phi_1, \dots, \Phi_{b - a}$ of $E_\chi$, each containing $\iota_\chi$, such that
\[a_{r,\chi} = a_{\Phi_1, \iota_\chi} + \cdots + a_{\Phi_{b - a}, \iota_\chi} + a,\]
where $a_{\Phi_i, \iota_\chi}(g)$ is $1$ if and only if $g \circ \iota_\chi \in \Phi_i$.
For each pair $\{\tau,\clos\tau\}$, put $\tau$ in $\Phi_i$ if $i\le p(\tau)-a$ and $\clos\tau$ in $\Phi_i$ if $i>p(\tau)-a$.
Just as in the beginning of this section, for each CM-type, we get the datum of $(T_{E_\chi}, r_{\Phi_i}, H^1(A_i, \Q), \iota_\chi, z)$, where $A_i$ is an abelian variety with CM of type $(\mc{O}_{E_\chi}, \Phi_i)$.
Now set
\[W \coloneqq H^1(A_1, \Q) \otimes_{E_\chi} \cdots \otimes_{E_\chi} H^1(A_{b - a}, \Q) \otimes_{E_\chi} E_\chi(-a).\]
This is still a free rank $1$ $E_\chi$-module.
In fact, the line of $H^1(A_i, \Q)$ on which $E_\chi$ acts through some $g \circ \iota_\chi$ has Hodge index $1$ if $g \circ \iota_\chi \in \Phi_i$ and $0$ otherwise, and so the line of $W$ on which $E_\chi$ acts through $g \circ \iota_\chi$ has Hodge index exactly $a_{r,\chi}(g)$.
So $W$ and $V_\chi$ are both rank $1$ $E_\chi$-modules with the same Hodge indices and hence $W \cong V_\chi$ as rational Hodge structures with $E_\chi$-action.

Recall that $T_{E_\chi} \subset \Res_{E_\chi/\Q} \mb{G}_m$ is the subtorus of elements of $E_\chi^\times$ with rational similitude, where the similitude is given by $\nu(x) = x \clos{x}$.
Let 
\[T_W \coloneqq \set{(x_1, \dots, x_{b - a}) \in T_{E_\chi}^{b - a} : \nu(x_1) = \cdots = \nu(x_{b - a})},\]
and let $r_W \colon \mb{S} \to T_{W, \R}$ be the character given by all the $r_{\Phi_i}$.
Then $T_W$ acts on $W$ through $x_1x_2 \cdots x_{b - a}\nu(x_1)^a \in E_\chi^\times$ and the original torus $T$ acts on $V_\chi$ through $\Aut_T(V_\chi) \cong E_\chi^\times$ as well, so we can construct the torus $T' \coloneqq (T \times_{E_\chi^\times} T_W)^\circ$ by taking the identity component of the fiber product, with Hodge morphism $r' \coloneqq r \times r_W$.
The Hodge morphism is well defined since $V_\chi \cong W$ as Hodge structures, meaning that $r$ and $r_W$ have the same image in $E_\chi^\times$.
Let $\chi_W$ be the character of $T_W$ given by $\iota_\chi$, then $(T_W, r_W, \chi_W)$ satisfies Assumption \ref{assump: Highest weight Hodge character} because $(T, r, \chi)$ does and $\chi$ and $\chi_W$ are the same highest Hodge component line in $V_\chi \cong W$.
So we obtain morphisms of Shimura data $f \colon (T', r') \to (T, r)$ and $f_W \colon (T', r') \to (T_W, r_W)$ with $\chi \circ f = \chi_W \circ f_W$ so Proposition \ref{prop torus operations} shows that $h(T, r, \chi) = h(T', r', \chi \circ f) = h(T_W, r_W, \chi_W)$.

We now compute $h(T_W, r_W, \chi_W)$ and compare it with $ht(a_{r,\chi}^0)$.
Choose polarizations of the abelian varieties $A_i$ with a common similitude, a common field $F$ over which all are defined, and level structures induced by the $w_i$, so that $(A_1, \ldots, A_{b - a})$ defines a point $z \in \Sh_K(T_W, r_W)(F)$ with $z^{\sigma_0} = [1, 1]$ for the lattice $\Lambda = \mc{O}_{E_\chi}(w_1 \otimes \cdots \otimes w_{b - a} \otimes w_0)$, where $w_0$ is a Betti generator of $\Q(-a)$.
Each $H^1(A_i, \Q)$ satisfies the assumptions of Definition \ref{defn cm degree of repn} at $z$ by Lemma \ref{lem cm ainf free}, and so does $E_\chi(-a)$ by Lemma \ref{lem cm tate twist}, so by Proposition \ref{prop: cm degree of repn add} so does $W$ with the lattice $\Lambda$.
Lemma \ref{lem cm period height formula} then gives
\[h(T_W, r_W, \chi_W) = \widehat{\deg}(T_W, r_W, W, \iota_\chi, z) - \frac{\log \abs{\disc(E_\chi)}}{2[E_\chi : \Q]}.\]
Using the additivity under the tensor product given by Proposition \ref{prop: cm degree of repn add} we get
\begin{multline*}
    \widehat{\deg}(T_W, r_W, W, \iota_\chi, z) = \sum_{i = 1}^{b - a} \widehat{\deg}(T_W, r_W, H^1(A_i, \Q), \iota_\chi, z) \\
    + \widehat{\deg}(T_W, r_W, E_\chi(-a), \iota_\chi, z).
\end{multline*}
By pullback along the $i$th projection $T_W\to T_{E_\chi}$, the periods of $H^1(A_i, \Q)$ at $z$ taken with respect to $(T_W, r_W)$ are equal to those taken with respect to $(T_{E_\chi}, r_{\Phi_i})$ at the point $z_i$ of $\Sh(T_{E_\chi}, r_{\Phi_i})$ given by $A_i$, meaning
\[\widehat{\deg}(T_W, r_W, H^1(A_i, \Q), \iota_\chi, z) = \widehat{\deg}(T_{E_\chi}, r_{\Phi_i}, H^1(A_i, \Q), \iota_\chi, z_i).\]
Finally, Lemmas \ref{lem cm abelian periods} and \ref{lem cm tate twist} express that degree in terms of Colmez's height function, giving
\[h(T, r, \chi) = h(T_W, r_W, \chi_W) = \sum_{i = 1}^{b - a} ht(a_{\Phi_i, \iota_\chi}^0) + ht(a) - \frac{\log \abs{\disc(E_\chi)}}{2[E_\chi : \Q]}\]
\[= ht(a_{r,\chi}^0) - \frac{\log \abs{\disc(E_\chi)}}{2[E_\chi : \Q]}.\]
\end{proof}

\subsection{The height bound and Andr\'e--Oort}\label{sec cm height bound}

We now aim to prove Theorem \ref{thm introduction height}.
Whereas on Hodge type Shimura varieties, CM points correspond to abelian varieties with CM by a CM-type, we will see that on general Shimura varieties, special points will correspond to combinations of partial CM types.

Now we show how to get a Weil height from a Shimura datum $(G, X)$.
Write $S = S_K(G, X)$ for a Shimura variety with $G$ adjoint and $K$ neat, so it has a complex uniformization given by
\[S(\C) = G(\Q) \bs X \times G(\mb{A}_f) / K,\]
and choose representatives $g_j$ of $G(\Q)\bs G(\mb{A}_f)/K$.
Under the uniformization, a special point of $S$ can be written as $[r, g]$, where $(T, r)$ is Shimura datum for a torus with $T$ the Mumford--Tate group of $r$, and we can take the point to be $[r, g_j]$ after conjugating $(T, r)$ if necessary.
Replacing $K$ by $g_jKg_j^{-1}$, we may write this point as $[r, 1]$, and since there are finitely many $g_j$, it suffices to give bounds for the point $[r, 1]$.
We view $V = \bigwedge^{\dim S} \Lie G$ as a rational $G^c$-representation with $K$-stable lattice and polarization induced by the Killing form, and can form the filtered automorphic vector bundle $V_{\dR}$ as in Section \ref{sec models}.
Since $G$ is adjoint, the Lie algebra $\Lie G$ has Hodge types $(-1, 1), (0, 0), (1, -1)$ and so the highest Hodge component is the line $L = \Fil^{\dim S} V_{\dR} = \det\Fil^1(\Lie G)_{\dR}$.
The Killing form identifies $\Fil^1 \Lie G_\C$ with the dual of the tangent bundle $\Gr^{-1} \Lie G_\C = \Lie G_\C/\Fil^0 \Lie G_\C$, so $L = \det \Omega^1_S$.
Then \cite[Prop.~3.4]{Mum} gives that the canonical extension of $L$ to $\clos{S}$ is $\det \Omega^1_{\clos{S}}(\log D)$ and a positive power of it is the pullback of an ample line bundle on the Baily--Borel compactification.
Thus the height $h_L$ of Section \ref{sec weil comparison} is a Weil height on $S$ and we normalize it so that $h_L \ge 1$.
Since $h_A \le c(S, A)(h_L + 1)$ on $S$, Proposition \ref{prop height boundary comparison} tells us that the Weil height $h_L$ and the adelic height $h_{\clos{L}}$ differ by $c(S, A)(1 + \log h_L)$ on $S$.

We now express the height of this special point as a sum of Faltings heights of CM abelian varieties.
We first review the notion of partial CM types following \cite[$\S2$]{Zha}.
Let $E/F$ be a CM extension with $[E : \Q] = 2d$.
A partial CM-type is a subset $\phib \subset \Hom(E, \C)$ with $\phib \cap \clos{\phib} = \varnothing$, and if in addition $\abs{\phib} = d$, we say that it is a full CM-type.
Let $\Sigma \subset \Hom(F, \C)$ denote the restriction of the embeddings in $\phib$ so that $\abs{\Sigma} = \abs{\phib}$.
Then \cite{Zha} defines a function $A_{E, \phib} \colon \Gal(\clos{\Q}/\Q) \to \tfrac12\Z$ given by
\[A_{E, \phib}(g) = \abs{\phib \cap g\phib} + \frac{1}{2} \abs{\Sigma \cap g\Sigma^c},\]
where $\Sigma^c$ denotes the complement of $\Sigma$ in $\Hom(F, \C)$.
He then defines the height of a partial CM-type by
\[h(E, \phib) \coloneqq ht(A_{E, \phib}^0) - \frac{1}{2} \mu_{\mathrm{Art}}(A_{E, \phib}^0).\]
Note that if $\phib = \Phi$ is a full CM-type, then \cite[Thm. II.2.10]{Col} gives that this is the Faltings height of an abelian variety with CM of type $(\mc{O}_E, \Phi)$.

Now returning to the previous setting, let $\chi = L|_T$ and since $\Fil^{\dim S}V_{\dR}$ has rank one, the triple $(T, r, \chi)$ satisfies Assumption~\ref{assump: Highest weight Hodge character}.
Let $E = E_T$ be the splitting field of $T$.
If $T = 1$, then $X$ is a point and $S$ is finite, so we may assume $T \neq 1$.
The torus $T$ is the Mumford--Tate group of $r$, so $T(\R)$ lies in the stabilizer of $r$ in $G(\R)$, which is compact since $G$ is adjoint.
Thus complex conjugation acts as $-1$ on the group of characters $X^*(T)$ and so $E$ is a Galois CM field.
Let $\mu$ be the Hodge cocharacter of $r$, normalized so that $\mu(z)$ acts on $V^{p, q}$ by $z^p$.
Since $\Lie G$ has Hodge types $(-1, 1), (0, 0), (1, -1)$, every character $\theta \in X^*(T)$ in $\Lie G$ satisfies $\langle\mu, \theta\rangle \in \{-1, 0, 1\}$, and $\chi = L|_T$ is the product of those $\theta$ with $\langle\mu, \theta\rangle = 1$, counted with their multiplicities $m_\theta$.
Hence
\[a_{r,\chi}(g) = \langle\mu, g\chi\rangle = \sum_{\langle\mu, \theta\rangle = 1}m_\theta\langle\mu, g\theta\rangle.\]
Fix an embedding $\tau_0 \colon E \hookrightarrow \C$ and set $[E:\Q] = 2d$.
For each character $\theta \in X^*(T)$, recall that $\Gal(E/\Q)$ acts on $\theta$ by conjugation and set
\[\phib_\theta \coloneqq \set{g \circ \tau_0 : \inner{\mu, g\theta} = 1} \subset \Hom(E, \C).\]
Since complex conjugation acts as $-1$, we have $\clos{\phib_\theta} = \set{g \circ \tau_0 : \inner{\mu, g\theta} = -1}$ and $\phib_\theta \cap \clos{\phib_\theta} = \varnothing$, meaning $\phib_\theta$ is a partial CM-type of $E$.
For any $h \in \Gal(E/\Q)$, we have that
\[a_{r,\chi}(g) = \sum_{\inner{\mu, h\theta} = 1} m_{h\theta} \inner{\mu, gh\theta} = \sum_{\phib_\theta \ni h \circ \tau_0} m_{\theta} \inner{\mu, gh\theta}\]
since multiplicities $m_{h\theta} = m_\theta$ are Galois-invariant.
Recall that for a partial CM-type $\phib$ and embedding $\tau \in \Hom(E, \C)$, the function $a_{\phib, \tau}(g)$ is $1$ if and only if $g\tau \in \phib$.
We thus have $\inner{\mu, g\theta} = a_{\phib_\theta, \tau_0}(g) - a_{\clos{\phib_\theta}, \tau_0}(g)$.
Now average the formula for $a_{r,\chi}$ over all $h \in \Gal(E/\Q)$ to get
\begin{equation*}
    a_{r,\chi}(g)=\frac{1}{2d}\sum_\theta m_\theta\sum_{h\circ\tau_0\in\phib_\theta}\bigl(a_{\phib_\theta,\tau_0}(gh)-a_{\clos\phib_\theta,\tau_0}(gh)\bigr).
\end{equation*}
The inner sum is $2A_{E,\phib_\theta}(g)-\abs{\phib_\theta}$ by the definition of $A_{E,\phib_\theta}$. If we first take the sum over $h$, we obtain $\sum_\theta m_\theta\abs{\phib_\theta}=\sum_h\sum_{\langle\mu,h\theta\rangle=1}m_\theta=2d\dim S$. Thus
\begin{equation}\label{eq cm adjoint character}
    a_{r,\chi} = \sum_\theta \frac{m_\theta}{d}A_{E, \phib_\theta} - \dim S.
\end{equation}

\begin{theorem}\label{thm cm adjoint faltings}
Let $\clos{h}(E) = \frac{1}{2^d}\sum_\Phi h(E, \Phi)$ be the averaged Faltings height as the sum ranges over the CM types of $E$.
Then
\begin{align*}
    h(T, r, \chi) =& \sum_\theta \frac{m_\theta}{d}\paren*{\frac{1}{2^{d - \abs{\phib_\theta}}}\sum_{\Phi \supset \phib_\theta}h(E, \Phi) - \frac{d - \abs{\phib_\theta}}{d}\clos{h}(E)} \\
    & + \sum_\theta \frac{m_\theta}{2d}\mu_{\mathrm{Art}}(A_{E, \phib_\theta}^0) + \dim S\log 2\pi - \frac{\log\abs{\disc E_\chi}}{2[E_\chi : \Q]},
\end{align*}
where $\mu_{\mathrm{Art}}(A_{E, \phib_\theta}^0)$ is given by \cite[Prop.~2.9]{Zha}.
\end{theorem}
\begin{proof}
By Theorem~\ref{thm cm general comparison}, the height is given in terms of Colmez's height by $h(T, r, \chi) = ht(a_{r,\chi}^0) - \log\abs{\disc E_\chi}/2[E_\chi : \Q]$.
Now we use Equation \eqref{eq cm adjoint character} and $ht(1) = -\log 2\pi$ to get
\[ht(a_{r,\chi}^0) = \sum_\theta \frac{m_\theta}{d}ht(A_{E, \phib_\theta}^0) + \dim S\log 2\pi.\]
We can now express each partial CM-type height in terms of full CM-type heights by \cite[Prop. 2.3]{Zha}, which gives
\[A_{E, \phib}^0 = \frac{1}{2^{d - \abs{\phib}}}\sum_{\Phi \supset \phib}A_{E, \Phi}^0 - \frac{d - \abs{\phib}}{d2^d}\sum_{\Phi'}A_{E, \Phi'}^0.\]
Finally, $ht(A_{E, \Phi}^0) = h(E, \Phi) + \frac{1}{2}\mu_{\mathrm{Art}}(A_{E, \Phi}^0)$ by  \cite[Thm. II.2.10]{Col} so linearity of $\mu_{\mathrm{Art}}$ gives us
\[ht(A_{E, \phib}^0) = \frac{1}{2^{d - \abs{\phib}}}\sum_{\Phi \supset \phib}h(E, \Phi) - \frac{d - \abs{\phib}}{d}\clos{h}(E) + \frac{1}{2}\mu_{\mathrm{Art}}(A_{E, \phib}^0)\]
and combining gives the desired equation.
\end{proof}

We now restate Theorem~\ref{thm introduction height} before proving that it follows from everything we have proven thus far.
Let $A$ be an ample line bundle on a projective compactification of $S$, with Weil height $h_A \ge 1$.
Let $P = [r, 1] \in S$ be the special point from before with Mumford--Tate torus $T$, and set
\[\Delta(P) \coloneqq \max\{2, d_T[K_T : T(\mb{A}_f) \cap K]\}.\]

\begin{theorem}\label{thm cm height bound}
Let $A$ be an ample line bundle on a projective compactification of $S$, with Weil height $h_A \ge 1$.
For every $\epsilon > 0$, there is a constant $C = C(S, A, \epsilon)$ such that every special point $P \in S(\clos{\Q})$ satisfies
\[h_A(P) \le C\Delta(P)^\epsilon.\]
\end{theorem}
\begin{proof}
Since $\Gal(E_T/\Q)$ acts faithfully on $X^*(T) \cong \Z^{\dim T}$ through a finite subgroup of $\GL_{\dim T}(\Z)$, the degree $[E_T : \Q]$ is bounded in terms of $G$, and hence so are the coefficients in Theorem~\ref{thm cm adjoint faltings}.
By the proof of \cite[Corollary~3.3]{Tsi} and the lower bound of \cite[Thm. 2.1]{Bos}, there is a constant $C_1=C_1(G,\epsilon)$ such that $\abs{h(E_T, \Phi)} \le C_1\abs{\disc E_T}^\epsilon$ for every CM type $\Phi$ of $E_T$.
By the conductor--discriminant formula, every irreducible character of $\Gal(E_T/\Q)$ has conductor at most $\abs{\disc E_T}$, so $\abs{\mu_{\mathrm{Art}}(A_{E_T, \phib_\theta}^0)} \le C_2\log\abs{\disc E_T}$ with $C_2 = C_2(G)$.
Since $E_\chi \subset E_T$, we have $\abs{\disc E_\chi}\le\abs{\disc E_T}$.
Hence Theorem~\ref{thm cm adjoint faltings} and $\log x \le x^\epsilon/\epsilon$ give $\abs{h(T, r, \chi)} \le C_3\abs{\disc E_T}^\epsilon$ with $C_3 = C_3(G, \epsilon)$.
By Theorem~\ref{thm introduction comparison} and the boundary estimate above,
\[h_L(P) \le \abs{h(T, r, \chi)} + C\log\Delta(P) + c(S, A)(1 + \log h_L(P)) \le C_4\Delta(P)^\epsilon + C_4\log h_L(P),\]
with $C_4 = C_4(S, \epsilon)$.
Since $\log y \le y - 1$, we have $C_4\log h_L(P) \le \frac{1}{2}h_L(P) + C_4\log(2C_4)$, so $h_L(P) \le 2C_4\Delta(P)^\epsilon + 2C_4\log(2C_4) \le C_5\Delta(P)^\epsilon$ with $C_5 = C_5(S, \epsilon)$.
Since $h_A \le c(S, A)(h_L + 1)$ on $S$, we get $h_A(P) \le C_{S, A, \epsilon}\Delta(P)^\epsilon$.
Taking the maximum of the constants over the fixed levels $g_jKg_j^{-1}$ gives the assertion on all components, with torus index $[K_T : T(\mb{A}_f) \cap g_jKg_j^{-1}]$ for $P = [r, g_j]$.
\end{proof}

This result is exactly the point height bound needed in \cite[Thm. 2]{BSY}, and hence the Andr\'e--Oort Conjecture follows.

\begin{corollary}[{\cite[Thm. 2]{BSY}}]\label{cor andre oort}
    The Andr\'e--Oort conjecture holds for $S$, and more generally for every pure Shimura variety and every mixed Shimura variety.
\end{corollary}

\bibliographystyle{alpha}
\bibliography{references}

\end{document}